\documentclass[10pt,a4paper]{article}
\usepackage[margin=25mm,top=22mm,bottom=23mm]{geometry}
\usepackage{iftex}
\ifPDFTeX
  \usepackage[T1]{fontenc}
  \usepackage[nomath]{lmodern}
\else
  \usepackage{fontspec}
  \DeclareFontShape{TU}{lmr}{b}{n}{<->ssub*lmr/bx/n}{}
\fi
\usepackage{amsmath,amssymb,amsthm}
\usepackage{pict2e}
\usepackage{cite,graphicx,booktabs,needspace}
\usepackage[unicode,hidelinks,hyperfootnotes=false]{hyperref}
\numberwithin{equation}{section}
\newtheorem{theorem}{Theorem}[section]
\newtheorem{lemma}[theorem]{Lemma}
\newtheorem{proposition}[theorem]{Proposition}
\allowdisplaybreaks[1]
\DeclareMathOperator{\cov}{cov}

\newcommand{\T}{\mathcal T}
\newcommand{\Z}{\mathbb Z}

\newcommand{\cE}{\mathcal E}

\newtheorem{corollary}[theorem]{Corollary}
\begin{document}

\title{\textbf{The sharp valence bound for geometric ideal triangulations}}
\author{Ke Feng, Aijin Lin and Longxiang Wu}
\date{}
\maketitle

\begin{abstract}
We prove that an ideal triangulation of a compact connected $3$-manifold with nonempty boundary is geometric if all its edges have valence at least seven, and that this bound is sharp by our previous work \cite{FL2} on non-geometric ideal triangulations with minimum edge valence six. To prove geometric realization, we estimate the turn about each lifted edge and determine its sign by computing signed areas on the boundary. We also give a lower bound for the volume in terms of the six valences in each tetrahedron and derive expansions for lengths and volume which, as the minimum valence tends to infinity, are uniform in the triangulation and the valences. For each $n\ge2$ we construct minimal triangulations with $3n$ tetrahedra whose valence multisets agree tetrahedron by tetrahedron, show that the volumes take $n+1$ values with strictly decreasing successive differences, and determine the number of homeomorphism types at each volume.
\end{abstract}

\section{Introduction}
A geometric ideal triangulation of a hyperbolic $3$-manifold $M$ is an expression of $M$ as a union of geometric ideal tetrahedra glued along their faces. Such triangulations provide a fundamental link between combinatorial topology and hyperbolic geometry and play a central role in Thurston's study of hyperbolic $3$-manifolds.

A longstanding open problem in $3$-manifold topology is whether every cusped hyperbolic $3$-manifold admits a geometric ideal triangulation. Ge \cite{Ge26} recently settled the geometric ideal triangulation conjecture by proving that every finite-volume cusped hyperbolic $3$-manifold admits a finite geometric ideal triangulation. For a complete noncompact hyperbolic $n$-manifold of finite volume with totally geodesic boundary, Ge, Jia and Zhang \cite{GJZ26} obtained a polyhedral decomposition in which each cell is either an ideal polyhedron or a partially truncated polyhedron with exactly one truncation face. In this paper we fix the face pairings of an ideal triangulation and seek a sufficient condition on the edge valences for its geometric realization.

Let $\T$ be a finite ideal triangulation of a compact connected $3$-manifold $M$ with nonempty boundary. For each edge $e$ of $\T$, let $d_e$ denote the valence of $e$ (i.e., the number of local edges representing $e$), and put $m := \min_e d_e$. Costantino, Frigerio, Martelli and Petronio \cite{CFMP} proved that if $m \ge 6$, then $M$ is hyperbolic and every edge of $\T$ is essential relative to $\partial M$. They \cite{CFMP} further conjectured that under the same hypothesis one could in fact realize the given triangulation $\T$ by hyperbolic partially truncated tetrahedra. If the $d_e$ are all equal, say to $d \ge 6$, one simply takes regular ideal tetrahedra for $d = 6$ and regular compact truncated tetrahedra for $d > 6$, in either case with dihedral angle~$2\pi/d$. When the $d_e$ are not all equal, one might try to deduce the conjecture from the hyperbolicity of $M$ by straightening the tetrahedra of $\T$. The difficulty is that two tetrahedra which share a face may, after straightening, lie on the same side of that face.

Substantial progress has been made on the Costantino-Frigerio-Martelli-Petronio's conjecture in recent years. Feng, Ge and Hua \cite{FGH} proved this conjecture for $m \ge 10$ using combinatorial Ricci flow; Zhao \cite{Zhao} then lowered the bound to $m \ge 9$, and showed in addition that $\cosh L_e \le 2$ for every edge length $L_e$ in this range. For $m \ge 7$, one of Uemura's local criteria \cite{Uemura} also gives a geometric realization, provided that in every tetrahedron containing an edge of valence $7$, $8$ or $9$, the six local edges represent at most two distinct edges of $\T$. Our main result removes this restriction on the local edges and prove that the Costantino-Frigerio-Martelli-Petronio's conjecture holds with $6$ replaced by $7$.

\begin{theorem}\label{thm:main}
	Suppose that $m \ge 7$. Then $\T$ is geometric: one can realize its tetrahedra as nondegenerate compact truncated hyperideal tetrahedra in $\mathbb H^3$ so that the prescribed pairings are isometries of the lateral faces and the dihedral angles sum to $2\pi$ at every edge. The resulting edge lengths are uniquely determined, whether or not $M$ is orientable.
\end{theorem}

The bound $m \ge 7$ in Theorem~\ref{thm:main} is sharp, as can already be seen from our example in \cite{FL2} (which has $2688$ tetrahedra and edge valences $6$ and $18$). Using the construction in the companion paper \cite{FLB}, we obtain a stronger conclusion.

\begin{corollary}\label{cor:sharp}
	Even if we restrict to orientable manifolds with connected boundary and triangulations admitting a strict angle structure, $7$ is still the smallest lower bound on all edge valences that guarantees $\T$ is geometric.
\end{corollary}
\begin{proof}
	The $175$-tetrahedron example in \cite{FLB} is a nongeometric triangulation of an orientable manifold with connected boundary; it admits a strict angle structure and has edge valences $6$, $20$ and $83$. The claim then follows from Theorem~\ref{thm:main}.
\end{proof}

\subsection{Edge lengths and volume}
Henceforth we assume that $m \ge 7$. For each edge $e$ of $\T$, let $L_e$ denote its length in the geometric realization given by Theorem~\ref{thm:main}, and let $\ell_e := 2\pi/d_e$ be the average of the $d_e$ dihedral angles at $e$. We shall see that $L_e$ is comparable to $\ell_e$, and is in fact asymptotic to $\ell_e$ as $m$ tends to infinity.

\begin{theorem}\label{thm:quant}
	The dihedral angles are all less than $21331/6800$. For every edge $e$ of $\T$ we have
	\[
	2.98 < d_e L_e < 25.21 .
	\]
As $m\to\infty$ we have the more precise estimate
\begin{equation}\label{eq:asym}
 \frac{L_e}{\ell_e}=1+\frac{\ell_e^2}{24}
 +\frac{1}{8d_e}\sum_{a\mapsto e}
   \left(\sum_{b\sim a}\ell_b^2-\ell_{\bar a}^2\right)
 +O(m^{-4}),
\end{equation}
uniformly in $\T$ and $e$. Here the outer sum is over the $d_e$ local edges $a$ representing $e$, and the inner sum is over the four edges $b$ adjacent to $a$ in the same tetrahedron. We denote by $\bar a$ the edge opposite to $a$ in this tetrahedron. A local subscript denotes the value on the corresponding edge of $\T$.
\end{theorem}

For equal valences the coefficient of $\ell_e^2$ in \eqref{eq:asym} is $1/24+3/8=5/12$. For general valences the distinction between adjacent and opposite edges also enters the volume formula.

\begin{theorem}\label{thm:volume}
Let $N$ be the number of tetrahedra and let $v_8$ be the volume of a regular ideal octahedron. With the notation of Theorem~\ref{thm:quant}, as $m\to\infty$ we have uniformly
\begin{equation}\label{vol:expansion}
 \operatorname{Vol}(M)=Nv_8-\pi^2\sum_e\frac1{d_e}
 +\sum_{\sigma\in\T}Q_\sigma(P_\sigma\ell)
 +O\left(\sum_e d_e^{-5}\right),
\end{equation}
where $P_\sigma\ell$ lists the six local values on $\sigma$ and
\begin{equation}\label{vol:quartic}
 Q_\sigma(x)=-\frac1{192}\sum_a x_a^4
 +\frac1{32}\left(
 \sum_{\{a,b\}\ {\rm opp}}x_a^2x_b^2-
 \sum_{\{a,b\}\ {\rm adj}}x_a^2x_b^2\right).
\end{equation}
Here we regard the six edges of $\sigma$ as distinct, even if some of them are identified in $\T$. Of the fifteen unordered pairs so obtained, the three opposite pairs occur in the first sum in parentheses and the twelve adjacent pairs in the second.
\end{theorem}

If we open up the edges of $\T$ as in \cite{CFMP}, we obtain one regular ideal octahedron for each tetrahedron. This accounts for the main term $Nv_8$ in \eqref{vol:expansion}. For comparison, Neumann and Zagier \cite{NZ} studied the change in volume under Dehn filling of a fixed cusped manifold, and Nigomedyanov \cite{Nig} obtained volume asymptotics for families of manifolds considered by Frigerio, Martelli and Petronio \cite{FMP03}.

Note that in \eqref{vol:expansion} we allow $N$, the edge valences and the face pairings all to vary as $m$ tends to infinity. If we write $S=\sum_e d_e^{-1}$, then the quadratic term is $-\pi^2 S$, whereas the quartic sum and the error term are $O(m^{-2}S)$ and $O(m^{-4}S)$, respectively. Proposition~\ref{vol:all} gives absolute convergence in \eqref{vol:series} for $m\ge m_0$ with $m_0$ absolute. The remainder after $k=j$ is $O_j(\sum_e d_e^{-2j-3})$. Taking $j=1$ gives the order in \eqref{vol:expansion}.

Let $R(t)$ be the volume of the regular truncated tetrahedron of angle $t$, and set $Y_e=\ell_e^2$ and $Y_\sigma=P_\sigma Y$. For six numbers $y_a$ on a tetrahedron we denote by $s_i,\delta_i$ the sum and difference on the $i$th pair of opposite edges and write
\[
 D(y)=\sum_{i<j}(s_i-s_j)^2+\sum_i\delta_i^2 .
\]
Theorem~\ref{qua:main} gives, for every $m\ge7$,
\[
 \operatorname{Vol}(M)-\frac16\sum_e d_eR(\ell_e)
 \ge\frac1{300}\sum_\sigma D(Y_\sigma).
\]
Equality holds for constant valence only. By \eqref{vol:variance} the left side equals $(1/64+O(m^{-2}))\sum_\sigma D(Y_\sigma)$ as $m\to\infty$.

To see how the positions of the local edges affect volume, consider triangulations with only two edges. We call an ideal triangulation minimal if none of the same manifold has fewer tetrahedra.

\begin{theorem}\label{thm:pairs}
For each word $w$ of length $n\ge2$ in the letters $A,B$ there is a compact orientable hyperbolic $3$-manifold $M_w$ with connected totally geodesic boundary of genus $3n-1$. Its canonical decomposition is a minimal ideal triangulation with $3n$ tetrahedra and two edges of valences $5n,13n$. For fixed $n$ the tetrahedra can be matched preserving the multiset of six valences in each.

Let $j$ be the number of letters $B$ in $w$. Permuting the letters of $w$ does not change the multiset of isometry classes of the $3n$ tetrahedra. In particular, for fixed $n$ the volume $V_j=\operatorname{Vol}(M_w)$ depends only on $j$. We have $(3n-1)v_8<V_j<3nv_8$.

On the other hand, $M_w$ and $M_{w'}$ are homeomorphic if and only if $w'$ is a cyclic shift of $w$. The isometry group of $M_w$ is naturally isomorphic to the stabilizer of $w$ under cyclic shifts. The number of homeomorphism types of volume $V_j$ in this family is
\[
b(n,j)=\frac1n\sum_{d\mid\gcd(n,j)}\varphi(d)\binom{n/d}{j/d},
\]
where $\varphi$ is Euler's function.

The successive differences satisfy
\[
V_1-V_0>V_2-V_1>\cdots>V_n-V_{n-1}>0.
\]
Nevertheless, all $n$ differences have the same leading term: as $n\to\infty$ we have, uniformly for $0\le j<n$,
\[
V_{j+1}-V_j=\frac{2\pi^4}{n^4}\left(\frac1{25}-\frac1{169}\right)^2+O(n^{-6}).
\]
\end{theorem}

To interpret $j$ combinatorially, mark the local edges of valence $5n$. There is one such edge in each of $n$ tetrahedra and a pair in each of the remaining $2n$. Exactly $2j$ of these pairs are opposite. Thus in passing from $A^n$ to $B^n$ we replace $2n$ adjacent pairs by $2n$ opposite pairs without changing the multiset of valences in any tetrahedron. Summing over $j$, we find that the volume increases by
\[
V_n-V_0
=\frac{2\pi^4}{n^3}\left(\frac1{25}-\frac1{169}\right)^2+O(n^{-5}).
\]

The volume tells us how many $B$'s occur in $w$. To distinguish manifolds of the same volume we recover $w$, up to a cyclic shift, from the canonical decomposition of $M_w$.

In fact, if $M$ is orientable, the realization in Theorem~\ref{thm:main} is canonical as soon as $m\ge9$, by Proposition~\ref{prop:canonical} and the length estimate of Zhao \cite{Zhao}. (In Lemma~\ref{lem:nine} we give a direct proof of this estimate by summing over the faces containing a longest edge.) For the two-edge triangulations of Proposition~\ref{ex:main} it suffices to have $m\ge7$; see Corollary~\ref{cor:canonical}.

\subsection{The gluing equations}
One can construct geometric triangulations by gluing together suitable truncated tetrahedra \cite{Fujii,FMP}, or by subdividing the polyhedra in the decomposition of Epstein and Penner \cite{EP} or of Kojima \cite{Kojima}. In the latter case one has to take some care that the diagonals on paired faces agree. Luo, Schleimer and Tillmann \cite{LST} proved the existence of geometric ideal triangulations after passage to a finite cover. For results on particular families of cusped manifolds see \cite{Guer,GS,HP}.

Suppose now that the face pairings are prescribed. A natural first step towards solving Thurston's gluing equations \cite{Thurston} is to look for an angle structure. For ideal tetrahedra this leads to the Casson--Rivin volume principle \cite{FGue,Rivin94}. The existence of strict angle structures is closely related to normal surface theory (see, e.g., \cite{KR,LT,HRS,HRST}). For volume maximization on closed manifolds see Luo \cite{Luo07,Luo13}.

One should distinguish here between showing that $M$ is hyperbolic and showing that $\T$ is geometric. In the case of totally geodesic boundary, Zhang, Qiu and Yang \cite{ZQY} deduced the hyperbolicity of $M$ from the existence of an angle structure. (The proof in \cite{CFMP} proceeds instead by way of estimates for Dehn filling and essential surfaces \cite{Agol,Lack}.) On the other hand, there are veering triangulations of cusped manifolds which admit strict angle structures but are not geometric \cite{HIS,FTW}.

In our case there is no difficulty in finding a strict angle structure. Simply assign the angle $\ell_e=2\pi/d_e$ to each occurrence of $e$. This gives positive angles adding up to $2\pi$ about each edge of $\T$, and the three angles at any vertex of a tetrahedron add up to at most $6\pi/7<\pi$.

The six angles so obtained determine a hyperideal tetrahedron up to isometry \cite{BB,FP,LY} (see also \cite{Rivin96,Sch,Springborn} for related characterizations of polyhedra). But now consider two occurrences of the same edge $e$. We have arranged for the two dihedral angles to agree. The lengths, however, depend also on the other five angles in the respective tetrahedra, and need not agree.

If we prescribe lengths instead of angles the situation is reversed. Assign a length $L_e$ to each edge $e$ of $\T$. Provided the six lengths in each tetrahedron are realizable, the face pairings are automatically isometries by the right-angled hexagon formula \cite{Buser}. It now remains to choose the $L_e$ so that the dihedral angles about each edge add up to $2\pi$.

Following the work of Chow and Luo \cite{CL} on surfaces, Luo \cite{Luo} introduced a flow in the edge lengths to solve these equations. For related flows and their convergence see \cite{Xu,FG,FGHX,FGM}, and for the volume and its limiting behavior see \cite{Ushi,Rivin08}.

Luo and Yang \cite{LY} extended the covolume to a convex function on the entire nonnegative orthant. The extended equations, however, allow flat tetrahedra, as the examples in \cite{FL2,FLB} show.

Let us see where the hypothesis $m\ge10$ enters the argument of Feng, Ge and Hua \cite{FGH}. When $\cosh L_e=3$, their lower bound $\arccos(4/5)$ for the dihedral angles at a longest edge satisfies
\[
9\arccos(4/5)<2\pi<10\arccos(4/5),
\]
and so their argument hits a natural limit at valence ten (indeed, setting $\beta=\arccos(4/5)$, we have $\beta>\pi/5$ since $\cos(\pi/5)=(1+\sqrt5)/4$, while $\beta<\pi/3$ and $\cos(3\beta)=-44/125>-1/2$ give $3\beta<2\pi/3$). To handle the case of valence seven, we need to go beyond such bounds and use the entire link of a lifted edge to estimate each individual angle.

\subsection{Outline of the proof}
We now briefly sketch the proof of Theorem~\ref{thm:main}. Starting with the hyperbolic metric from \cite{CFMP}, we assign to each lifted edge $AB$ the hyperbolic distance $L$ between its two boundary planes, and normalize their disks at infinity to $|z|<1$ and $|z|>e^L$. For a tetrahedron $ABCD$, the arguments of the centers of the two remaining disks determine an angle at $AB$, but only modulo $2\pi$.

One could of course take the principal value of this angle for each tetrahedron incident to $AB$. But then it is not at all clear why these principal values should add up to $2\pi$, as opposed to some other multiple of $2\pi$.

Instead we follow the directed side $CD$ of the link of $AB$ on successive spheres in the universal cover. We project the resulting walk to the sphere at infinity and join its endpoints to the centers of the respective disks by straight line segments. The change of continuous argument along this path turns out to be independent of the choices made once the sphere is sufficiently large. We call this real number the \emph{turn} $\Omega(AB,CD)$. By Proposition~\ref{turn:lift} and Theorem~\ref{thm:turnbound} respectively, we have
\[
\sum_{CD}\Omega(AB,CD)=2\pi,\qquad
0.68|\Omega(AB,CD)|<2.1331<0.68\pi .
\]
The first assertion is a winding number calculation. The second, which takes considerably more work, shows in particular that we have taken the principal values after all.

To estimate a single turn we pass to logarithmic coordinates, comparing the change in argument along walks from $C$ to $D$ with the change in $\log|z|$ along walks across the annulus $1<|z|<e^L$. This is an area argument in the spirit of extremal length on networks \cite{Duffin,LP}, square tilings \cite{Schramm} and circle packings \cite{HeSch,RS}.

When $AB$ has valence seven, its link has only five vertices besides $C$ and $D$. To make use of all five we split the weight of each step of a walk among several detours on the next sphere. Now if two detours of weights $s$ and $t$ meet at a vertex, it is $(s+t)^2$ rather than $s^2+t^2$ which enters the area estimate. By keeping track of the cross terms $2st$ in a bilinear form we reduce the estimate for the weights to ten local inequalities. We obtain a further saving by projecting two edges issuing from a common vertex in slightly different directions. This allows us to exploit the separation of the disks at their other ends, which a purely radial projection would ignore.

It remains to rule out negative turns. To do this we straighten the boundary triangulation (passing to the orientation double cover if necessary). The point of the bound $|\Omega|<\pi$ is that the signed angles of the straightened triangles now agree with the turns, not just modulo $2\pi$. Thus if $2\pi k_x$ denotes the signed angle sum at $x$, the winding number calculation gives $k_x=1$ at every vertex. But by Lemma~\ref{turn:surface} the number of triangles whose orientation is reversed is precisely $\sum_x(1-k_x)$. Hence there are no folds and all the turns are positive. The realization respects the marking up to homotopy of pairs $(M,\partial M)$, so points of $\partial M$ may move within $\partial M$.

After recalling the length equations and the covolume functional in Section~\ref{sec:pre}, we construct the universal cover in Section~\ref{sec:cover} and define the turns in Section~\ref{turn:section}. The proof of the turn estimate has a combinatorial part (Section~\ref{sec:splitting}) and a geometric part (Section~\ref{sec:annulus}). We complete the proof of Theorem~\ref{thm:main} in Section~\ref{sec:main}.

Sections~\ref{sec:length} and~\ref{sec:volume} give the expansions for the edge lengths and the volume. In Section~\ref{sec:qua} we prove the volume inequality and estimate how much the volume increases when we require the lengths on paired faces to agree. Finally, to prove Theorem~\ref{thm:pairs} we compare the volumes in Section~\ref{sec:pairs} and use the canonical decomposition to distinguish the manifolds of equal volume in Section~\ref{sec:canonical}.

\section{Lengths and dihedral angles}\label{sec:pre}
We begin with the uniqueness assertion in Theorem~\ref{thm:main}. In fact the convexity of the covolume gives a little more: once we have a geometric solution, there can be no other positive solution of the angle equations, even if we allow flat tetrahedra. The same argument expresses the volume of $M$ as half the minimum of an energy functional.

Recall that an ideal triangulation $\T$ is specified by pairing the faces of a collection of model tetrahedra by affine maps. The two faces in a pair must be distinct, but may well belong to the same tetrahedron. Deleting small open neighborhoods of the vertices gives $M$, with the vertex links as its boundary components. The composition of the face pairings around any edge fixes each of its two ends (see Section~\ref{sec:cover}).

In a geometric realization we replace the model tetrahedra by compact truncated hyperideal tetrahedra and glue their lateral hexagons by isometries respecting the prescribed face pairings. The truncation triangles then form the totally geodesic boundary of $M$. We are thus in the compact case of the partially truncated tetrahedra of \cite{FP,CFMP}.

Now assign a positive length $L_e$ to each edge $e$ of $\T$, and write $L=(L_e)$. For each model tetrahedron $\sigma$ let $P_\sigma L$ denote the six lengths thus assigned to its edges (so that $L_e$ occurs once for each local edge of $\sigma$ representing $e$). Let us call $\sigma$ \emph{ordinary} at $L$ if these six lengths are the edge lengths of a nondegenerate compact truncated hyperideal tetrahedron. We write $\Theta_e(L)$ for the sum, over all occurrences of $e$, of the extended dihedral angles defined in \eqref{clip} below.

\begin{proposition}\label{prop:obstruction}
Suppose that $L$ gives a geometric realization of $\T$. Then $L$ is the only positive solution of the system $\Theta_e(L)=2\pi$ for all edges $e$. Furthermore, the energy $\cE$ defined in \eqref{energy} attains its minimum at $L$, and $\cE(L)=2\operatorname{Vol}(M)$.
\end{proposition}

\subsection{The angle of a tetrahedron}
We now recall how to compute the dihedral angles of a truncated hyperideal tetrahedron from its edge lengths. By symmetry it suffices to consider the edge $01$. Let $a,b,c,p,q,f$ denote the hyperbolic cosines of the lengths of $01,02,03,12,13,23$, respectively, and set
\[
 G=\begin{pmatrix}
 1&-a&-b&-c\\
 -a&1&-p&-q\\
 -b&-p&1&-f\\
 -c&-q&-f&1
 \end{pmatrix},\qquad \Delta=-\det G ,
\]
\[
\begin{aligned}
 R&=a^2+b^2+p^2+2abp-1,&S&=a^2+c^2+q^2+2acq-1,\\
 N&=bc+pq+a(bq+cp)-(a^2-1)f .
\end{aligned}
\]
Suppose first that $a>1$, so that the upper left $2\times 2$ block of $G$ has nonzero determinant $1-a^2$. The Schur complement of this block is
\[
 \begin{pmatrix}1&-f\\-f&1\end{pmatrix}
 +\frac{1}{a^2-1}
 \begin{pmatrix}b&p\\c&q\end{pmatrix}
 \begin{pmatrix}1&a\\a&1\end{pmatrix}
 \begin{pmatrix}b&c\\p&q\end{pmatrix}
 =\frac{1}{a^2-1}\begin{pmatrix}R&N\\N&S\end{pmatrix}.
\]
Taking determinants, we thus obtain
\begin{equation}\label{disc}
 RS-N^2=(a^2-1)\Delta ,
\end{equation}
which also holds when $a=1$, since both sides are polynomials in $a$.

When the tetrahedron is ordinary, $G$ is the Lorentzian Gram matrix of the outward unit normals to its four truncation planes \cite{Ratcliffe}. If we project the last two normals onto the orthogonal complement of the span of the first two, the resulting pair of vectors has the Schur complement above as its Gram matrix. On a section perpendicular to the edge $01$, these two projections point into the two lateral faces meeting along $01$, so the angle between them is the dihedral angle at $01$, with cosine $\varphi_{01}=N/\sqrt{RS}$. To extend this angle continuously to arbitrary nonnegative lengths, we follow Luo and Yang \cite{LY} and set
\begin{equation}\label{clip}
 \alpha_{01}=\arccos\bigl(\max\{-1,\min\{1,\varphi_{01}\}\}\bigr),
\end{equation}
with the remaining five angles obtained by relabeling. Notice that the denominators never vanish even on the closed orthant, thanks to the elementary lower bounds $R\ge(b+p)^2$ and $S\ge(c+q)^2$ (and their relabelings). At $a=1$, a direct computation gives $N=(b+p)(c+q)=\sqrt{RS}$, and hence $\alpha_{01}=0$. For strictly positive lengths, all six ratios lie in $(-1,1)$ precisely in the ordinary case \cite{LY,FGH}; in view of \eqref{disc}, this is equivalent to the condition $\Delta>0$. Observe also that whenever $\Delta>0$, even if some of the edge lengths vanish, we see from \eqref{disc} (the $\ell_{01}=0$ case being trivial, as $\alpha_{01}=0$) that
\begin{equation}\label{sine}
 \sin\alpha_{01}=\sinh\ell_{01}\sqrt{\Delta/(RS)} .
\end{equation}

\subsection{Covolume}
For an ordinary tetrahedron with edge lengths $\ell=(\ell_{ij})$, the Schläfli formula \cite{Luo,LY} gives the covolume and its differential as
\[
 \cov(\ell)=2\operatorname{Vol}(\ell)+\sum_{i<j}\ell_{ij}\alpha_{ij},
 \qquad
 \mathrm d\cov=\sum_{i<j}\alpha_{ij}\,\mathrm d\ell_{ij}.
\]
By a result of Luo \cite{Luo}, the Hessian of $\cov$ is positive definite on the space of ordinary tetrahedra. Furthermore, Luo and Yang \cite{LY} extended $\cov$ to the closed orthant of nonnegative lengths as a convex $C^1$ function whose partial derivatives are given by \eqref{clip} and its permutations. Let us now define the energy functional
\begin{equation}\label{energy}
 \cE(L)=\sum_{\sigma}\cov(P_\sigma L)-2\pi\sum_e L_e,\qquad
 \partial_e\cE(L)=\Theta_e(L)-2\pi ,
\end{equation}
where the formula for $\partial_e\cE(L)$ follows from the chain rule (each row of $P_\sigma$ selecting the edge $e$ contributes its local dihedral angle to $\Theta_e(L)$).

\begin{proof}[Proof of Proposition~\ref{prop:obstruction}]
Suppose that $L$ realizes $\T$ geometrically. Then $\Theta_e(L)=2\pi$ for all $e$, and so by \eqref{energy} we have $D\cE(L)=0$. Thus $L$ minimizes $\cE$ by convexity. To compute this minimum, observe that for each edge $e$ the terms $\ell_{ij}\alpha_{ij}$ arising from the various occurrences of $e$ add up to $L_e\Theta_e(L)=2\pi L_e$. Summing in $e$ and subtracting $2\pi\sum_e L_e$, we obtain $\cE(L)=2\operatorname{Vol}(M)$.

Now suppose that $L'\ne L$ is a second positive solution of the angle equations. Then $L'$ also minimizes $\cE$, and so $\cE$ is constant on the line segment joining $L$ to $L'$ (cf.~\cite{LY}). On the other hand, for any nonzero $v$ we have
\[
 D^2\cE(L)[v,v]=\sum_\sigma D^2\cov(P_\sigma L)[P_\sigma v,P_\sigma v]>0 .
\]
Indeed, as every tetrahedron is ordinary at $L$, all the summands are nonnegative by Luo's result, and if $v_e\ne0$ then every tetrahedron containing $e$ gives a strictly positive summand. Taking $v=L'-L$ we obtain a contradiction. (Note that we need positive definiteness only at $L$; the tetrahedra at $L'$ need not be ordinary.)
\end{proof}

\section{The universal cover and the lengths of the edges}\label{sec:cover}

We begin the proof of Theorem~\ref{thm:main}. Throughout this proof we assume that every edge of $\T$ has valence at least seven. Given a lift of an edge of $\T$ to the universal cover $K$ of $M$, we would like to know that its two ends lie on distinct components of $\partial K$ (which we shall shortly identify with hyperbolic planes). For this, and also to keep track of the link of the edge on a succession of spheres, it is convenient to construct $K$ directly from the face pairings of $\T$.

Let $B$ be a simplicial $3$-ball, all of whose vertices lie on $\partial B$. Thus the link of each vertex is a disk, and on truncating the vertices we again obtain a $3$-ball, with one truncation disk for each vertex. If $e$ is an edge of $\partial B$, we refer to the number of tetrahedra of $B$ containing $e$ as the \emph{current valence} of $e$.

\begin{proposition}\label{prop:cover}
Starting with the full star of an edge of $\T$, we can construct a sequence of simplicial $3$-balls $B_j$ as above whose truncations $K_j$ satisfy
\[
 K_0\subset K_1\subset\cdots,\qquad K=\bigcup_{j\ge0}K_j,
\]
with every compact subset of $K$ contained in $\operatorname{int}_K K_j$ for all sufficiently large $j$. The vertices of $\bigcup_{j\ge0} B_j$ are in one-to-one correspondence with the components of $\partial K$. Furthermore, if we set $F_j=\partial B_j$, then every edge of $F_j$ has current valence at most three, and $F_{j+1}$ can be identified with a subdivision of $F_j$ fixing all the vertices of $F_j$.
\end{proposition}

\begin{proof}
We label each tetrahedron in our construction by identifying it simplicially with one of the model tetrahedra of $\T$ (before making the face identifications). For each edge of $\T$ the face pairings give a cyclic list of local edges of the model tetrahedra, which we call the edge cycle.

Observe that the return map obtained by going once around an edge cycle must fix the edge pointwise. For suppose that it interchanged the two ends. If we go twice around the cycle before closing up, the link of the midpoint is then a $2$-sphere, with the two directions along the edge as poles. The involution interchanging the two circuits interchanges the poles and rotates the equator by half a turn, and is thus just the antipodal map in suspension coordinates. But then the link of the midpoint in $M$ would be a projective plane rather than a $2$-sphere, a contradiction.

Fix an edge of $\T$ of valence $d$. We take $B_0$ to be the join of a segment $AB$ with a cycle of $d$ distinct vertices (the ring), labeling the $d$ tetrahedra in the order prescribed by the edge cycle. On $F_0$ the edges of the ring have current valence one, and the edges joining $A$ or $B$ to the ring have current valence two. Also, at each edge of $F_0$ the tetrahedra already present occupy an interval in the prescribed edge cycle. We shall preserve this last property as we proceed, though we shall have to allow the current valence to be as large as three.

Suppose now that we have constructed $B_j$. Across each face of $F_j$ we attach the tetrahedron prescribed by the face pairing, using a different new apex for each face. Consider what this does at an edge $uv$ of $F_j$, of current valence $a\le 3$ and prescribed valence $D_{uv}\ge 7$. We have extended our interval of $a$ tetrahedra by one tetrahedron at either end. To complete the cycle we take the join of $uv$ with a path
\[
 z_0 z_1\cdots z_r,\qquad r=D_{uv}-a-2\ge7-3-2=2 .
\]
Here $z_0$ and $z_r$ are the apices of the two tetrahedra just attached at $uv$, and $z_1,\ldots,z_{r-1}$ are new vertices, chosen separately for each $uv$. (We never identify two vertices merely because they have the same label.) We attach the join along $uvz_0\cup uvz_r$, labeling the tetrahedra $uvz_{i-1}z_i$, $1\le i\le r$, in order by the remaining $r$ terms of the cycle. To see that the labelings agree under the face pairing at $uvz_r$, it suffices to check that they agree on $u$ and $v$ (as this forces agreement on $z_r$ also). But this is precisely our observation about the return map.

Let us check that we can make these attachments in any order. Each join is a $3$-ball, and the two attaching triangles form a disk in its boundary. The point here is that $r\ge2$, so that $z_0z_r$ is not an edge of the path. Thus any simplex of the join not in the attaching disk contains at least one of $z_1,\ldots,z_{r-1}$, and so cannot have occurred at any earlier stage of the construction. Also, the attaching disks have disjoint interiors. For instance, if $z$ is the apex over $uvw$, the disks for $uv$ and $uw$ meet precisely in $uz$, a boundary edge of both disks. Attaching one join thus leaves all the other disks on the boundary. We are therefore gluing two $3$-balls along a disk in their boundaries at each step, and so $B_{j+1}$ is again a $3$-ball.

\begin{figure}[htbp]
\centering
\setlength{\unitlength}{0.98pt}
\begin{picture}(410,109)(0,0)
\small
\linethickness{0.45pt}
\multiput(0,0)(140,0){3}{%
\Line(15,54)(65,90)\Line(65,90)(115,54)
\Line(15,54)(65,18)\Line(65,18)(115,54)
\put(15,54){\circle*{3}}\put(115,54){\circle*{3}}
\put(65,90){\circle*{3}}\put(65,18){\circle*{3}}
\put(7,54){\makebox(0,0){$u$}}\put(123,54){\makebox(0,0){$v$}}
\put(65,100){\makebox(0,0){$z_0$}}}
\put(65,8){\makebox(0,0){$z_r$}}
\put(205,8){\makebox(0,0){$z_4$}}
\put(345,8){\makebox(0,0){$z_2$}}
\linethickness{0.95pt}
\Line(15,54)(115,54)
\Vector(131,54)(142,54)
\linethickness{0.45pt}
\Line(205,18)(205,90)
\Line(155,54)(205,36)\Line(205,36)(255,54)
\multiput(205,36)(0,18){3}{\circle*{3}}
\multiput(155,54)(4,0){25}{\line(1,0){2}}
\linethickness{1pt}
\Line(155,54)(205,72)\Line(205,72)(255,54)
\put(214,76){\makebox(0,0){$w$}}
\linethickness{0.45pt}
\Line(345,18)(345,90)
\Line(295,54)(395,54)
\put(345,54){\circle*{3}}
\put(335,63){\makebox(0,0){$z_1$}}
\footnotesize
\multiput(315,77)(60,0){2}{\makebox(0,0){$3$}}
\multiput(315,31)(60,0){2}{\makebox(0,0){$3$}}
\multiput(324,46)(42,0){2}{\makebox(0,0){$2$}}
\multiput(352,36)(0,36){2}{\makebox(0,0){$1$}}
\end{picture}
\caption{Left, the attaching disk. In the middle, $r=4$, the old $uv$ is dashed and $uwv$ is one possible detour. Right, $a=3$, $D_{uv}=7$ and $r=2$. The numbers are the new current valences.}\label{fig:quad}
\end{figure}
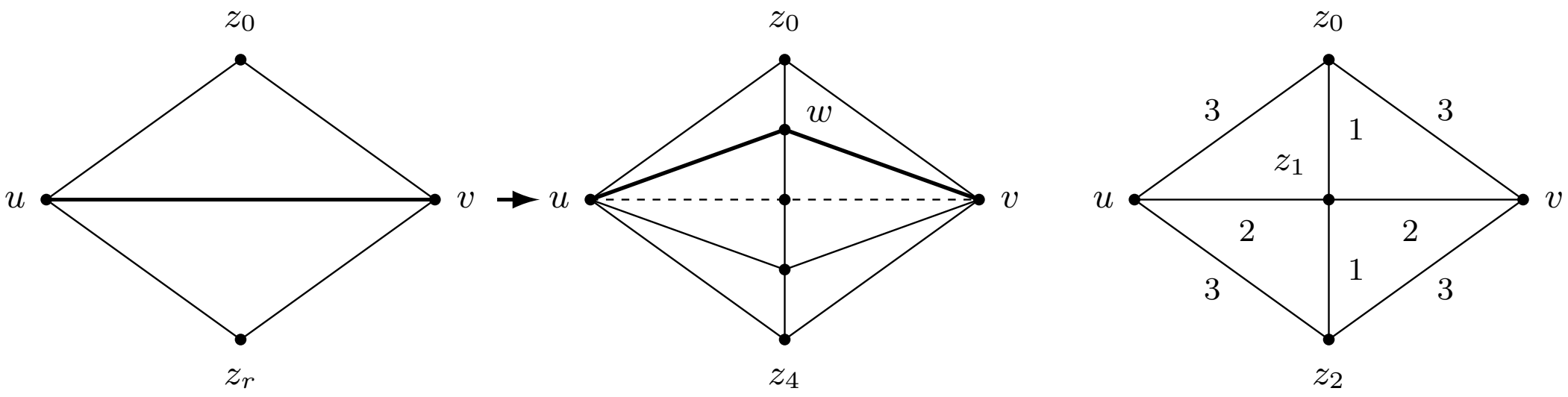

The new boundary over $uv$ consists of the triangles $uz_{i-1}z_i$ and $vz_{i-1}z_i$. Each contains an interior vertex of the path, even when $r=2$ (Figure~\ref{fig:quad}). Here we need the bound seven. If $D_{uv}=6$ and $a=3$, then $r=1$, and $uz_0z_1$ would join two apices with no intervening vertex. We shall use this separation of the apices in Lemma~\ref{ch:real}, when we consider which edges of a given face can simultaneously carry flow.

Observe that all the vertices of $B_{j+1}$ lie on $F_{j+1}$, and that by the face pairings the tetrahedra about each new edge again form a consecutive interval in the prescribed cycle. We claim that the current valences on $F_{j+1}$ are again at most three. Indeed, an interior vertex of the path occurs only in the join over $uv$. Thus $z_{i-1}z_i$ ($1\le i\le r$) lies in just one tetrahedron $uvz_{i-1}z_i$, and $xz_i$ ($x\in\{u,v\}$, $0<i<r$) in just two, $uvz_{i-1}z_i$ and $uvz_i z_{i+1}$. It remains to consider the edges joining an old vertex to an apex, say $uz_0$. But if $uvw$ is the old face corresponding to $z_0$, then $uz_0$ lies in $uvwz_0$ and in one tetrahedron from each of the joins over $uv$ and $uw$, giving a current valence of three as desired.

To see that $F_{j+1}$ can be identified with a subdivision of $F_j$ fixing all the old vertices, place each new apex in the interior of the corresponding face of $F_j$ and join it to the three vertices of that face. Now consider the quadrilateral formed by the two triangles $uvz_0$ and $uvz_r$ on either side of an old edge $uv$ (see Figure~\ref{fig:quad}, left). Here we use the fact that $r\ge2$ once more, as it allows us to place an interior vertex $z_k$ of the path on the open segment $uv$. Place the remaining interior vertices, if any, in order along $z_0z_k$ and $z_kz_r$. Coning the path to $u$ and $v$ now gives precisely the triangles $uz_{i-1}z_i$ and $vz_{i-1}z_i$ of $F_{j+1}$, with the old edge $uv$ subdivided into $uz_k$ and $z_kv$. Note also that this identification preserves orientation. Indeed, each attachment replaces an attaching disk on the boundary sphere while leaving its complement fixed, and so preserves the oriented rim of that disk as seen from the complementary disk.

Let us now turn to the covering property. We truncate all model tetrahedra compatibly and give $K_\infty=\bigcup_j K_j$ the cell topology. Labelings define a map to $M$. We use flags of incident cells, distinguishing all local occurrences. For example, if the local edges $01$ and $23$ of $T$ have the same image, the two flags
\[
  01<012<T,\qquad 23<023<T
\]
still contribute separate flags $e_{01}<H_{012}<T'$ and $e_{23}<H_{023}<T'$ after truncation. Here $e_{ij}$ is a shortened edge, $H_{ijk}$ a hexagon and $T'$ a truncated tetrahedron.

For a given occurrence upstairs, its faces are prescribed by its model. As for the cofaces, we see from the construction that the sectors about each cell are given by the following table.
\[
\begin{array}{l|l}
\text{cell}&\text{sectors in its star}\\ \hline
\text{truncated tetrahedron}&\text{one}\\
\text{lateral hexagon}&\text{two, prescribed by the pairing}\\
\text{shortened edge}&\text{one full edge cycle}\\
\text{truncation triangle}&\text{one half-ball}\\
\text{side of a truncation triangle}&\text{two sectors of a half-ball}\\
\text{vertex of a truncation triangle}&\text{one full cycle at an end of the edge}
\end{array}
\]
For instance, when we attach the prescribed tetrahedron across a boundary face, we supply the missing sector both at the hexagon and at each of its three sides on the truncation triangles. At a boundary edge, the tetrahedra already present occupy an interval in the prescribed cycle. In completing this cycle we also complete the cycle at each end of the edge, since the return map fixes the two ends separately. Notice that for any given cell we obtain all the indicated sectors after finitely many attachments, and no subsequent attachment meets the relative interior of the cell.

To see that every model tetrahedron occurs in $K_\infty$, join an interior point of one of the initial tetrahedra to an interior point of the given tetrahedron by a path in the interior of $M$. Moving the path off the edges, we need only follow the successive face pairings along the path.

Now fix a cell $c$ of $M$ and a lift $\widetilde c$ of $c$ to $K_\infty$. We claim that every local flag through $c$ lifts uniquely to a flag through $\widetilde c$. Indeed, choose a sector at $c$ in which the flag occurs. By the above table there is precisely one corresponding sector at $\widetilde c$, and the labeling tells us how to lift the flag in this sector. If the flag occurs in several sectors, we can pass from one to another across faces containing the flag, and the lift does not change in doing so, by the face pairings. Here it is important that we specify the local incidences, since two faces of the same simplex downstairs may have the same image.

Let $U_c$ denote the open star of the barycenter of $c$ in the barycentric subdivision, and similarly for $U_{\widetilde c}$. Since the above correspondence commutes with deleting entries from a flag, $U_{\widetilde c}$ maps homeomorphically onto $U_c$. The inverse image of $U_c$ is the union of the $U_{\widetilde c}$ over all lifts $\widetilde c$ of $c$, and this union is disjoint since no flag contains two cells of the same dimension. Thus $K_\infty\to M$ is a covering.

The description of the stars also shows that $K_\infty$ is locally finite. Thus a compact subset of $K_\infty$ meets only finitely many closed cells, and by taking $j$ sufficiently large we can arrange that all these cells, together with the cells incident to them, lie in $K_j$. In particular the compact set lies in $\operatorname{int}_{K_\infty} K_j$. Applying this to the image of a loop, we see that the loop contracts in $K_j$, since $K_j$ is a ball. We may thus identify $K_\infty$ with the universal cover $K$, the identification being unique once we prescribe the image of one lifted labeled tetrahedron.

It remains to identify the components of $\partial K$. For each vertex of $\bigcup_j B_j$ the successive truncation disks at that vertex are nested, and hence their union is connected. Conversely, suppose that two truncation triangles lie in the same component of $\partial K$. Joining them by a path in this component and taking $j$ sufficiently large, we see that both triangles and the path lie in $\partial K_j\cap\partial K$. But the components of this last set are precisely the truncation disks of $K_j$, so that the two triangles come from the same vertex. Since the truncation triangles cover $\partial K$, this gives the desired bijection.
\end{proof}

\subsection{The boundary planes}

We first observe that every component $S_0$ of $\partial M$ has negative Euler characteristic. Indeed, let $V,E,F$ denote the numbers of vertices, sides and triangles respectively in the induced triangulation of $S_0$. The number $d_x$ of triangle corners at a vertex $x$ is just the valence of the edge of $\T$ ending at $x$, and is thus at least seven. Summing over $x$ and counting both ends of each side (even if they coincide), we obtain
\[
  \sum_{x\in S_0^{(0)}}d_x=3F=2E,\qquad
  6\chi(S_0)=\sum_{x\in S_0^{(0)}}(6-d_x)<0 .
\]
It now follows from the hyperbolization theorem of Costantino, Frigerio, Martelli and Petronio \cite{CFMP} that $M$ admits a compact hyperbolic metric with totally geodesic boundary. We shall work with the lift of this metric to $K$. Note that we are not yet asserting that $\T$ is geometric; at this stage we regard the lifted truncated tetrahedra simply as topological cells.

To see how $K$ sits in $\mathbb H^3$, let us double $M$ along $\partial M$ and pass to the universal cover $\mathbb H^3$ of the double. The inverse image of the doubling surface is a disjoint union of complete hyperbolic planes. In fact, by compactness the doubling surface has a normal collar of some radius $\epsilon>0$. Lifting this collar, we see that the $\epsilon$-neighborhoods of the planes are disjoint, so that any two distinct planes are at distance at least $2\epsilon$ from one another.

Let $C$ be a chamber lying over the interior of one of the two copies of $M$. We claim that $\overline C$ is the intersection of all the closed half-spaces bounded by the lifted planes and containing $C$. One inclusion is clear. For the other, fix $p\in C$ and let $q$ be any point of this intersection. Then the geodesic segment from $p$ to $q$ cannot meet any of the planes except possibly at $q$, and hence $q\in\overline C$. Thus $\overline C$ is convex, and as it covers $M$ we may identify it with $K$.

Observe finally that if a lifted plane $P$ meets $K$, then the whole of $P$ lies in $K$. Indeed, each of the above half-spaces contains either all of $P$ or none of it, since $P$ is connected and disjoint from every other lifted plane.

For each vertex $i$ of Proposition~\ref{prop:cover}, let $Q_i$ denote the boundary plane of $K$ associated to $i$, and let $\Omega_i$ be its open disk at infinity on the side away from $K$. Since each plane $Q_i$ lies on the inner side of every other boundary plane, the outer half-spaces are mutually disjoint. In fact, even the closed disks at infinity cannot meet, as tangency at infinity would force the distance between two distinct planes to vanish (contradicting the $2\epsilon$ separation established above). Observe that for any $o\in\operatorname{int} K$, radial projection from $o$ identifies $Q_i$ with $\Omega_i$: every geodesic ray from $o$ ending in $\Omega_i$ crosses $Q_i$ precisely once, while its segment up to that crossing misses all other boundary planes.

We now pass to the hyperboloid model of $\mathbb H^3$ with the Lorentzian inner product $\langle x,y\rangle=\sum_{a=1}^3 x_a y_a-x_4 y_4$, and let $v_i$ be the outward unit spacelike normal to $Q_i$. We then have
\[
 K=\bigcap_i\{x\in\mathbb H^3:\langle x,v_i\rangle\le0\},\qquad
 -\langle v_i,v_j\rangle=\cosh\operatorname{dist}(Q_i,Q_j)
                  \quad(i\ne j).
\]
The first identity is just the half-space description of $K$ given above. To see the second, it suffices to work in the Lorentzian two-plane containing the common perpendicular to $Q_i$ and $Q_j$ (see \cite{Ratcliffe}). Note that as we traverse this perpendicular from $Q_i$ to $Q_j$, the unit tangent is $-v_i$ at $Q_i$ and $v_j$ at $Q_j$.

Now let $e$ be an edge of $\T$, and let $AB$ be any lift of $e$. We define the hyperbolic length of $e$ by
\begin{equation}\label{cover:length}
                    L_e=\operatorname{dist}(Q_A,Q_B)>0 .
\end{equation}
Indeed, applying Proposition~\ref{prop:cover} with $AB$ as the initial edge, we see that $Q_A$ and $Q_B$ are distinct, so that in fact $L_e\ge 2\epsilon$. Changing the lift merely applies a deck transformation to both planes, and reversing the orientation of the lift interchanges them. Thus $L_e$ is well defined.

We also record for later use that the lifted truncated cells have uniformly bounded diameter, since up to deck transformations there are only finitely many such cells and each is compact.

\section{The turn along an edge of the link}\label{turn:section}

Fix a lift $AB$ of an edge $e$ of valence $d$. We wish to measure the \emph{turn} about $AB$ as we go from one vertex $C$ of the link of $AB$ to the next vertex $D$.

Let us first specify the direction in which we go around the link. Fix an orientation of $K$ and orient $\mathbb H^3$, the $K_j$ and the untruncated balls $B_j$ accordingly. We give $\partial K$, $\partial K_j$, $F_j=\partial B_j$ and $S=\partial_\infty\mathbb H^3$ the induced boundary orientations (outward normal first). Label the vertices of the link in cyclic order as $P_0,\ldots,P_{d-1}$, with the convention that $[A,P_i,P_{i-1}]$ is positively oriented on $F_0$ (indices are taken modulo $d$). Thus the directed edges $P_iP_{i-1}$ run once around the boundary of the disk of triangles at $A$ in the positive direction. We shall call each such directed edge a \emph{branch}. Fix one of these branches $CD$, say $C=P_0$ and $D=P_{d-1}$.

Let $a,b$ be the ideal endpoints of the common perpendicular to $Q_A$ and $Q_B$, with $a\in\Omega_A$ and $b\in\Omega_B$. Choose an orientation-preserving M\"obius coordinate $z$ on $S$ in which these two poles are $0$ and $\infty$, respectively. By dilating $z$ we may arrange that
\[
        \Omega_A=\{|z|<1\},\qquad
        \Omega_B=\{|z|>e^L\}\cup\{\infty\},\qquad L=L_e.
\]
Indeed, in the upper half-space model $Q_A$ and $Q_B$ are hemispheres centered at the origin, and the distance between them along the vertical axis is the logarithm of the ratio of their radii. For $i\ne A,B$ let $z_i$ denote the Euclidean center of $\Omega_i$.

Observe that the four planes $Q_A,Q_B,Q_C,Q_D$ already give us the turn modulo $2\pi$, namely $\arg(z_D/z_C)$. For our purposes, however, we need the turn as a real number. If we were given a path from $z_C$ to $z_D$ in $S\setminus\{a,b\}$, we could simply follow the argument continuously along this path and take its total change. We shall in fact obtain many such paths from the spheres $F_j$ of Proposition~\ref{prop:cover}. The point is that for $j$ sufficiently large they all give the same answer.

We construct a walk from $C$ to $D$ on each $F_j$ inductively. On $F_0$ we take the single edge $C\to D$. Given a walk on $F_j$, we obtain one on $F_{j+1}$ by replacing each directed edge $uv$ of the walk by a detour $uwv$, where $w$ is any vertex of the path over $uv$ (in particular, either of the two apices is allowed). Since $C,D\notin\{A,B\}$ and we only insert new vertices, none of these walks visits $A$ or $B$.

To draw the walk on $\partial K_j$, we identify $F_j$ with $\partial K_j$ as follows. In each truncation disk choose an interior point to represent the corresponding vertex of $F_j$, and join it to the ends of the shortened boundary edges, in their cyclic order, by arcs in the disk meeting only at the chosen point. Each triangle of $F_j$ now corresponds to the hexagon left after truncation together with one sector in each of the three adjacent disks. We take the identity on the hexagon and map the three corners of the triangle onto the three sectors. This identification preserves orientation, as one sees by restricting to the interior of the hexagon.

Now fix $o\in\operatorname{int} K$. For $j$ sufficiently large we have $o\in\operatorname{int} K_j$, and we project the walk on $\partial K_j$ radially from $o$ to $S$. The initial and final points of the projected walk lie in $\Omega_C$ and $\Omega_D$, respectively, but need not be the centers of these disks. We therefore complete the projection by adjoining the straight line segment from $z_C$ to the initial point and that from the final point to $z_D$.

\begin{proposition}\label{turn:lift}
For all sufficiently large $j$ the completed projections avoid $a$ and $b$. The change in argument along any such path, with the argument chosen continuously, is independent of $j$, of the choices made in constructing the path, and of $o$. Denoting this common value by $\Omega(AB,CD)$, we have
\[
 \Omega(AB,CD)\equiv\arg(z_D/z_C)\pmod{2\pi},\qquad
 \sum_{i=0}^{d-1}\Omega(AB,P_iP_{i-1})=2\pi .
\]
\end{proposition}

\begin{proof}
Let the rays from $o$ to $a$ and $b$ leave $K$ at $p_A\in Q_A$ and $p_B\in Q_B$, respectively. By Proposition~\ref{prop:cover} there is $j_0$ such that
\[
        R=[o,p_A]\cup[o,p_B]\subset\operatorname{int}_K K_j
                         \qquad(j\ge j_0).
\]
The two endpoints lie in the interiors of the truncation disks $D_A^j,D_B^j$ and $R\cap\partial K_j=\{p_A,p_B\}$. In fact, the open segments are in $\operatorname{int} K$ and near each endpoint $K_j$ contains a relative neighborhood in $K$. It follows that radial projection on $\partial K_j$ has exactly one preimage of each pole and is an orientation-preserving local homeomorphism there, since the ray crosses the plane transversely outwards. We have used exhaustion only on the two segments of $R$, and elsewhere the projection may have multiple points in a fiber. We represent $A,B$ on $\partial K_j$ by $p_A,p_B$, respectively.

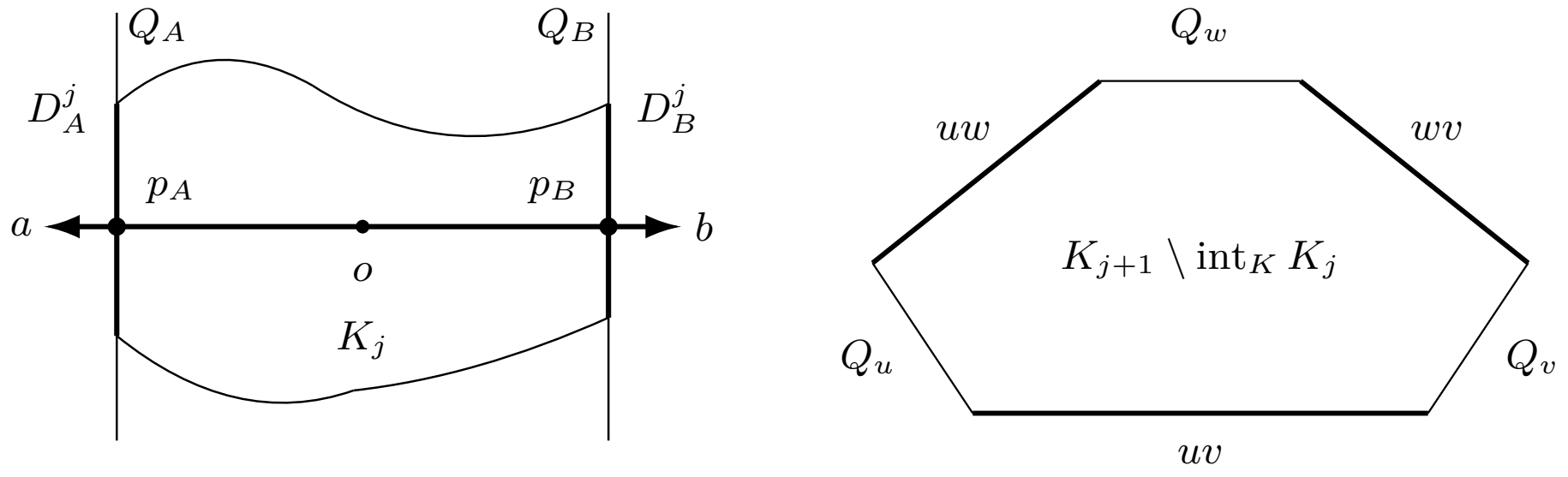
\begin{figure}[htbp]
\centering
\setlength{\unitlength}{1pt}
\begin{picture}(357,109)(0,0)
\small
\linethickness{0.47pt}
\Line(36,8)(36,102)\Line(144,8)(144,102)
\qbezier(36,31)(62,10)(88,19)
\qbezier(88,19)(115,22)(144,35)
\qbezier(36,82)(56,99)(79,86)
\qbezier(79,86)(110,66)(144,82)
\Line(21,55)(159,55)
\put(90,55){\circle*{3}}\put(90,45){\makebox(0,0){$o$}}
\put(15,55){\makebox(0,0){$a$}}\put(165,55){\makebox(0,0){$b$}}
\put(36,55){\circle*{4}}\put(144,55){\circle*{4}}
\put(48,63){\makebox(0,0){$p_A$}}\put(132,63){\makebox(0,0){$p_B$}}
\put(23,81){\makebox(0,0){$D_A^j$}}\put(157,81){\makebox(0,0){$D_B^j$}}
\put(90,30){\makebox(0,0){$K_j$}}
\put(45,99){\makebox(0,0){$Q_A$}}\put(135,99){\makebox(0,0){$Q_B$}}
\linethickness{1.15pt}
\Line(36,31)(36,82)\Line(144,35)(144,82)
\Vector(90,55)(20,55)\Vector(90,55)(160,55)
\linethickness{0.43pt}
\Line(224,14)(202,47)\Line(202,47)(252,87)
\Line(252,87)(296,87)\Line(296,87)(346,47)
\Line(346,47)(324,14)\Line(324,14)(224,14)

\put(274,5){\makebox(0,0){$uv$}}
\put(274,99){\makebox(0,0){$Q_w$}}
\put(201,26){\makebox(0,0){$Q_u$}}
\put(347,26){\makebox(0,0){$Q_v$}}
\put(222,76){\makebox(0,0){$uw$}}
\put(326,76){\makebox(0,0){$wv$}}
\put(274,48){\makebox(0,0){$K_{j+1}\setminus\operatorname{int}_K K_j$}}
\linethickness{1.1pt}
\Line(202,47)(252,87)\Line(296,87)(346,47)
\Line(324,14)(224,14)
\end{picture}
\caption{Left, the two rays with $o$ on the common perpendicular. Right, the truncated triangle used to pass between spheres. Its three truncation sides lie in $Q_u,Q_v,Q_w$.}\label{fig:two-rays}
\end{figure}

Let us first fix $j$ and identify $F_j$ with a subdivision of $F_0$. Observe that $uv$ and any detour $uwv$ lie in the closed quadrilateral with $u,v$ as one pair of opposite vertices and the two apices as the other (see Figure~\ref{fig:quad}). Now $A$ or $B$ may well be the third vertex of an old face containing $uv$, but the only old vertices in the quadrilateral are $u$ and $v$. Thus if $u,v\notin\{A,B\}$ we may deform $uwv$ back to $uv$ inside this quadrilateral, keeping the endpoints fixed. Undoing the detours in reverse order, we see that the walks on $F_j$ obtained from $CD$ are all homotopic to $CD$, and hence to one another, in $F_j\setminus\{A,B\}$ relative to $C$ and $D$. For $j\ge j_0$, since $p_A$ and $p_B$ are the only preimages of $a$ and $b$ on $\partial K_j$, this homotopy projects radially into $S\setminus\{a,b\}$. Note also that at every vertex other than $A$ and $B$, the truncation disk projects into a simply connected disk in $S\setminus\{a,b\}$ (namely, the corresponding disk at infinity); altering the chosen point or the connecting arcs inside any of these disks therefore has no effect on the change of argument of the completed path.

We now compare walks on consecutive spheres $F_j$ and $F_{j+1}$ by using the actual triangle $uvw$ in the newly added layer (see Figure~\ref{fig:two-rays}). When $w$ is an internal vertex of the path over $uv$, this triangle separates two consecutive tetrahedra of the join; when $w$ is one of the two apices, it is instead an attaching face of the join, shared with the tetrahedron glued onto an old face of $F_j$. In either case the hexagon obtained by truncating $uvw$ lies in $K_{j+1}\setminus\operatorname{int}_K K_j$, since every point of the hexagon can be approached from outside $K_j$ through the interior of one of the new tetrahedra. In particular the hexagon misses $R$ for $j\ge j_0$. So do the three planes $Q_u,Q_v,Q_w$, since $R$ meets $\partial K$ only at $p_A,p_B$ and $u,v,w\notin\{A,B\}$.

We may thus push the shortened edge $uv$ across the hexagon onto the other five sides, keeping its endpoints fixed. Absorbing the two sides in $Q_u$ and $Q_v$ into the connecting arcs at $u$ and $v$, and deforming the side in $Q_w$ to pass through the chosen point at $w$, we obtain precisely the detour $uwv$. On projecting radially and adjoining the segments at $z_C$ and $z_D$ we obtain a homotopy in $S\setminus\{a,b\}$ relative to $z_C,z_D$. In view of the preceding argument on a single sphere, the homotopy class of the completed path is independent both of $j\ge j_0$ and of the choice of detours. Thus $\Omega(AB,CD)$ is well defined, and the congruence modulo $2\pi$ follows from the fact that the path runs from $z_C$ to $z_D$.

To see that the choice of $o$ is immaterial, let $o$ vary along a path joining two given points of $\operatorname{int} K$. The point here is that we may choose $j_0$ uniformly along this path. Indeed, the rays to $a,b$ meet $Q_A,Q_B$ transversely, so that $p_A,p_B$ depend continuously on $o$. The union of the sets $R=[o,p_A]\cup[o,p_B]$ is thus compact, and the assertion follows from Proposition~\ref{prop:cover}. Now fix $j\ge j_0$. As the walk on $\partial K_j$ misses the two truncation disks in which $p_A,p_B$ move, we may keep this walk fixed. The completed projections then give a homotopy in $S\setminus\{a,b\}$ with $z_C,z_D$ fixed, as desired.

Finally, let us add up the turns associated to the $d$ sides $P_iP_{i-1}$ of the ring, using the same representative of $P_i$ on $\partial K_j$ for the two walks meeting at $P_i$. The two segments at $z_{P_i}$ then cancel, being traversed in opposite directions. Thus it suffices to show that the projection of the resulting closed walk winds once about $a$ in the positive direction.

But on $F_0$ the ring bounds the positively oriented disk of triangles at $A$, and is thus homologous in $F_0\setminus\{A,B\}$ to a small positively oriented circle about $A$. By the subdivision homotopies the same is true of our closed walk on $F_j$. Now let $\rho_j\colon F_j\simeq\partial K_j\to S$ denote radial projection. Since $p_A,p_B$ are the unique preimages of $a,b$, respectively, and the local degree of $\rho_j$ at $p_A$ is $+1$, the induced map
\[
 (\rho_j)_*\colon H_1(F_j\setminus\{A,B\},\mathbb Z)
       \longrightarrow H_1(S\setminus\{a,b\},\mathbb Z)
\]
takes the class of this circle to the positive generator about $a$. This gives the desired sum of $2\pi$.
\end{proof}

We remark that $\Omega(BA,DC)=\Omega(AB,CD)$. Indeed, the two disks of triangles at $A$ and $B$ induce opposite orientations on their common boundary, so that on replacing $AB$ by $BA$ we must also reverse the walk from $C$ to $D$. Reversing the walk negates the change of argument, but so does the change of coordinates $f(z)=e^{L+i\theta}/z$ ($\theta\in\mathbb R$) which interchanges $a$ and $b$.

There is a minor point here in that $f$ need not take the center of a disk to the center of its image. However, if the disk has center $z$ and radius $s<|z|$, a short computation gives the center of the image disk as
\[
        \frac{e^{L+i\theta}\bar z}{|z|^2-s^2}
          =\frac{|z|^2}{|z|^2-s^2} f(z).
\]
This is a positive multiple of $f(z)$. Thus we may join $f(z)$ to the new center by a radial segment and then straighten the completing arc in the image disk without affecting the change of argument. The two changes of sign therefore cancel.

\section{Splitting flows on the expanding spheres}\label{sec:splitting}

By Proposition~\ref{turn:lift}, all the walks from $C$ to $D$ obtained by taking successive detours give the same turn. Thus in estimating $\Omega(AB,CD)$ we can average over these walks instead of trying to select a particularly good one. We shall also need a similar average over walks from $A$ to $B$. In either case a walk may visit a vertex more than once, and it is the expected number of visits to each new vertex, rather than the probability of visiting it, that we shall need to control.

Here and in the sequel all terminating decimals denote exact rational numbers.

Fix an edge $AB$ of valence $d\ge7$ and a branch $CD$ as in Proposition~\ref{turn:lift}. As before, we label the vertices of the ring on $F_0$ in cyclic order as $P_0,\ldots,P_{d-1}$, with $C=P_0$ and $D=P_{d-1}$. Let $F_n$ be the spheres of Proposition~\ref{prop:cover}, and write $G_n=V(F_n)\setminus V(F_{n-1})$ for the set of vertices introduced at stage $n$ ($n\ge1$).

By a \emph{flow} on $F_n$ we mean a finite list of walks $\gamma$ on $F_n$ with nonnegative weights $q_\gamma$ summing to one. It will be convenient to think of $q_\gamma$ as the probability of choosing $\gamma$ from this list.

We pass from a flow on $F_n$ to one on $F_{n+1}$ as follows. For each directed edge $u\to v$ of $F_n$ we specify a probability distribution (the \emph{splitting proportions}) on the vertices of the path over $uv$. We then replace each step $u\to v$ of $\gamma$ by $u\to z\to v$, choosing $z$ according to this distribution. We make these choices independently at the different steps of $\gamma$, using the same distribution at every occurrence of a given directed edge. Thus the weight of a resulting walk is $q_\gamma$ times the product of the splitting proportions used.

For $v\in G_n$ we define the \emph{throughput} at $v$ to be the expected number of visits to $v$, i.e.
\[
 b_v=\sum_\gamma q_\gamma\,\#\{j:\gamma(j)=v\}.
\]
Note that $b_v$ is unaffected by any subsequent splitting, since each walk retains all its visits to $v$ and the only vertices inserted are new ones. Similarly, the mass on a directed edge is the expected number of times the walk traverses that edge in the indicated direction.

For the \emph{angular flow} we start on $F_0$ with the single walk $C\to D$ of weight one. For the two \emph{radial flows}, which we call the top and bottom flows, we fix nonnegative numbers $m_i$ with $\sum_i m_i=1$ and give weight $m_i$ to $A\to P_i$ in the top flow and to $B\to P_i$ in the bottom flow. At any stage, for each $i$ with $m_i>0$, we may concatenate a top walk of weight $s$ ending at $P_i$ with the reverse of a bottom walk of weight $t$ ending at $P_i$. If we assign weight $st/m_i$ to each such pair, then both marginal weights are preserved and we obtain a unit flow from $A$ to $B$.

\begin{proposition}\label{prop:splitting}
Define the constants
\[
 A_*=0.6521270836,\qquad R_*=0.1676184246,\qquad M_*=0.0363062,
\]
and set $m_0=m_{d-1}=0.05$, $m_1=\cdots=m_5=0.18$, and $m_i=0$ for all other $i$. Then we can choose the angular flow and the two radial flows so that the sets $\mathcal A,\mathcal R_A,\mathcal R_B$ of new vertices they use are pairwise disjoint and the following holds. For the angular flow we have
\begin{equation}\label{split:angular}
 \sum_{v\in\mathcal A} b_v^2\le A_*,\qquad
 \sup_{v\in\mathcal A} b_v\le 0.212,
\end{equation}
while for each $X\in\{A,B\}$ the radial flow from $X$ obeys
\begin{equation}\label{split:seven}
 \sum_{v\in\mathcal R_X} b_v^2\le R_*,
 \qquad \sup_{v\in\mathcal R_X} b_v\le 0.060.
\end{equation}
Now let $U_i$ and $V_i$ ($1\le i\le 4$) denote the first apices over the faces $AP_iP_{i+1}$ and $BP_iP_{i+1}$, respectively. On each of the edges $U_i\to P_j$ and $V_i\to P_j$ with $1\le i\le 4$ and $j\in\{i,i+1\}$, one can give color $(i,j)$ to an amount $\mu=0.028$ of mass and propagate each color only along the descendants of that edge, using the same splitting proportions as the flow. If we let $c_v$ denote the total colored throughput at a new vertex $v$ after the first step, then for each $X\in\{A,B\}$ we have
\begin{equation}\label{split:color}
 4\sum_{\substack{v\in\mathcal R_X\\ v\notin V(F_1)}} b_v c_v\le M_*.
\end{equation}
Furthermore, for every $n\ge 1$, the throughput satisfies $b_v\le 0.212\cdot 0.46^{n-1}$ whenever $v\in\mathcal A\cap G_n$ and $b_v\le 0.060\cdot 0.46^{n-1}$ whenever $v\in\mathcal R_X\cap G_n$ ($X\in\{A,B\}$); in addition, $\sum_{v\in G_n} b_v^2\to 0$ as $n\to\infty$ for each of the three flows.

In each generation $G_n$, the sets $\mathcal R_A\cap G_n$ and $\mathcal R_B\cap G_n$ of new radial vertices can be partitioned into corresponding groups in such a way that paired groups have equal total throughput; from the second generation ($n\ge 2$) onward, the same equality holds separately for each color as well as for the uncolored part. Moreover, all of the radial bounds above remain valid if we replace the individual throughputs $b_v$ and $c_v$ by their sums over each group (counting each group once).
\end{proposition}

\subsection{Chains of spokes}

Let $uv$ be an edge of $F_n$ of current valence $a$ and prescribed valence $D_{uv}$. Recall that the path over $uv$ has $D_{uv}-a-3\ge 4-a$ interior vertices (since $D_{uv}\ge 7$). We select $4-a$ of these vertices and list them in the order in which they occur on the path. Note that $uz$ and $vz$ have current valence two if $z$ is one of the vertices so selected, and three if $z$ is either of the two apices.

By a \emph{chain of spokes} we mean an ordered list of edges $uv_1,\ldots,uv_m$, either all directed towards $u$ or all directed away from $u$. We call $u$ the center of the chain and $v_1,\ldots,v_m$ its leaves.

Suppose for instance that $uv_i$ and $uv_{i+1}$ bound a common face with new apex $w$. Observe that the two detours through $w$ traverse $uw$ in the same direction. Thus if the shares sent through $w$ by the two spokes are $s$ and $t$ respectively, we obtain mass $s+t$ on $uw$, $s$ on $v_iw$ and $t$ on $v_{i+1}w$.

Now there may be other vertices between $v_i$ and $v_{i+1}$ in the link of $u$, so that two consecutive spokes need not in fact bound a common face. We shall find it convenient to carry out the computation first as if they always did, and refer to the resulting lists as \emph{virtual chains}.

For each spoke list the shares in the order
\[
 \text{left apex},\qquad 4-a\text{ interior positions},\qquad \text{right apex}.
\]
An end of the chain may have a mark at the center or at its leaf. Omit the outer apex of a marked end and keep every other position, including a zero share. The children of a chain are formed as follows.
\begin{enumerate}
\item At the center $u$, concatenate the lists, adding the right apex share of each to the left apex share of the next in one position. Each entry of this center child gives the throughput of one virtual new vertex.
\item At each leaf $v_i$ take the list of that spoke alone. This gives a leaf child centered at $v_i$.
\item A mark passes to the child at the endpoint that bears it, at the same end of the list. It is now at the center of that child. At each old endpoint retain the direction there.
\end{enumerate}

Initially the angular chain is the single spoke $CD$ centered at $C$, of current valence one, with left and right apices over $ACD$ and $BCD$. Its first split is
\[
                 (183,211,212,211,183)/1000 .
\]
The two radial chains are $XC,XP_1,\ldots,XP_5,XD$ for $X=A,B$, centered at $X$, with marks at the leaves $C,D$. Each spoke has current valence two. Neither end uses the apex over $XCD$. In units of $10^{-4}$ the first shares on each side are
\begin{equation}\label{ch:first}
\begin{array}{c|rrrr}
 &\text{left apex}&\text{first interior}&\text{second interior}&\text{right apex}\\ \hline
 C   & - &250&250&0\\
 P_1 &470&525&525&280\\
 P_2 &310&600&600&290\\
 P_3 &300&600&600&300\\
 P_4 &290&600&600&310\\
 P_5 &280&525&525&470\\
 D   &0&250&250&-
\end{array}
\end{equation}
The dashes indicate omitted positions. Dividing a row by its sum $10^4m_i$ gives the splitting proportions. For $1\le i\le4$, both the right share of $P_i$ and the left share of $P_{i+1}$ are at least $280$ units. Color $280$ units of each on the two leaf edges at $U_i$ and likewise at $V_i$. No center edge receives color in this step.

For subsequent steps use the following table. In the diagram $\bullet$ denotes an apex, $\circ$ an interior position and $\times$ an omitted apex. Read an end row from the outside in. The last two columns will be used to estimate sums of products.
\begin{equation}\label{hc:split}
\setlength{\arraycolsep}{4pt}
\begin{array}{c|lc|c|c|rr}
 X&\text{position}&a&\text{diagram}&\text{percentages}&10^4D_X&10^4C_X\\ \hline
 I&\text{interior}&2&\bullet\,\circ\,\circ\,\bullet&16,34,34,16&8916&682\\
 J&\text{interior}&3&\bullet\,\circ\,\bullet&27,46,27&11813&1130\\
 K&\text{end}&3&\bullet\,\circ\,\bullet&37,43,20&12055&853\\
 M&\text{marked end}&2&\times\,\circ\,\circ\,\bullet&39,39,22&11220&923\\
 N&\text{unmarked end}&2&\bullet\,\circ\,\circ\,\bullet&26,30,30,14&8658&597
\end{array}
\end{equation}

Each chain to which \eqref{hc:split} applies has at least three spokes, and every consecutive pair contains an $I$. The initial angular split gives two chains $KIIIK$. On either radial side the center child is $NIJ(IIJ)^5IN$ and the leaf children are $MIK$, five copies of $KIIK$, and $KIM$. For the induction, two successive apices in a child are separated by one or two interior spokes of type $I$. At an unmarked end both children start with $KI$. At a marked end $M$ the center child starts with $MI$ and the leaf child is $NIK$. This proves both assertions and shows that after the initial step all marks are at centers.

\subsection{Realization on the spheres}

\begin{figure}[htbp]
\centering
\setlength{\unitlength}{1pt}
\begin{picture}(336,98)(0,-4)
\small
\linethickness{0.4pt}
\put(9,46){\line(1,0){120}}
\qbezier(69,80)(39,63)(9,46)
\qbezier(69,80)(49,63)(29,46)
\qbezier(69,80)(59,63)(49,46)
\qbezier(69,80)(79,63)(89,46)
\qbezier(69,80)(89,63)(109,46)
\qbezier(69,80)(99,63)(129,46)
\qbezier(39,12)(24,29)(9,46)
\qbezier(39,12)(34,29)(29,46)
\qbezier(39,12)(44,29)(49,46)
\qbezier(99,12)(94,29)(89,46)
\qbezier(99,12)(104,29)(109,46)
\qbezier(99,12)(114,29)(129,46)
\linethickness{0.98pt}
\put(69,46){\line(0,1){34}}
\qbezier(39,12)(54,29)(69,46)
\qbezier(99,12)(84,29)(69,46)
\put(69,80){\circle*{3}}
\put(39,12){\circle*{3}}
\put(99,12){\circle*{3}}
\multiput(9,46)(20,0){7}{\circle*{3}}
\put(69,89){\makebox(0,0){$u$}}
\put(39,3){\makebox(0,0){$v_i$}}
\put(99,3){\makebox(0,0){$v_{i+1}$}}
\put(69,36){\makebox(0,0){$w$}}
\put(76.3,54){\makebox(0,0){$\scriptscriptstyle s{+}t$}}
\put(53,20){\makebox(0,0){\scriptsize $s$}}
\put(85,20){\makebox(0,0){\scriptsize $t$}}
\qbezier(191,80)(174.5,63)(158,46)
\linethickness{0.4pt}
\put(158,46){\line(1,0){66}}
\qbezier(191,80)(185.5,63)(180,46)
\qbezier(191,80)(196.5,63)(202,46)
\qbezier(191,80)(207.5,63)(224,46)
\qbezier(191,12)(185.5,29)(180,46)
\qbezier(191,12)(196.5,29)(202,46)
\qbezier(191,12)(207.5,29)(224,46)
\put(191,80){\circle*{3}}
\put(191,12){\circle*{3}}
\multiput(158,46)(22,0){4}{\circle*{3}}
\put(191,89){\makebox(0,0){$u$}}
\put(191,3){\makebox(0,0){$v$}}
\put(158,37){\makebox(0,0){$z_*$}}
\put(245,46){\line(1,0){80}}
\qbezier(285,80)(265,63)(245,46)
\qbezier(285,80)(275,63)(265,46)
\qbezier(285,80)(295,63)(305,46)
\qbezier(285,80)(305,63)(325,46)
\qbezier(285,12)(265,29)(245,46)
\qbezier(285,12)(275,29)(265,46)
\qbezier(285,12)(295,29)(305,46)
\qbezier(285,12)(305,29)(325,46)
\put(285,80){\circle*{3}}
\put(285,12){\circle*{3}}
\multiput(245,46)(20,0){2}{\circle*{3}}
\multiput(305,46)(20,0){2}{\circle*{3}}
\put(285,46){\circle{5}}
\put(285,89){\makebox(0,0){$u$}}
\put(285,3){\makebox(0,0){$v$}}
\put(285,37){\makebox(0,0){$0$}}
\end{picture}
\caption{Left, the shares $s,t$ add on $uw$. Middle, $z_*$ is forbidden to the radial spoke $uv$ and $uz_*$ carries angular flow. Right, an unused vertex separates two selected positions. The horizontal segments are portions of the new paths.}\label{fig:spokes}
\end{figure}
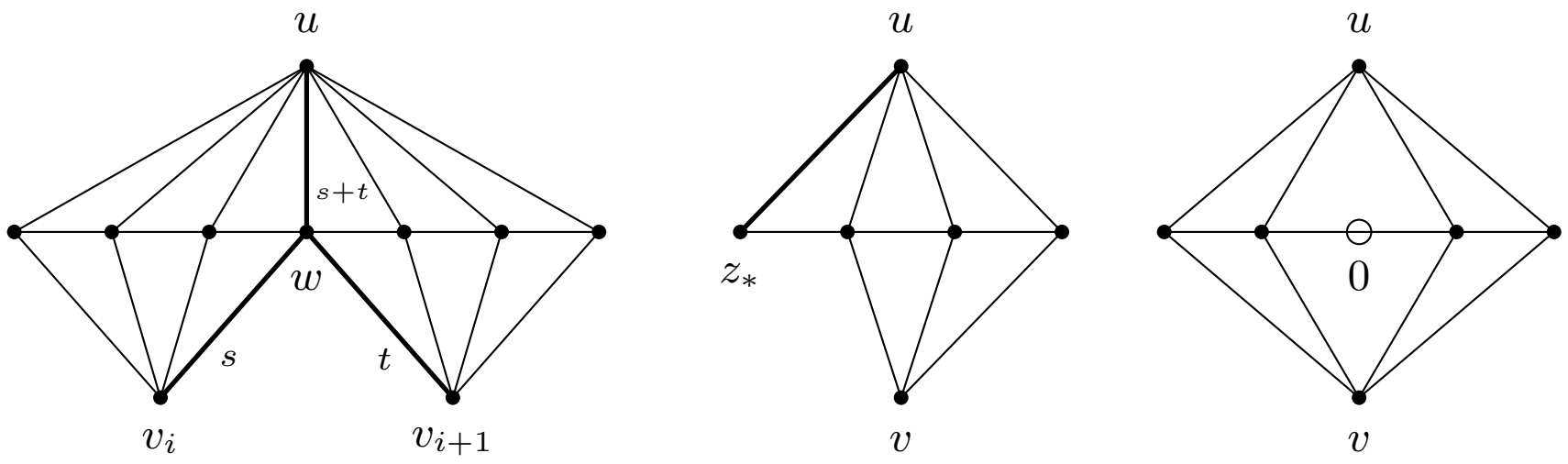

Call an edge active if it carries positive mass. Different actual spokes can represent the same position of a virtual chain, as happens when a gap in Figure~\ref{fig:spokes} separates two spokes and their next apices are distinct. We show that on $F_n$, $n\ge1$, active spokes of one flow sharing a face always represent consecutive positions in the correct order.

\begin{lemma}\label{ch:real}
The three flows can be realized on the spheres. At each step the following hold.
\begin{enumerate}
\item Each active edge represents one virtual spoke, with the prescribed current valence and direction at the center. The masses of all representatives add up to the virtual mass.
\item Each color splits in the same proportions as the mass on its edge. The same sum rule holds for the throughputs at new vertices. For the descendants of the first split both rules hold for each color and for the uncolored part separately.
\item The sets of new vertices used by the three flows are pairwise disjoint.
\end{enumerate}
\end{lemma}

\begin{proof}
On each active edge specify which endpoint represents its center and label its two incident faces left and right. These data are attached to the edge, since a vertex may be the center of several chains. For $n\ge1$ we require that each face of $F_n$ have at most two active edges and that a face with two active edges satisfy one of the following conditions.
\begin{enumerate}
\item The edges represent consecutive positions in one virtual chain. Both have their common vertex as designated center, and this face is on the right of the first spoke and on the left of the second.
\item One edge is angular and the other radial. Their face is on the forbidden side of the radial spoke, which is marked at their common vertex.
\end{enumerate}
In case 1 the common apex has a position even when one contribution vanishes. In case 2 the radial list has no position for that apex.

We first verify these conditions on $F_0$ using the orders of the initial chains, with two exceptions, $ACD$ and $BCD$, each of which has three active edges. Only $CD$ may use its apex, since both radial spokes are marked at the leaves they share with $CD$. For $X=A,B$ the consecutive spokes $XP_5,XD$ bound a face if $d=7$. For $d>7$ they are separated by inactive spokes. 

For example, let $d=8$. Write $w,w'$ for the apices over $XP_5P_6,XP_6D$ and $z,t$ for the selected interior points over $XD$ in that order. The last three positions of the center child at $X$ are $J,I,N$. Write a subscript for current valence and use units of $10^{-4}$. The first split gives
\[
 \begin{array}{c|ccc}
  F_1 &(X\to w)_3,\ (X\to w')_3 &(X\to z)_2 &(X\to t)_2\\ \hline
  & J:\ 470+0&I:\ 250& N:\ 250\\
  F_1 &(w'\to D)_3 &(z\to D)_2 &(t\to D)_2\\ \hline
  &K:\ 0 & I:\ 250 & M:\ 250
 \end{array}
\]
The zero keeps its position, although $Xw'$ and $w'D$ are inactive. The omitted apex over $XCD$ has no position, and the mark remains at $D$ on $t\to D$. On $F_2$ let $w_+$ be the right apex for $Xw$, $z_-$ the left apex for $Xz$. They are distinct since the unused path over $XP_6$ separates $Xw$ and $Xz$ on $F_1$. At $X$ they give a single virtual entry
\[
 (X\to w_+)_3,\ (X\to z_-)_3
 \longmapsto J:\quad 470(0.27)+250(0.16)=126.9+40=166.9 .
\]
The $166.9$ units belong to two distinct actual spokes. In the next step the leaf child of this position has representatives centered at $w_+$ and at $z_-$. In particular, even the center of a virtual chain can have multiple representatives on the sphere. Notice also that all four faces used for coloring on each side are present for every $d\ge7$. For instance, $U_1\to P_2$ is the first spoke (of type $K$) at $P_2$ and carries $310$ units of mass, of which $280$ are assigned color $(1,2)$. When we perform the second split, these colored units divide into $280(0.37,0.43,0.20)$; the final share contributes $56$ colored units to a virtual $J$ position at $P_2$ of total mass $310(0.20)+600(0.16)=158$. The same computation holds for $V_1\to P_2$.

We now describe the inductive step passing from $F_n$ to $F_{n+1}$ (for $n\ge0$). For each active edge $uv$ of current valence $a$, we pick $4-a$ interior vertices along its path in order from left to right, and distribute the mass on $uv$ among these selected vertices and the allowed apices in the proportions given by the virtual split (sending zero mass to any remaining interior vertices).

Suppose that $uv$ represents position $i$ of a virtual chain, with $u$ as its designated center. If $uv$ sends a positive share through a new vertex $z$, we let $uz$ represent the corresponding position in the center child at $u$, and $vz$ the corresponding position in the $i$th leaf child at $v$. Note that at an inner junction we combine the two apex shares in a single position of the center child, whether or not the apices coincide on the sphere.

Thus a position may have several representatives. We claim, however, that each new active edge represents just one position. Indeed, suppose that two distinct old edges send positive shares through the same vertex $z$. Then $z$ must be an apex, since an interior vertex lies on only one path. Apart from $ACD$ and $BCD$, each old face has at most two active edges, and in these two exceptional faces, as in case 2, only the angular spoke can use the apex. Thus we are in case 1. Write $uv,uw$ for the two consecutive spokes with common center $u$, and $s,t$ for their respective shares. The two contributions to $uz$ agree in direction at $u$ and give $s+t$ in the single position at the junction, whereas $vz$ and $wz$ carry $s$ and $t$ in their respective leaf children. This proves the claim and, since $uv$ and $uw$ belong to the same flow, also shows that no two flows use the same new vertex.

For each new active spoke at $z$, take any path contributing to the spoke. We call the face containing the path edge immediately preceding $z$ the left face of the spoke, and the one containing the edge immediately following $z$ the right face, whenever the edges in question exist. Thus at a right apex the path specifies the left face, and at a left apex the right face. If two paths contribute, the two prescriptions agree, since by case 1 one path ends at $z$ and the other begins there.

To verify the face conditions, let $uzz'$ be a new face over an old edge $uv$. As the path edge $zz'$ carries no mass, only the two spokes $uz$ and $uz'$ can be active. Since the path over $uv$ has at least two edges, $z$ and $z'$ cannot both be apices, so at least one of them, say $z$, must be an interior vertex of the path. Because an interior vertex can receive mass only from $uv$, the spoke $uz$ is inactive whenever $uv$ is inactive; in particular, an inactive old edge cannot produce a new face with two active spokes. Similarly, $uz$ is inactive if $uv$ is active but $z$ is one of the skipped interior vertices on its path.

Suppose now that both $uz$ and $uz'$ are active; by what we have just seen, $uv$ must be active and $z$ must be one of its selected interior vertices. If $z'$ is also an interior vertex (and hence likewise selected by $uv$), or if $z'$ is an apex to which $uv$ sends positive mass, then $z$ and $z'$ correspond to consecutive positions in the child list at $u$ (since $zz'$ is an edge of the path, no vertex lies between them). In this case, our face labeling places $uzz'$ on the right of the earlier spoke and on the left of the later one, so $uz$ and $uz'$ satisfy case 1; note that this still holds if $z'$ is an apex and a second share enters $uz'$ from an adjacent path.

It remains to handle the case where $z'$ is an apex receiving no mass from $uv$, so that all of the mass on $uz'$ comes instead from the other edge $uw$ at $u$ of the old face $uvw$. By reversing the left-to-right order if necessary, we may assume without loss of generality that $z'$ is the right apex of $uv$.

If the old face $uvw$ is of type 1, then $u$ is the common designated center of $uv$ and $uw$. Although the right apex share of $uv$ vanishes, its position in the center child was retained and merged with the left apex share of $uw$, so $uz'$ represents the very next position after $uz$. Since $z'$ is the left apex of the contributing path $uw$, the face on the side of $uw$ is the right face of $uz'$, which means that the face $uzz'$ towards $uv$ is the left face of $uz'$ (and the right face of $uz$), as required for case 1.

Otherwise $uv$ is radial, $uw$ angular, and the right apex of $uv$ was omitted. Thus $uz$ is the last radial spoke, marked at $u$, with $uzz'$ its forbidden face. For $ACD,BCD$ this happens only at $u=C,D$, so the mark passes to a leaf child. Thereafter it passes to the center child at $u$. Since $uw$ misses $v$, this angular share cannot produce a mixed face at $v$. If a skipped interior vertex separates the two spokes, retaining the mark still satisfies the conditions.

For instance, the row at $C$ in \eqref{ch:first} gives the leaf list $(250,250,0)$ of type $MIK$. The zero at the right keeps its $K$ position. On the center list it combines with $470$ from $P_1$ to give a $J$. At the left the missing apex contributes no position to either list. The mark goes to the $M$ at $C$, whose next split gives $MI$ at the start of the center list and $NIK$ on the leaf list. The three configurations are shown in Figure~\ref{fig:flowfaces}. This proves the two face conditions by induction.

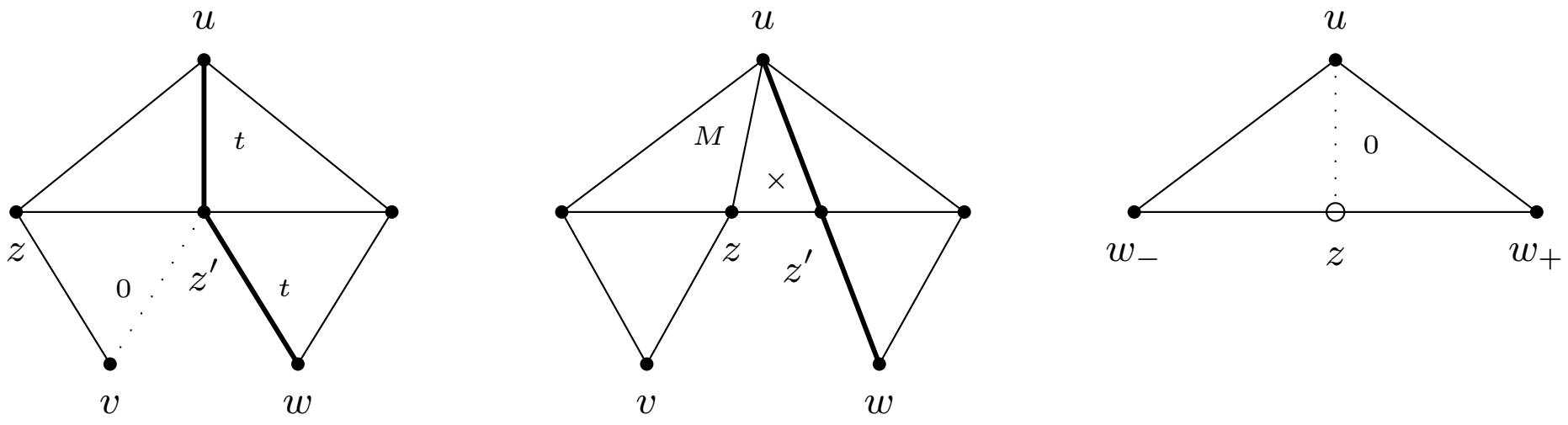
\begin{figure}[htbp]
\centering
\setlength{\unitlength}{1pt}
\begin{picture}(358,93)(0,-6)
\small
\linethickness{0.4pt}
\Line(6,40)(90,40)
\Line(48,74)(6,40)\Line(48,74)(90,40)
\Line(27,6)(6,40)\Line(69,6)(90,40)
\qbezier[9](27,6)(37.5,23)(48,40)
\linethickness{1.1pt}
\Line(48,74)(48,40)\Line(69,6)(48,40)
\put(48,74){\circle*{3}}\put(27,6){\circle*{3}}\put(69,6){\circle*{3}}
\multiput(6,40)(42,0){3}{\circle*{3}}
\put(48,83){\makebox(0,0){$u$}}
\put(27,-3){\makebox(0,0){$v$}}
\put(69,-3){\makebox(0,0){$w$}}
\put(6,31){\makebox(0,0){$z$}}
\put(48,26){\makebox(0,0){$z'$}}
\put(30,23){\makebox(0,0){$\scriptstyle0$}}
\put(66,23){\makebox(0,0){$\scriptstyle t$}}
\put(56,56){\makebox(0,0){$\scriptstyle t$}}
\linethickness{0.4pt}
\Line(128,40)(218,40)
\Line(173,74)(128,40)\Line(173,74)(166,40)
\Line(147,6)(128,40)\Line(147,6)(166,40)
\Line(199,6)(218,40)\Line(173,74)(218,40)
\linethickness{1.1pt}
\Line(173,74)(186,40)\Line(199,6)(186,40)
\put(173,74){\circle*{3}}\put(147,6){\circle*{3}}\put(199,6){\circle*{3}}
\put(128,40){\circle*{3}}\put(166,40){\circle*{3}}\put(186,40){\circle*{3}}\put(218,40){\circle*{3}}
\put(173,83){\makebox(0,0){$u$}}
\put(147,-3){\makebox(0,0){$v$}}
\put(199,-3){\makebox(0,0){$w$}}
\put(166,31){\makebox(0,0){$z$}}
\put(181,28){\makebox(0,0){$z'$}}
\put(176,47){\makebox(0,0){$\scriptstyle\times$}}
\put(161,57){\makebox(0,0){$\scriptstyle M$}}
\linethickness{0.4pt}
\Line(256,40)(346,40)
\Line(301,74)(256,40)\Line(301,74)(346,40)
\qbezier[9](301,74)(301,57)(301,40)
\put(301,74){\circle*{3}}
\put(256,40){\circle*{3}}\put(346,40){\circle*{3}}
\put(301,40){\circle{4}}
\put(301,83){\makebox(0,0){$u$}}
\put(256,30){\makebox(0,0){$w_-$}}
\put(346,30){\makebox(0,0){$w_+$}}
\put(301,30){\makebox(0,0){$z$}}
\put(309,55){\makebox(0,0){$\scriptstyle0$}}
\end{picture}
\caption{Three local configurations, where dotted spokes carry zero mass. On the left, $uv$ sends zero mass to $z'$ while $uw$ sends mass $t$. In the middle, $uv$ omits $z'$ and the mark passes to $uz$ at $u$ (the thick spokes carry the angular flow). On the right, the inactive edge $uv$ separates the two apices $w_-$ and $w_+$ by at least one unused vertex $z$.}\label{fig:flowfaces}
\end{figure}

It remains to verify mass conservation and the throughput sum rule at each position. Suppose that at some step a virtual spoke of mass $x$ is represented by actual spokes of masses $x_1,\ldots,x_k$ with $\sum_j x_j=x$ (allowing the set of representatives to be empty when $x=0$). Under a split, each share of proportion $\rho$ clearly satisfies $\sum_j\rho x_j=\rho x$. At a virtual merger we simply add the two corresponding identities for the incoming shares, and the resulting identity holds whether or not the actual apices coincide on the sphere. Since the initial identities hold by construction, it follows by induction that the masses of all representatives add up to the virtual mass at every step.

To check the throughputs at new vertices, observe that each new vertex in use either belongs to a single path or comes from the one or two contributing edges of a single old face, and hence contributes to a unique entry of a center child. Each passage through such a vertex contributes once to the center child and once to a leaf child. Counting only the center-child contribution therefore gives the throughput at that vertex, so the sum rule for spoke masses passes directly to the throughputs. Finally, starting from the eight colors placed on the designated leaf edges in \eqref{ch:first}, each color (and so also the uncolored part) splits in the same proportions as the total mass. Applying the preceding argument to each of these parts separately, we obtain the lemma.
\end{proof}

For each position $p$ in a virtual center child, let $H_p$ denote the set of actual vertices in use which represent $p$. If $\bar b_p,\bar c_p$ denote the total and colored throughputs at $p$, respectively, then by Lemma~\ref{ch:real} we have
\[
 \bar b_p=\sum_{v\in H_p} b_v,\qquad \bar c_p=\sum_{v\in H_p} c_v.
\]
Expanding $\bar b_p^2$ and $\bar b_p\bar c_p$ and discarding the nonnegative off-diagonal terms, we obtain
\begin{equation}\label{ch:products}
 \sum_{v\in H_p} b_v^2\le \bar b_p^2,\qquad
 \sum_{v\in H_p} b_v c_v\le \bar b_p\bar c_p .
\end{equation}
Here one can replace $c_v,\bar c_p$ by the corresponding throughputs of any one color, or of the uncolored part.

Now let $H_p,H'_p$ be the sets corresponding to $p$ for the two radial flows. These sets need not have the same cardinality. They do, however, have the same total throughput $\bar b_p$, since the lists in \eqref{ch:first} are the same on both sides, as are all subsequent splitting rules. As the initial assignment of colors is also the same, the throughputs agree from the second generation on for each color and for the uncolored part separately. Finally, $H_p$ is empty if and only if $\bar b_p=0$, and similarly for $H'_p$. Thus pairing $H_p$ with $H'_p$ for each $p$ with $\bar b_p>0$ gives the partitions asserted in Proposition~\ref{prop:splitting}.

\subsection{A bilinear estimate}

By \eqref{ch:products} it suffices to estimate the sums of $\bar b_p^2$ and $\bar b_p\bar c_p$ over the virtual positions $p$. Even for the first of these sums one is led to consider products of masses on consecutive spokes. Indeed, if two such spokes send shares $s,t$ to a common apex, the contribution of this apex to the sum is $(s+t)^2=s^2+t^2+2st$. To treat both sums at once it is convenient to work with a bilinear form, taking as the second argument either the mass vector itself or its colored part.

More precisely, let $X_i$ denote the type of the $i$th spoke in a virtual chain after the first split. Recall that at least one of $X_i,X_{i+1}$ is $I$. We denote the other by $Z_i$ (so that $Z_i=I$ if both are $I$). Using the weights $D_X$ and $C_X$ from \eqref{hc:split}, we define
\begin{equation}\label{en:form}
 E(x,y)=\sum_i D_{X_i}x_i y_i+
 \sum_{i\sim i+1} C_{Z_i}(x_i y_{i+1}+x_{i+1}y_i).
\end{equation}
The second sum runs over consecutive positions in each chain. Denote by $Sx$ the masses on all child chains and by $Bx$ the restriction of $Sx$ to the center children.
\begin{lemma}\label{lem:bilinear}
For any two nonnegative vectors on the same family of virtual chains after the first split,
\begin{equation}\label{split:step}
 E(Sx,Sy)+\langle Bx,By\rangle\le E(x,y).
\end{equation}
\end{lemma}

\begin{proof}
Write $x^{\mathsf T}Ty$ for the right side of \eqref{split:step} minus the left. Since $x_i y_j\ge0$ for all $i,j$, it suffices that $T_{ij}\ge0$ entry by entry. Its blocks are symmetric, one per chain, since the two vectors undergo the same maps and distinct chains have distinct children. Each intervening spoke contributes at least one interior position to the center list. Thus nonconsecutive spokes have neither a common position nor adjacent positions in the children. Each block is tridiagonal, so its entries can be read off as the coefficients of $x_i^2$ and $2x_ix_{i+1}$ in $x^{\mathsf T}Tx$.

In the order of \eqref{hc:split} use the following notation for the weights and the proportions, the latter expressed as fractions of one.
\[
\begin{array}{c|cc|l}
 X&D_X&C_X &\multicolumn{1}{c}{\text{proportions}}\\ \hline
 I&a&e&(p,q,q,p)\\
 J&b&f&(r,s,r)\\
 K&c&g&(t,u,v)\\
 M&d_0&h&(w,z,k)\\
 N&o&i_0&(\ell,m,n,j)
\end{array}
\]
First take $y=x$. Each share occurs on the center child and on a leaf child. Its square occurs once more in $\|Bx\|_2^2$. Observe that the two child types depend on where the share sits: they are $J,K$ at a common apex, $I,I$ at an ordinary interior position, $K,K$ at a free outer apex, and $M,N$ at the first position next to a forbidden apex. In these four cases, a squared share thus enters with coefficient
\[
 U=1+b+c,\qquad P=1+2a,\qquad R=1+2c,\qquad V=1+d_0+o .
\]
As for the cross terms between consecutive shares of the same spoke, a common apex and its neighboring interior position form a $J,I$ pair on the center child and a $K,I$ pair on the leaf child, so their adjacency weights sum to $W=f+g$. For instance, in type $I$ such a pair occurs at both ends (which gives $4Wpq$, since each adjacent product enters $E(Sx,Sx)$ with a factor of $2$), while the two middle shares are consecutive $I,I$ positions on both children and therefore contribute $4eq^2$.
Let $A_X$ denote the coefficient of $x_i^2$ in $E(Sx,Sx)+\|Bx\|_2^2$ when $X_i=X$. Collecting terms for $I$ and arguing similarly for the other four types, we obtain
\[
\begin{aligned}
 A_I&=2Up^2+2Pq^2+4Wpq+4eq^2,\\
 A_J&=2Ur^2+Ps^2+4Wrs,\\
 A_K&=Rt^2+Pu^2+Uv^2+4gtu+2Wuv,\\
 A_M&=Vw^2+Pz^2+Uk^2+2(h+i_0)wz+2Wzk,\\
 A_N&=R\ell^2+P(m^2+n^2)+Uj^2+4g\ell m+4emn+2Wnj.
\end{aligned}
\]

Now let $i,i+1$ be two consecutive spokes, and put $X=Z_i$. Reversing the order if necessary, we may assume that $X_i=I$ and $X_{i+1}=X$. Observe that the two spokes give rise to distinct leaf children, so that these children make no contribution to the coefficient $B_X$ of $2x_ix_{i+1}$. On the center child we need only consider the entry at the common apex and its two neighbors. These three entries are
\[
       qx_i,\quad px_i+\alpha_Xx_{i+1},\quad\beta_Xx_{i+1},
\]
where $\alpha_X,\beta_X$ are the first two proportions for $X$ read from the common apex. Thus $(\alpha_X,\beta_X)$ is given by
\[
 (p,q),\quad (r,s),\quad (v,u),\quad (k,z),\quad (j,n)
\]
for $X=I,J,K,M,N$ respectively. Since the three entries are of types $I,J,I$, the square of the middle entry occurs with weight $1+b$ (the $1$ coming from $\|Bx\|_2^2$), and the product of this entry with either of its neighbors occurs with weight $2f$. We conclude that
\[
 B_X=(1+b)p\alpha_X+f(p\beta_X+q\alpha_X).
\]

Comparing with \eqref{en:form}, we see that on each block of $T$ we have
\[
 T_{ii}=D_{X_i}-A_{X_i},\qquad
 T_{i,i+1}=T_{i+1,i}=C_{Z_i}-B_{Z_i},
\]
with all other entries zero. It thus suffices to show that $A_X\le D_X$ and $B_X\le C_X$ for each of the five types $X$. In fact, inserting the values from \eqref{hc:split} and multiplying by $10^4\cdot 100^2=10^8$ to clear denominators, we obtain
\[
\begin{array}{c|rrrrr}
 X&I&J&K&M&N\\ \hline
 10^8(D_X-A_X)&3424&6400&5590&4310&3632\\
 10^8(C_X-B_X)&6432&7764&4000&1464&3608
\end{array} .
\]
For instance, the smallest entry in this table comes from the $I,M$ pair, for which
\[
 10^8(C_M-B_M)=923\cdot 10^4-21813\cdot 16\cdot 22
 -1130(16\cdot 39+34\cdot 22)=1464 .
\]
Thus $T$ is entrywise nonnegative, and \eqref{split:step} follows.
\end{proof}

Write $S^nx$ for the masses after $n$ further splits (thus $S^0x=x$), so that $BS^nx$ gives the masses on the center children at the next split. If we apply \eqref{split:step} to $S^nx,S^ny$ and sum over $0\le n<k$, the energy terms telescope, leaving
\[
 \sum_{n=0}^{k-1}\langle BS^nx,BS^ny\rangle+E(S^kx,S^ky)\le E(x,y).
\]
Since $E(S^kx,S^ky)\ge0$, we conclude on letting $k\to\infty$ that
\begin{equation}\label{en:sum}
 \sum_{n\ge0}\langle BS^nx,BS^ny\rangle\le E(x,y).
\end{equation}
Each proportion is at most $0.46$. At a common apex one of the two spokes has type $I$, so the sum of their proportions is at most $0.16+0.27=0.43$. Hence
\[
 \|Bx\|_\infty\le\|Sx\|_\infty\le0.46\|x\|_\infty .
\]

We remark that the preceding estimates also extend to a cyclic list of at least seven spokes of types $I$ and $J$ in which every consecutive pair contains an $I$ (a case we shall need in Section~\ref{sec:length}). If we interpret the second sum in \eqref{en:form} cyclically, the matrix $T$ in the proof of Lemma~\ref{lem:bilinear} simply has two additional corner entries for the last and first spokes. After splitting, the center child is again a cyclic list of the same form, since any two successive apices are separated by at least one interior position of type $I$, while each leaf child is a linear chain of type $KIIK$ or $KIK$. The same entrywise comparison therefore applies at every step, so \eqref{en:sum} and the $\ell^\infty$ bound above still hold in the cyclic case.

\subsection{The first splitting}

\begin{proof}[Proof of Proposition~\ref{prop:splitting}]
For each of the three flows, let $x$ be the vector of masses on all virtual chains after the first split, and let $y$ denote its colored part (taking $y=0$ for the angular flow). We write $x=(x_0,x_1)$, where $x_0$ corresponds to the center child and $x_1$ to the leaf children. From Lemma~\ref{ch:real} we see that the vector of virtual throughputs at the first step is $x_0$, whereas at step $n+2$ (for any $n\ge0$) it is $BS^nx$, with colored part $BS^ny$. Note that each passage at the first step appears both on the center list and on one of the leaf lists; to avoid double-counting, we include it only once in $\|x_0\|_2^2$ and keep $x_1$ just to determine the later steps. Combining \eqref{ch:products} and \eqref{en:sum}, and noting that $E(x,x)=E(x_0,x_0)+E(x_1,x_1)$ (since the center child and leaf children are distinct virtual chains), we obtain
\[
 \begin{aligned}
 \sum_v b_v^2
 &\le \|x_0\|_2^2+\sum_{n\ge0}\|BS^nx\|_2^2
 \le \|x_0\|_2^2+E(x_0,x_0)+E(x_1,x_1),\\
 4\sum_{v\notin V(F_1)}b_vc_v
 &\le4\sum_{n\ge0}\langle BS^nx,BS^ny\rangle\le4E(x,y),
 \end{aligned}
\]
where the first sum on the left runs over all new vertices $v$. In particular, the right hand sides also bound the middle expressions, which are the corresponding sums over the virtual positions (and hence over the vertex groups) themselves.

For the angular flow the two lists are equal. In a radial flow the first ten entries of $x_0$ in units of $10^{-4}$ are
\[
 (250,250,470,525,525,590,600,600,590,600).
\]
The other ten are these in reverse order. The leaf lists are the rows of \eqref{ch:first} with the dashes removed. On the five lists of type $KIIK$ color $280$ units at each end, except at the left end of the first and the right end of the last.

Collecting the products in \eqref{en:form} by type gives the coefficients of $10^6E$ in the following table. In the angular row we may interchange $x_0$ and $x_1$.
\[
\setlength{\arraycolsep}{3pt}
\begin{array}{c|rrrrr|rrrrr}
 &a&b&c&d_0&o&e&f&g&h&i_0\\ \hline
\text{angular }(x_0,x_0)
 &133986&0&66978&0&0&178928&0&154452&0&0\\
\text{radial }(x_0,x_0)
 &33875&18342&0&0&1250&32625&69440&0&0&2500\\
\text{radial }(x_1,x_1)
 &33875&0&11390&1250&0&32625&0&37350&2500&0\\
\text{radial }(x,y)
 &0&0&6608&0&0&0&0&13020&0&0
\end{array}
\]
For instance the last row has two nonzero entries, obtained by counting only the colored ends and their neighbors,
\[
 \frac{280(2\cdot280+2\cdot290+2\cdot300+2\cdot310)}{100},
 \qquad
 \frac{280(2\cdot525+6\cdot600)}{100}.
\]
The first five columns in the center row add up to $10^6\|x_0\|_2^2$. Substituting the weights in \eqref{hc:split} gives
\[
\begin{array}{c|rr}
&\text{angular}&\text{radial, one side}\\ \hline
 \|x_0\|_2^2 &0.2009640000&0.0534670000\\
 E(x_0,x_0)  &0.2255815418&0.0631735996\\
 E(x_1,x_1)  &0.2255815418&0.0509778250\\ \hline
\text{sum}
 &0.6521270836&0.1676184246\\
 4E(x,y)&0&0.0363062000
\end{array}
\]
The largest entries of $x$ are $0.212$ and $0.060$, respectively, and each subsequent split multiplies the maximum by at most $0.46$. From Lemma~\ref{ch:real} we see that these estimates also apply to the actual throughputs. Combining this with the table above, we obtain \eqref{split:angular}, \eqref{split:seven} and \eqref{split:color}, as well as the factor $0.46^{n-1}$ on $G_n$. Since the total sum of squares is finite, the sum of $b_v^2$ over $G_n$ must tend to zero as $n\to\infty$. This concludes the proof of Proposition~\ref{prop:splitting}.

\end{proof}

\section{The logarithmic annulus}\label{sec:annulus}

We now apply the flows from Section~\ref{sec:splitting} to bound the turn $\Omega(AB,CD)$. Roughly speaking, we shall compare the change of argument along $CD$ with the radial displacement from $A$ to $B$. Observe however that each of the disks at $C$ and $D$ enters into both the angular and the radial estimates, whereas we can only count its area once. As we shall see, at valence seven the resulting estimate falls just short of giving $|\Omega|<\pi$. To do better we shall also make use of the separation between consecutive disks on the other arc of the ring.

Fix a lifted edge $AB$ and a branch $CD$ of its ring. As in Proposition~\ref{turn:lift}, we label the vertices of the ring in cyclic order as $C=P_0,P_1,\ldots,P_{d-1}=D$, and write $\Omega$ for $\Omega(AB,CD)$. Put $L=\operatorname{dist}(Q_A,Q_B)$. With the normalization of Section~\ref{turn:section}, the disks at $A$ and $B$ are given respectively by
\[
 |z|<1,\qquad |z|>e^L.
\]
We shall prove the following estimate.

\begin{theorem}\label{thm:turnbound}
For every lifted edge $AB$ and every branch $CD$ of its ring we have
\[
                 |\Omega|<\frac{21331}{6800}<\pi .
\]
\end{theorem}

\subsection{Area and distance}

We begin by passing to logarithmic coordinates. Under the map $(t,\phi)\mapsto e^{t+i\phi}$, the flat cylinder $(0,L)\times(\mathbb R/2\pi\mathbb Z)$ is identified with the annulus $1<|z|<e^L$. For each vertex $v\ne A,B$, let $z=z_v$ and $a=s_v$ be the Euclidean center and radius of $\Omega_v$, and define
\[
 \tau_v=\tfrac12\log(|z|^2-a^2),\qquad \theta_v=\arg z,\qquad
 h_v=\operatorname{arctanh}(a/|z|),\qquad
 \psi_v=\arctan(\sinh h_v).
\]
In these coordinates, the image of $\Omega_v$ is given by $|e^{t+i\phi}-z|^2<a^2$. Expanding this inequality, rearranging and dividing by $2e^{t+\tau_v}$ gives
\[
 \cosh(t-\tau_v)<\cosh h_v\cos(\phi-\theta_v).
\]
We write $p_v=(\tau_v,\theta_v)$. The radial and angular
half-widths through $p_v$ are $h_v$ and
$\arccos(1/\cosh h_v)=\psi_v$. In particular $h_v\le L/2$.

\begin{figure}[htbp]
\centering
\setlength{\unitlength}{0.93pt}
\begin{picture}(324,65)(0,0)
\small
\linethickness{0.4pt}
\put(64,33){\circle{58}}
\Line(12,33)(35,33)
\put(12,33){\circle*{2.6}}
\put(12,22){\makebox(0,0){$0$}}
\linethickness{0.9pt}
\Line(35,33)(93,33)
\put(64,33){\circle*{3}}\put(55.16,33){\circle{3.5}}
\put(68,43){\makebox(0,0){$z_v$}}
\put(52,22){\makebox(0,0){$e^{p_v}$}}
\linethickness{0.45pt}
\Vector(110,33)(153,33)
\put(132,44){\makebox(0,0){$\log$}}
\Line(177,28)(177,38)\Line(307,28)(307,38)
\linethickness{0.9pt}
\Line(177,33)(307,33)
\put(242,33){\circle{3.5}}\put(261.23,33){\circle*{3}}
\put(242,22){\makebox(0,0){$p_v$}}
\put(264,44){\makebox(0,0){$\log z_v$}}
\put(177,21){\makebox(0,0){$\tau_v-h_v$}}
\put(307,21){\makebox(0,0){$\tau_v+h_v$}}
\end{picture}
\caption{The radial diameter and its logarithmic image. Here we identify
$(t,\phi)$ with $t+i\phi$ modulo $2\pi i$. On the right we have indicated
only the first coordinates of the two endpoints, the second coordinate
being $\theta_v$ in both cases.}\label{fig:midpoint}
\end{figure}
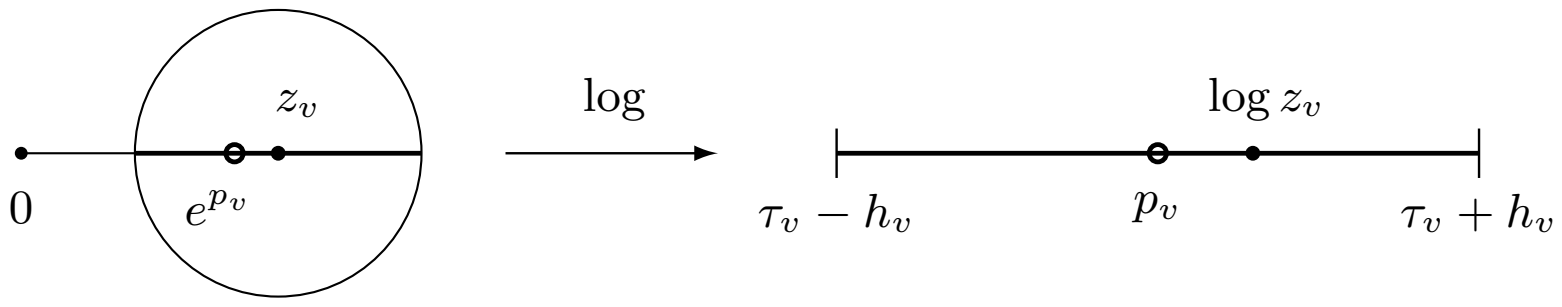

The image of $z_v$ has coordinates $(\tau_v+\log\cosh h_v,\theta_v)$. In estimating the change of argument we use $\log z_v$, while for distances we use $p_v$, the midpoint in Figure~\ref{fig:midpoint}.

One advantage of working with $p_v$ rather than $\log z_v$ is that
the two half-widths computed above give us the inclusions
\[
 B(p_v,\psi_v)\subseteq\log\Omega_v\subseteq B(p_v,h_v),
\]
where $B(p,r)$ denotes the open disk of radius $r$ about $p$ in the
flat cylinder. Indeed, let $u=|t-\tau_v|$ and let $w$ be the angular
distance between $\phi$ and $\theta_v$. Then $(t,\phi)$ lies in
$\log\Omega_v$ if and only if $w<\pi/2$ and
\[
       \log\cosh u-\log\cos w<\log\cosh h_v.
\]
Now observe that if we keep the distance $\rho=(u^2+w^2)^{1/2}$
from $p_v$ fixed and increase $w$, the left hand side can only
increase, since its derivative with respect to $w^2$ is
\[
        \frac12\left(\frac{\tan w}{w}-\frac{\tanh u}{u}\right)\ge0,
\]
where we interpret the quotients by continuity. Thus the left hand
side is at least $\log\cosh\rho$ (take $w=0$), which gives the
second inclusion. On the other hand, if $\rho<\psi_v$ then
$w\le\rho<\pi/2$, and comparing with the case $u=0$ we obtain
\[
 \log\cosh u-\log\cos w\le -\log\cos\rho
 <-\log\cos\psi_v=\log\cosh h_v.
\]
This proves the first inclusion, which together with the disjointness
of the $\Omega_v$ gives
\begin{equation}\label{eq:separation}
 \operatorname{dist}(p_v,p_{v'})\ge\psi_v+\psi_{v'}\qquad(v\ne v').
\end{equation}

We now compute the area of $\log\Omega_v$. The area element on the
flat cylinder pulls back under the logarithm to
$|\zeta|^{-2}\,d\operatorname{area}(\zeta)$ on the annulus. Let
$R=|z|$ and write $\zeta=z+r e^{i(\theta_v+\phi)}$. Integrating first
in the angular variable, we obtain for $0\le r\le a<R$
\[
\begin{aligned}
 \int_{-\pi}^{\pi}\frac{d\phi}{R^2+r^2+2Rr\cos\phi}
 &=\int_{-\infty}^\infty\frac{2\,dx}{(R+r)^2+(R-r)^2x^2}\\
 &=\frac{2}{R^2-r^2}
    \left[\arctan\left(\frac{R-r}{R+r}x\right)\right]_{-\infty}^\infty
 =\frac{2\pi}{R^2-r^2},
\end{aligned}
\]
where the first equality follows from the substitution $x=\tan(\phi/2)$.
Thus, writing $f(h)=\log\cosh h$, we have
\[
 \frac{\operatorname{area}(\log\Omega_v)}{2\pi}
 =\int_0^a\frac{r\,dr}{R^2-r^2}
 =\frac12\log\frac{R^2}{R^2-a^2}=f(h_v).
\]
The area of the cylinder is $2\pi L$. Since $\tan x\ge x$ for
$0\le x<\pi/2$, we obtain
\begin{equation}\label{eq:area}
 \sum_v f(h_v)\le L,\qquad
 f(h_v)=-\log\cos\psi_v\ge\tfrac12\psi_v^2.
\end{equation}
It is also easy to see that the ratio $f(h)/h^2$ extends to a strictly positive continuous function on $[0,L/2]$ taking the value $1/2$ at the origin; since $h_v\le L/2$ for every disk $\Omega_v$, it follows from \eqref{eq:area} that $\sum_v h_v^2<\infty$.

\subsection{Displacement along the walks}

We now translate a flow on the expanding spheres into upper bounds for the turn $|\Omega|$ and for distances in the flat cylinder. Notice that, apart from the requirement that the throughputs be square summable, the splitting proportions in the next lemma can be chosen arbitrarily; in particular, the angular and radial flows need not be coupled and are allowed to share vertices.

\begin{lemma}\label{lem:displace}
Consider flows as in Section~\ref{sec:splitting} with arbitrary splitting proportions, and assume that each flow satisfies $\sum_{n\ge1}\sum_{v\in G_n} b_v^2<\infty$. For a unit angular flow starting from $C\to D$, let $\mathcal A$ denote the set of new vertices that it uses. Then
\begin{equation}\label{eq:turnflow}
 |\Omega|\le\psi_C+\psi_D+2\sum_{v\in\mathcal A} b_v\psi_v .
\end{equation}
Now let $ij$ be a directed edge of $F_r$ carrying mass $q>0$ in one of the radial flows. Start with unit mass on $ij$ and use the same splitting proportions as in the given flow at all subsequent stages. Write $b_v^{ij}$ for the resulting throughput at $v$ if $v\in G_k$, $k>r$, and put $b_v^{ij}=0$ for $v\in V(F_r)$. Then
\begin{equation}\label{eq:radflow}
 \operatorname{dist}(p_i,p_j)\le h_i+h_j+2\sum_v b_v^{ij} h_v .
\end{equation}
Here and below we take the shortest distance in the flat cylinder. If one of the endpoints is $A$ or $B$, we omit the corresponding $h$-term and take the distance to the circle $t=0$ or $t=L$, respectively. Thus for $AP_i$ and $BP_i$ the left hand side of \eqref{eq:radflow} is $\tau_{P_i}$ and $L-\tau_{P_i}$, respectively.
\end{lemma}
\begin{proof}
Fix $o\in\operatorname{int}K$ and project the walks on $F_n$ radially from $o$ to the ideal sphere as in Proposition~\ref{turn:lift}. By that proposition, for $n$ sufficiently large every completed angular walk misses $0$ and $\infty$ and the change of continuous argument along it is $\Omega$.

Consider a passage through an intermediate vertex $v$. The part of the walk in the truncation disk of $v$ projects into $\Omega_v$. Now the arguments of points in $\Omega_v$ range over an interval of length $2\psi_v$, and $\log\Omega_v$ lies in the disk of radius $h_v$ about $p_v$. Thus the argument changes by at most $2\psi_v$ in absolute value, and the entry and exit points are at distance at most $2h_v$ in logarithmic coordinates.

At an endpoint $v\ne A,B$ we save a factor of two. Indeed, for \eqref{eq:turnflow} we complete the walk to the Euclidean center $z_v$ of $\Omega_v$, whose argument $\theta_v$ is the midpoint of the above interval. For \eqref{eq:radflow} we use instead the point of $\Omega_v$ with logarithmic coordinates $p_v=(\tau_v,\theta_v)$. The two bounds are thus $\psi_v$ and $h_v$, respectively. At $A$ or $B$ we stop where the projected terminal edge meets the corresponding boundary circle. It does not matter if part of the projection leaves the annulus, as passing from the closed strip $[0,L]\times(\mathbb R/2\pi\mathbb Z)$ to the full cylinder $\mathbb R\times(\mathbb R/2\pi\mathbb Z)$ does not alter distances between points of the strip.

It remains to estimate the contribution of the truncated edges. Observe that every edge of $F_n$, $n\ge1$, has at least one endpoint $v$ in $G_n$. We claim that for $n$ sufficiently large the logarithm of the projection of the truncated edge has diameter $O(s_v)$, even if we take a continuous determination of the argument rather than reduce it modulo $2\pi$. The implied constant may depend on $AB$ and $o$, but not on $n$, $v$ or the walk.

To see this, note first that the disks $\Omega_v$, $v\ne A,B$, are disjoint and lie in the annulus $1<|z|<e^L$. Thus
\[
 \pi\sum_{v\ne A,B}s_v^2\le\pi(e^{2L}-1)<\infty .
\]
Since the $G_n$ are disjoint, $s_v$ tends to zero uniformly for $v\in G_n$. Let $\alpha_v$ be the angular radius of $\Omega_v$ as seen from $o$. The visual metric at $o$ and the Euclidean metric are comparable on $1\le|z|\le e^L$, and so $\alpha_v=O(s_v)$. On the other hand, writing $R_v=\operatorname{dist}(o,Q_v)$, we have
\[
 \sin\alpha_v=\frac1{\cosh R_v}.
\]
Indeed, this follows from the hyperbolic right triangle with vertices $o$, the foot of the perpendicular from $o$ to $Q_v$, and a point of $Q_v$ which we let tend to infinity along a ray from this foot. In particular $R_v$ tends to infinity uniformly for $v\in G_n$.

Now let $y\in Q_v$ be the end of the truncated edge at $v$. The edge lies in the hyperbolic ball of radius $D_0$ about $y$, where $D_0$ is a common upper bound for the diameters of the lifted truncated cells. For $n$ sufficiently large we have $R_v>D_0$. Drawing a tangent from $o$ to the ball, we see that its angular radius $\beta_v$ satisfies
\[
 \sin\beta_v=\frac{\sinh D_0}{\sinh\operatorname{dist}(o,y)}
       \le\frac{\sinh D_0}{\sinh R_v},
\]
and hence $\beta_v=O(\alpha_v)$. But the ray from $o$ through $y$ ends in $\Omega_v$. Thus the projection of the edge lies in the spherical cap concentric with $\Omega_v$ on the visual sphere and of radius $\alpha_v+\beta_v=O(s_v)$. For large $n$ these caps stay a fixed distance away from $0$ and $\infty$, so that on each cap we can choose a branch of the logarithm with uniformly bounded derivative. This proves the claim.

Assign each step of the walk to one of its ends in $G_n$. At most two steps are assigned to any one visit to $v$, however often the walk returns to $v$. Adding the contributions along the walk and averaging with respect to the weights of the angular flow, we obtain
\[
 |\Omega|\le\psi_C+\psi_D+
  2\sum_{k=1}^n\sum_{v\in G_k}b_v\psi_v+C_0\sum_{v\in G_n}b_vs_v .
\]
Here $C_0$ is independent of $n$. The same argument applied to the walks obtained from $ij$ gives, for $n>r$ sufficiently large,
\[
 \operatorname{dist}(p_i,p_j)\le h_i+h_j+
  2\sum_{k=r+1}^n\sum_{v\in G_k} b_v^{ij} h_v+
  C_0\sum_{v\in G_n}b_v^{ij}s_v .
\]

For either of the original flows we have, by Cauchy--Schwarz and the area bound above,
\[
 \sum_{v\in G_n} b_vs_v
 \le \sqrt{e^{2L}-1}\left(\sum_{v\in G_n}b_v^2\right)^{1/2}
 \longrightarrow0
\]
as $n\to\infty$, since $\sum_{n\ge1}\sum_{v\in G_n}b_v^2<\infty$. Notice that it is the disks $\Omega_v$ that we need to be disjoint, not the projected edges.

To obtain the corresponding limit for $b_v^{ij}$, take any vertex $v\in G_k$ with $k>r$ and count its visits along the descendants of each occurrence of $ij$ in a walk $\gamma$ of the radial flow on $F_r$. We index these subwalks by the individual occurrences of $ij$ in $\gamma$, even when $\gamma$ traverses the same directed edge repeatedly; the corresponding subintervals in the parameter of the walk have disjoint interiors (although their geometric images may overlap), so their visits to $v$ are counted separately in the full subdivided walk. Since the splitting proportions are independent of $\gamma$, each occurrence of $ij$ contributes $b_v^{ij}$ visits to $v$ in expectation. Writing $N_{ij}(\gamma)$ for the number of occurrences of $ij$ in $\gamma$ and averaging with respect to the weights $q_\gamma$ (recalling that $q=\sum_\gamma q_\gamma N_{ij}(\gamma)$ is the mass carried by $ij$ on $F_r$), we find that
\[
 q b_v^{ij}
 =\sum_\gamma q_\gamma N_{ij}(\gamma)b_v^{ij}
 \le b_v .
\]
Because $q>0$ is fixed, it follows that $\sum_{v\in G_n} b_v^{ij}s_v\to0$ as $n\to\infty$ as well (and likewise that $\sum_{k>r}\sum_{v\in G_k}(b_v^{ij})^2<\infty$). Finally, the infinite series in \eqref{eq:turnflow} and \eqref{eq:radflow} converge by Cauchy--Schwarz, \eqref{eq:area}, and the square summability of $h_v$; letting $n\to\infty$ therefore proves both estimates.
\end{proof}

To absorb the linear terms in \eqref{eq:radflow} into the area terms $f(h_v)$ from \eqref{eq:area}, we shall make use of the elementary inequalities
\begin{align}
 wh-f(h)&\le H(w)=w\operatorname{arctanh}w+\tfrac12\log(1-w^2)
                  &&(0\le w<1),\label{eq:young}\\
 H(w)&\le 1.003\,w^2/2 &&(0\le w\le0.13),\label{eq:youngsmall}
\end{align}
valid for all $h\ge0$. Indeed, for $0\le w<1$ the function $h\mapsto wh-\log\cosh h$ attains its maximum on $[0,\infty)$ at $\tanh h=w$, which immediately gives \eqref{eq:young}. Differentiating yields $H'(w)=\operatorname{arctanh}w$, and integrating its power series term by term (with $H(0)=0$) gives
\begin{equation}\label{eq:youngseries}
 H(w)=\sum_{n\ge1}\frac{w^{2n}}{2n(2n-1)}
 \le\frac{w^2}{2}\left(1+\frac{w^2}{6(1-w^2)}\right)
 \qquad(0\le w<1),
\end{equation}
where in the inequality we have used the lower bound $2n(2n-1)\ge12$ for all $n\ge2$. For $0\le w\le0.13$ we have $w^2/(6(1-w^2))\le169/58986<0.003$, and \eqref{eq:youngsmall} follows.

\subsection{An estimate for disks in an annulus}

Let us first see how close one comes to proving $|\Omega|<\pi$ by applying Lemma~\ref{lem:displace} directly to the three flows of Proposition~\ref{prop:splitting}. Let $J$ range over the seven disks $C,D,P_1,\ldots,P_5$, and recall that $m_C=m_D=0.05$ and $m_{P_1}=\cdots=m_{P_5}=0.18$. Applying \eqref{eq:radflow} with $r=0$ to $AJ$ and $BJ$, multiplying both inequalities by $m_J$ and summing in $J$, we obtain
\[
 L=\sum_J m_J\big(\tau_J+(L-\tau_J)\big)
 \le 2\sum_J m_J h_J+2\sum_{v\in\mathcal R_A\cup\mathcal R_B} b_vh_v .
\]
We now add $q$ times \eqref{eq:turnflow} to this inequality, where $q>0$ is at our disposal. By \eqref{eq:area} we may replace $L$ on the left by $\sum_v f(h_v)$, and thus deduct $f(h_v)$ from the contribution of each disk on the right. Recall that $\mathcal A,\mathcal R_A,\mathcal R_B$ are disjoint and contain none of the seven disks $J$.

For $v\in\mathcal A$ we have, on completing the square,
\[
 2qb_v\psi_v-f(h_v)\le 2qb_v\psi_v-\tfrac12\psi_v^2\le 2q^2b_v^2,
\]
whereas for $v\in\mathcal R_A\cup\mathcal R_B$ we have $2b_v\le0.12$ by \eqref{split:seven}, and hence by \eqref{eq:young} and \eqref{eq:youngsmall}
\[
 2b_vh_v-f(h_v)\le H(2b_v)\le 2.006\,b_v^2.
\]
Similarly each of the $P_i$ contributes at most $H(0.36)$. There is a slight difference in the case of $C$ and $D$, as each of these disks occurs in both the radial and the angular estimates. We are thus led to introduce the quantity
\[
 G(a,b)=\sup_{h\ge0}\big(ah+b\arctan(\sinh h)-\log\cosh h\big)
\]
for real $a,b$. Note that $G(a,0)=H(a)$ for $0\le a<1$, and that $G(a,b)$ is finite for $a<1$, since $\arctan(\sinh h)$ is bounded and $\log\cosh h=h+O(1)$ as $h\to\infty$.

Thus $C$ and $D$ each contribute at most $G(0.10,q)$. Putting all this together and using \eqref{split:angular} and \eqref{split:seven}, we obtain
\[
 |\Omega|\le B(q)+\frac{0.012R_*}{q},\qquad
 B(q):=\frac{4R_*+2q^2 A_*+2G(0.10,q)+5H(0.36)}{q}.
\]
Unfortunately, even if we could replace $2.006$ by $2$ and thus dispense with the term $0.012R_*/q$, we would still fall short of the desired estimate. Indeed, taking $h=\log 2$ in the definition of $G$, we have
\[
 G(0.10,q)\ge 0.10\log 2+2q\arctan(1/3)-\log(5/4)
 >\frac1{15}+\frac{52}{81}q-0.224,
\]
where we have used $\log 2=2\operatorname{arctanh}(1/3)>2/3$, $2\arctan(1/3)>52/81$ and $\log(5/4)<1/4-1/32+1/192<0.224$. Since $H(0.36)\ge 0.36^2/2$ by \eqref{eq:youngseries}, we thus have
\[
 B(q)>1.28+1.30q+0.675/q
 \ge1.28+2\sqrt{1.30\cdot0.675}>3.15>\pi
\]
for every $q>0$. (To see the last inequality, for instance, apply $\arctan x\le x-x^3/3+x^5/5$ for $x\ge0$ to the two summands in $\pi/4=\arctan(1/2)+\arctan(1/3)$.)

Observe that as far as the identity $\tau_J+(L-\tau_J)=L$ is concerned, the seven points $p_J$ could all coincide. To take advantage of \eqref{eq:separation} we go one step further in the splitting before applying \eqref{eq:radflow}. For instance, after the first split the two edges from $U_i$ to $P_i$ and $P_{i+1}$ each carry a colored mass $\mu$. On these two portions of the flow we perturb the projection onto the first coordinate by the same small amount $\gamma>0$, but with opposite signs. Making the analogous perturbation at $V_i$ as well, we gain at least
\[
 2\mu\gamma\operatorname{dist}(p_{P_i},p_{P_{i+1}})
 \ge 2\mu\gamma(\psi_{P_i}+\psi_{P_{i+1}})
\]
in the lower bound for each pair $P_i,P_{i+1}$.

Of course a loss of order $\gamma$ in the upper bound could well offset this gain. However, the two factors by which we multiply the colored weights at $U_i$ are interchanged at $V_i$, and by the last assertion of Proposition~\ref{prop:splitting} corresponding virtual positions on the two sides receive the same mass of each color. Thus if we add up the contributions at each virtual position \emph{before} squaring, the terms linear in $\gamma$ cancel in pairs, leaving a loss of only $O(\gamma^2)$ in the bound for the sum of squares.

We turn to the details. For the purposes of Proposition~\ref{prop:annulus} there is no need to restrict the number of $P_i$ to five. As in \eqref{eq:separation} and \eqref{eq:area}, consider a collection of pairwise disjoint open disks in the annulus $1<|z|<e^L$, and let
\[
 C,\ D,\ P_1,\ldots,P_N \qquad(N\ge2)
\]
be distinct members of this collection.
Let $A$ and $B$ denote the two ends of the cylinder; we assume that the paths and weights obey the following three conditions.

\smallskip\noindent (i) Among the other disks choose three disjoint sets $\mathcal A,\mathcal R_A,\mathcal R_B$. Suppose that $\Omega\in\mathbb R$ satisfies \eqref{eq:turnflow} with weights $b_v\ge0$ on $\mathcal A$.

\smallskip\noindent (ii) For $X=A,B$ take a finite set of paths $XUJ$ with positive weights of sum one. Here $U\in\mathcal R_X$ and $J$ is one of the displayed disks. We require the same total weight $m_J$ at $J$ on each side and denote by $b_U$ the weight passing through $U$. Let $\mathcal U_X$ consist of the intermediate vertices $U$ and put $\mathcal W_X=\mathcal R_X\setminus\mathcal U_X$. We write $\mathcal U=\mathcal U_A\cup\mathcal U_B$ and denote by $E_X$ the set of distinct directed edges on the paths from $X$. For $e=ij\in E_X$ let $t_e$ be its total weight and assume \eqref{eq:radflow} with nonnegative weights $b_v^{ij}$ on $\mathcal W_X$. For $v\in\mathcal W_X$ put
\[
 b_v=\sum_{e=xy\in E_X} t_e b_v^{xy}.
\]
For $1\le i<N$ take distinct intermediate vertices $U_i$ on the $A$ side and $V_i$ on the $B$ side. Suppose that for $j=i,i+1$ the edges $U_iP_j,V_iP_j$ each carry at least $\mu>0$. On each of these edges we assign color $\nu=(i,j)$ to a portion of mass $\mu$, leaving all other mass uncolored. With $t_{e,\nu}$ the mass of color $\nu$ on $e$, set $b_{v,\nu}=\sum_{e=xy\in E_X}t_{e,\nu}b_v^{xy}$ on $\mathcal W_X$. Index the uncolored part by $\nu=0$.

\smallskip\noindent (iii) Partition $\mathcal W_A$ and $\mathcal W_B$ into corresponding groups $H_p,H'_p$. We assume that for each $\nu$, including zero,
\[
 \sum_{v\in H_p} b_{v,\nu}=\sum_{v\in H'_p} b_{v,\nu}=\bar b_{p,\nu},
 \qquad \bar b_p=\sum_\nu\bar b_{p,\nu},\quad
 \bar c_p=\bar b_p-\bar b_{p,0}.
\]
\smallskip\noindent Let $a_1,a_2$ bound $b_U,\bar b_p$, respectively, and take bounds
\[
 \sum_{v\in\mathcal A}b_v^2\le A_0,\qquad
 \sum_{U\in\mathcal U_X} b_U^2+\sum_p\bar b_p^2\le R_0,\qquad
 4\sum_p\bar b_p\bar c_p\le M_0 .
\]
The middle bound holds for $X=A$ and $X=B$ separately. Since $t_e b_v^{ij}\le b_v$ for $e=ij$ and $\sum_{v\in\mathcal W_X}b_v^2\le\sum_p\bar b_p^2$, Cauchy--Schwarz and \eqref{eq:area} give convergence in both displacement inequalities. Write $m_j=m_{P_j}$ and let $k_j$ count the pairs $(P_i,P_{i+1})$ containing $P_j$.

\begin{proposition}\label{prop:annulus}
Under conditions (i)--(iii), let $q>0$, $\gamma\ge0$, $\epsilon=\mu\gamma$ and $\delta\ge\mu(\sqrt{1+\gamma^2}-1)$. Suppose
\[
 \xi=\max\{2a_1+2\delta,\,2(1+\gamma)a_2\}<1,\qquad
 2m_C,\,2m_D,\,2m_j+2k_j\delta<1 .
\]
For $\Delta=(2a_1+2\delta)^2-4a_1^2$ and $\kappa\ge 1+\xi^2/[6(1-\xi^2)]$, we have
\[
\begin{aligned}
 q|\Omega|&\le 2q^2 A_0+\kappa\big(4R_0+\gamma^2 M_0+(N-1)\Delta\big)\\
 &\quad+G(2m_C,q)+G(2m_D,q)
        +\sum_{j=1}^N G(2m_j+2k_j\delta,-2k_j\epsilon).
\end{aligned}
\]
\end{proposition}

\begin{proof}
If $\gamma=0$, all the radial displacements are projected onto the first coordinate. For $\gamma>0$ we project the two paths through $U_i$ in different directions to obtain an additional term proportional to the distance between their endpoints. We make the same change at $V_i$. See Figure~\ref{fig:pairs}.

\begin{figure}[htbp]
\centering
\setlength{\unitlength}{0.98pt}
\begin{picture}(404,148)(-4,-8)
\small
\linethickness{0.4pt}
\Line(8,65)(76,114)\Line(76,114)(144,65)
\Line(144,65)(76,16)\Line(76,16)(8,65)
\Line(76,16)(76,114)
\Line(8,65)(51,65)\Line(101,65)(144,65)
\linethickness{0.95pt}
\Line(51,65)(76,114)\Line(51,65)(76,16)
\Line(101,65)(76,114)\Line(101,65)(76,16)
\put(8,65){\circle*{3.5}}\put(144,65){\circle*{3.5}}
\put(76,114){\circle*{3.5}}\put(76,16){\circle*{3.5}}
\put(51,65){\circle*{3.5}}\put(101,65){\circle*{3.5}}
\put(0,65){\makebox(0,0){$A$}}\put(152,65){\makebox(0,0){$B$}}
\put(76,125){\makebox(0,0){$P_i$}}\put(76,5){\makebox(0,0){$P_{i+1}$}}
\put(42,76){\makebox(0,0){$U_i$}}\put(110,76){\makebox(0,0){$V_i$}}
\linethickness{0.55pt}
\Line(198,0)(198,134)\Line(388,0)(388,134)
\multiput(198,134)(5,0){38}{\line(1,0){2}}
\multiput(198,0)(5,0){38}{\line(1,0){2}}
\put(198,-8){\makebox(0,0){$0$}}\put(388,-8){\makebox(0,0){$L$}}
\put(230,61){\circle{16}}\put(353,62){\circle{20}}
\put(301,94){\circle{24}}\put(275,31){\circle{30}}
\put(230,61){\circle*{3}}\put(353,62){\circle*{3}}
\put(301,94){\circle*{3}}\put(275,31){\circle*{3}}
\put(222,80){\makebox(0,0){$p_{U_i}$}}\put(364,81){\makebox(0,0){$p_{V_i}$}}
\put(301,115){\makebox(0,0){$p_{P_i}$}}\put(275,8){\makebox(0,0){$p_{P_{i+1}}$}}
\qbezier[21](275,31)(288,62.5)(301,94)
\linethickness{0.85pt}
\Vector(230,61)(301,94)\Vector(230,61)(275,31)
\Vector(353,62)(301,94)\Vector(353,62)(275,31)
\put(260,84){\makebox(0,0){$X$}}\put(244,40){\makebox(0,0){$Y$}}
\end{picture}
\caption{At left, the four edges carrying the colored portions of
mass $\mu$. At right, displacements on a lift of the cylinder.
The circles have radii $\psi_v$. The dotted segment joins the
two endpoints used in the projection.}\label{fig:pairs}
\end{figure}
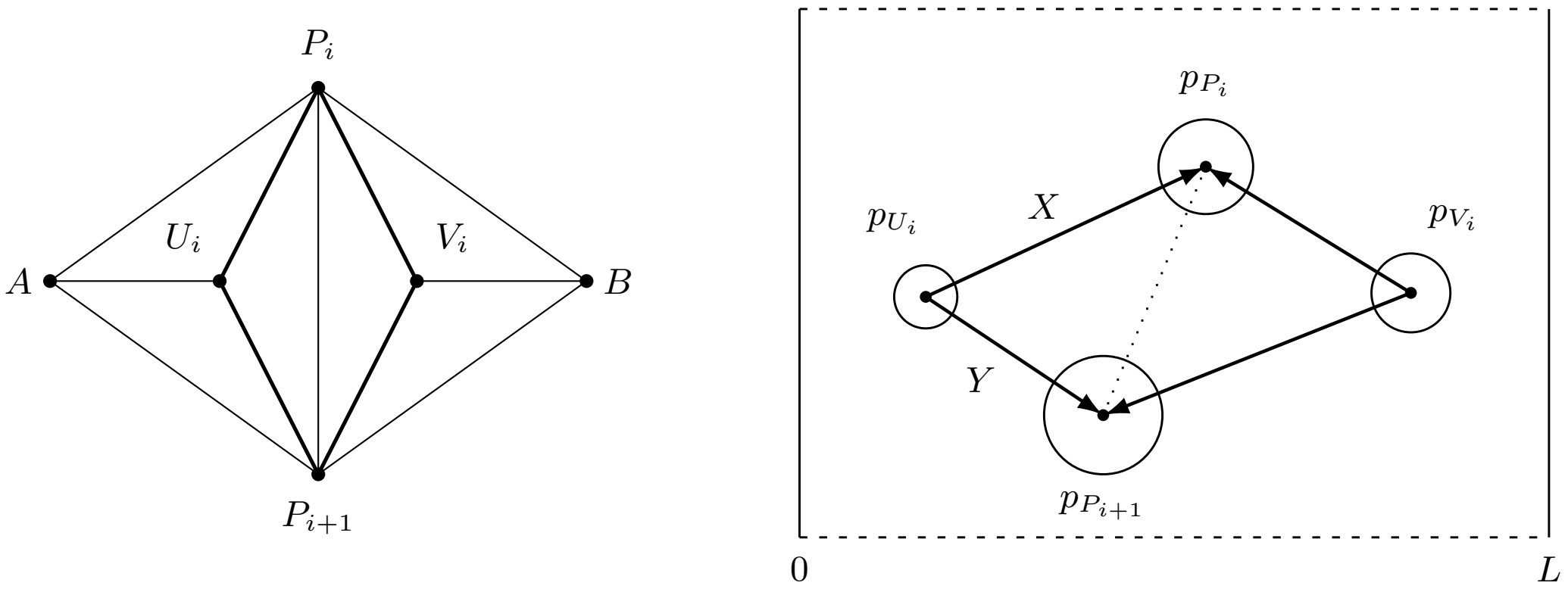

We abbreviate $\tau_{P_i},\theta_{P_i},h_{P_i},\psi_{P_i}$ to $\tau_i,\theta_i,h_i,\psi_i$. Write
\[
 u=\tau_i-\tau_{i+1},\quad
 v=\min_{k\in\mathbb Z}|\theta_i-\theta_{i+1}+2k\pi|,\quad
 (r,s)=\frac{(u,v)}{\sqrt{u^2+v^2}} .
\]
From \eqref{eq:separation} we see that $\sqrt{u^2+v^2}\ge\psi_i+\psi_{i+1}>0$, so the unit vector $(r,s)$ is well defined. Fix a lift of $p_{U_i}$ in $\mathbb R^2$, and let $X,Y$ be shortest displacement vectors from this point to lifts of $p_{P_i}$ and $p_{P_{i+1}}$, respectively. Then $X-Y$ has first coordinate $u$, while its second coordinate satisfies
\[
       (X-Y)_2\in\theta_i-\theta_{i+1}+2\pi\mathbb Z,
       \qquad |(X-Y)_2|\ge v .
\]
Having fixed $X,Y$, we may now choose a sign $\sigma=\pm1$ such that
$\sigma(X-Y)_2=|(X-Y)_2|\ge v$. (Thus any choice of shortest lifts
will do, even when $v=\pi$.) Since $s\ge0$, we have
\begin{align*}
 &(\mu+\epsilon r,\sigma\epsilon s)\cdot X+
  (\mu-\epsilon r,-\sigma\epsilon s)\cdot Y\\
 &\quad=\mu(\tau_i+\tau_{i+1}-2\tau_{U_i})
        +\epsilon\big(ru+s|(X-Y)_2|\big)\\
 &\quad\ge\mu(\tau_i+\tau_{i+1}-2\tau_{U_i})
        +\epsilon(ru+sv)\\
 &\quad=\mu(\tau_i+\tau_{i+1}-2\tau_{U_i})
        +\epsilon\sqrt{u^2+v^2}.
\end{align*}
Arguing similarly with $V_i$ in place of $U_i$ and $-\mu$ in place of
$\mu$ in the first coordinate of each coefficient vector, we obtain
the lower bound
\[
 -\mu(\tau_i+\tau_{i+1}-2\tau_{V_i})+\epsilon\sqrt{u^2+v^2}.
\]
Here $\epsilon,r,s$ are unchanged, but we choose $\sigma$ afresh for
the two shortest displacements from $p_{V_i}$.

On the other hand, by Cauchy--Schwarz each of the four inner products
is at most the corresponding distance in \eqref{eq:radflow} times the
length of the coefficient vector. Since $\epsilon=\mu\gamma$ and
$r^2+s^2=1$, we have
\[
 (\mu\pm\epsilon r)^2+\epsilon^2s^2=\mu^2(1+\gamma^2\pm2\gamma r).
\]
Thus, writing $\lambda_\pm=\sqrt{1+\gamma^2\pm2\gamma r}\le1+\gamma$,
we see that the coefficient of each distance is $\mu$ times the
corresponding entry of the array
\[
 \begin{array}{c|cc}
       &P_i&P_{i+1}\\ \hline
 U_i&\lambda_+&\lambda_-\\
 V_i&\lambda_-&\lambda_+
 \end{array} .
\]
Observe that the change of sign at $V_i$ interchanges the two factors.
Thus on adding the squares in either column the terms linear in
$\gamma$ cancel, giving $\lambda_+^2+\lambda_-^2=2(1+\gamma^2)$ rather
than $2\lambda_\pm^2=2(1+\gamma^2)\pm4\gamma r$. In particular, by
Cauchy--Schwarz,
\[
 \mu(\lambda_++\lambda_-)
 \le \mu\sqrt{2(\lambda_+^2+\lambda_-^2)}
 =2\mu\sqrt{1+\gamma^2}\le 2\mu+2\delta,
\]
where the last inequality follows from our hypothesis on $\delta$.

For the uncolored mass we take the first coordinate of the displacement
on the $A$ side and its negative on the $B$ side. Let us now sum over
all the paths. Ignoring for the moment the terms in $\epsilon$, we see
that the paths $AUJ$ and $BVJ$ contribute per unit mass
\[
 \tau_U+(\tau_J-\tau_U)=\tau_J,\qquad
 (L-\tau_V)-(\tau_J-\tau_V)=L-\tau_J,
\]
respectively, for any $J\in\{C,D,P_1,\ldots,P_N\}$.
Since each terminal disk carries the same total weight on the $A$ and $B$ sides, the terms $\tau_J$ cancel out and the unmodified contributions sum to $(m_C+m_D+\sum_{j=1}^N m_j)L=L$. Furthermore, each pair $P_i,P_{i+1}$ contributes at least $\epsilon(\psi_i+\psi_{i+1})$ at $U_i$ and the same amount at $V_i$, adding at least $2\epsilon(\psi_i+\psi_{i+1})$ in total. On the right hand side of \eqref{eq:radflow}, for each pair containing $P_j$ the two colored portions ending at $P_j$ change their contribution to the coefficient of $h_j$ from $2\mu$ to $\mu(\lambda_++\lambda_-)\le 2\mu+2\delta$. Recalling that each $P_j$ belongs to $k_j$ pairs and setting $\mathcal R=\mathcal R_A\cup\mathcal R_B$, we thus obtain
\begin{equation}\label{eq:projection}
\begin{aligned}
 L+2\epsilon\sum_{j=1}^N k_j\psi_j
 &\le 2m_C h_C+2m_D h_D\\
 &\quad+\sum_{j=1}^N(2m_j+2k_j\delta)h_j+
 \sum_{v\in\mathcal R} w_v h_v ,
\end{aligned}
\end{equation}
where $w_v$ is the resulting coefficient of $h_v$ in the sum. At each of the $2(N-1)$ apices $U_i,V_i$ only the two outgoing colored portions change, giving $w_v\le2b_v+2\delta$. At every other vertex of $\mathcal U$ we have $w_v=2b_v$. Since $(2b_v+2\delta)^2-4b_v^2\le\Delta$ on $\mathcal U$,
\[
 \sum_{U\in\mathcal U}w_U^2
 \le 4\sum_{U\in\mathcal U} b_U^2+2(N-1)\Delta .
\]

In $\mathcal W_A$ and $\mathcal W_B$ fix corresponding groups $H_p,H'_p$ and add the coefficients within each group first. Since all coefficients are nonnegative,
\[
 \sum_{v\in H_p\cup H'_p}w_v^2\le w^2+(w')^2,
 \qquad w=\sum_{v\in H_p}w_v,\quad w'=\sum_{v\in H'_p}w_v .
\]

For this fixed $p$, let us set $b_\nu=\bar b_{p,\nu}$, $b=\bar b_p$, and $c=\bar c_p$; here $b=\sum_\nu b_\nu$ (with the uncolored term $\nu=0$ included) and $c=b-b_0$. We also let $(\lambda_\nu,\lambda'_\nu)$ denote the factors on the $A$ and $B$ sides, namely
\[
 (\lambda_\nu,\lambda'_\nu)=
 \begin{cases}
 (1,1)&\text{if }\nu=0,\\
 (\lambda_+,\lambda_-)&\text{if }\nu=(i,i),\\
 (\lambda_-,\lambda_+)&\text{if }\nu=(i,i+1),
 \end{cases}
\]
where $\lambda_\pm$ are defined using the value of $r$ for the pair $(P_i,P_{i+1})$. In \eqref{eq:radflow}, every vertex $v\in\mathcal W_A\cup\mathcal W_B$ appears on the right hand side with a factor of $2$; summing $w_v$ over $v\in H_p$ and over $v\in H'_p$, we see from~(iii) that
\[
 w=2\sum_\nu b_\nu\lambda_\nu,\qquad
 w'=2\sum_\nu b_\nu\lambda'_\nu.
\]
Hence $w,w'\le2(1+\gamma)b\le\xi$. Cauchy--Schwarz gives
\[
 \frac{w^2}{4}
 =\left(\sum_\nu\sqrt{b_\nu}\,\sqrt{b_\nu}\lambda_\nu\right)^2
 \le b\sum_\nu b_\nu\lambda_\nu^2,\qquad
 \frac{(w')^2}{4}\le b\sum_\nu b_\nu(\lambda'_\nu)^2 .
\]
Since the sum of the two squared factors is $2$ on the
uncolored part and $2(1+\gamma^2)$ on each color,
\[
 \begin{aligned}
 w^2+(w')^2
 &\le4b\sum_\nu b_\nu\big(\lambda_\nu^2+(\lambda'_\nu)^2\big)\\
 &=4b\big(2(b-c)+2(1+\gamma^2)c\big)=8b^2+8\gamma^2bc.
 \end{aligned}
\]

Summing in $p$ accounts for both sides. We have $0\le w_v\le\xi$ and
\[
\begin{aligned}
 \sum_{v\in\mathcal R}w_v^2
 &\le 4\sum_{U\in\mathcal U}b_U^2+2(N-1)\Delta
 +8\sum_p\bar b_p^2+8\gamma^2\sum_p\bar b_p\bar c_p\\
 &\le8R_0+2(N-1)\Delta+2\gamma^2M_0 .
\end{aligned}
\]
By \eqref{eq:youngseries} and the choice of $\kappa$ we have $H(w)\le\kappa w^2/2$ for $0\le w\le\xi$. Thus from \eqref{eq:young} we obtain
\begin{equation}\label{eq:radcost}
\begin{aligned}
 \sum_{v\in\mathcal R}\big(w_v h_v-f(h_v)\big)
 &\le\frac{\kappa}{2}\sum_{v\in\mathcal R} w_v^2\\
 &\le\kappa\big(4R_0+\gamma^2M_0+(N-1)\Delta\big).
\end{aligned}
\end{equation}
Thus the change in the coefficient at each of the $2(N-1)$ apices costs us at most $\kappa\Delta/2$ in this estimate.

We now add $q$ times \eqref{eq:turnflow} to \eqref{eq:projection} and bring all terms other than $q|\Omega|$ to the right hand side. Since the disks occurring in these two inequalities are pairwise disjoint, we have $-L\le-\sum_v f(h_v)$ by \eqref{eq:area}, the sum extending over these disks. We have already estimated the contribution of $\mathcal R$ in \eqref{eq:radcost}. For $v\in\mathcal A$ we have, again by \eqref{eq:area},
\[
 2q b_v\psi_v-f(h_v)
 \le 2q b_v\psi_v-\tfrac12\psi_v^2
 = 2q^2 b_v^2-\tfrac12(\psi_v-2q b_v)^2,
\]
so that $\mathcal A$ contributes at most $2q^2\sum_{v\in\mathcal A}b_v^2\le 2q^2A_0$.

It remains to consider the terminal disks. Observe that $\psi_j$ occurs on the left of \eqref{eq:projection}, whereas $\psi_C$ and $\psi_D$ occur on the right of \eqref{eq:turnflow}. Thus for $P_j$ we have, by the definition of $G$,
\[
 (2m_j+2k_j\delta)h_j-2k_j\epsilon\psi_j-f(h_j)
 \le G(2m_j+2k_j\delta,-2k_j\epsilon).
\]
The corresponding bounds for $C$ and $D$ are $G(2m_C,q)$ and $G(2m_D,q)$ respectively, and the claim follows.
\end{proof}

\smallskip\noindent\emph{Remark.} To see what one loses by dropping the matching condition in~(iii), let us partition $\mathcal W_A$ and $\mathcal W_B$ independently, retaining the bounds $a_1,a_2,R_0,M_0$ on each side. For $X=A,B$ write $\bar b_{X,p,\nu},\bar b_{X,p},\bar c_{X,p}$ for the group sums on side $X$, and set
\[
 T_{X,i}=\sum_p\bar b_{X,p}
    \big(\bar b_{X,p,(i,i)}-\bar b_{X,p,(i,i+1)}\big).
\]
Let $r_i$ denote the value of $r$ for the pair $(P_i,P_{i+1})$. Applying Cauchy--Schwarz as before, but now to one side at a time, we obtain
\[
 \sum_{v\in\mathcal W_X} w_v^2\le
 4\sum_p(\bar b_{X,p}^2+\gamma^2\bar b_{X,p}\bar c_{X,p})
 \ \pm\ 8\gamma\sum_{i=1}^{N-1}r_iT_{X,i},
\]
where we take the $+$ sign for $A$ and the $-$ sign for $B$. The terms linear in the $r_i$ thus sum to $8\gamma\sum_{i=1}^{N-1}r_i(T_{A,i}-T_{B,i})$, which need not vanish. Since $|r_i|\le1$, we see from the factor $\kappa/2$ in \eqref{eq:radcost} that it suffices to add $4\kappa\gamma\sum_{i=1}^{N-1}|T_{A,i}-T_{B,i}|$ to the right hand side of Proposition~\ref{prop:annulus}.

\subsection{Completion of the turn estimate}

To prove Theorem~\ref{thm:turnbound}, fix a tetrahedron $ABCD$ prior to gluing and an edge $AB$ of prescribed valence $d$ (recall that $d\ge 7$). We shall verify the hypotheses of Proposition~\ref{prop:annulus} directly from the face pairings.

Let us first examine the ring around $AB$. Because the construction in Proposition~\ref{prop:cover} tracks local flags around $AB$, distinct local occurrences in the quotient remain separate in the lift. We label the lifted ring $C=P_0,P_1,\ldots,P_{d-1}=D$ so that $[A,C,D]$ is positively oriented on $F_0$. At every stage of the construction, a boundary edge $uv$ of current valence $a\le 3$ has $D_{uv}-a-3\ge 4-a$ interior vertices on the path over it (as $D_{uv}\ge 7$), so we can always make the choice of $4-a$ interior vertices called for in Section~\ref{sec:splitting}. Furthermore, distinct vertices correspond to distinct boundary planes of $K$; after normalizing at $A$ and $B$, the remaining disks therefore form a pairwise disjoint collection of open disks inside the annulus $1<|z|<e^L$.

\smallskip\noindent (i) We use the three flows of Proposition~\ref{prop:splitting}, namely the angular flow from $C$ to $D$ and the two radial flows from $A$ and $B$ to $C,P_1,\ldots,P_5,D$. (If $d>7$ we simply ignore the remaining disks in the ring.) Recall that for $X=A,B$ the marks at $C$ and $D$ exclude the apex over $XCD$ from the first split of both $XC$ and $XD$. By Lemma~\ref{ch:real} the sets $\mathcal A,\mathcal R_A,\mathcal R_B$ of new vertices used by the three flows are pairwise disjoint. None of these vertices lies on the ring.

By Proposition~\ref{turn:lift}, for all sufficiently large $n$ the completed projections of the angular walks on $F_n$ have one and the same real turn $\Omega$, independent of $n$. Since the throughputs of all three flows are square summable by Proposition~\ref{prop:splitting}, we may apply Lemma~\ref{lem:displace} to obtain \eqref{eq:turnflow}.

\smallskip\noindent (ii) Let $X$ be either $A$ or $B$, and consider the paths $XUJ$ on $F_1$ arising from the first split, discarding those of weight zero. Thus the set of intermediate vertices is $\mathcal U_X=\mathcal R_X\cap G_1$. Summing the entries in the row of \eqref{ch:first} corresponding to $J$, we see that the paths ending at $J$ have total weight $m_J$ for either choice of $X$. In particular the weights of the paths from $X$ sum to one.

For $1\le i\le 4$ let $U_i,V_i$ be the apices over $AP_iP_{i+1},BP_iP_{i+1}$ respectively. (All four pairs of faces are present even when $d=7$.) Observe that the masses on $U_iP_i$ and $U_iP_{i+1}$ are just the right share of $P_i$ and the left share of $P_{i+1}$ respectively, and similarly with $V_i$ in place of $U_i$. From \eqref{ch:first} we see that both shares are at least $280\cdot10^{-4}=0.028$. Thus for $j=i,i+1$ we may assign the color $(i,j)$ to a mass of exactly $0.028$ on each of $U_iP_j$ and $V_iP_j$.

Let $E_X$ denote the set of distinct directed edges $XU,UJ$ occurring in these paths. Applying Lemma~\ref{lem:displace} with $r=1$ to each of these edges, we obtain \eqref{eq:radflow} (in the case of $XU$ we measure the distance from the boundary circle corresponding to $X$).

Now fix $v\in\mathcal W_X$. Each visit to $v$ can be traced back to a unique occurrence of an edge on $F_1$. Thus the descendants of all occurrences of $e=xy$ contribute $t_e b_v^{xy}$ to the throughput at $v$. Since the splitting proportions do not depend on the color, the same argument applies to each color separately, including the uncolored part $\nu=0$. Summing over $e$, we obtain
\[
 b_v=\sum_{e=xy\in E_X}t_e b_v^{xy},\qquad
 b_{v,\nu}=\sum_{e=xy\in E_X}t_{e,\nu} b_v^{xy}.
\]

\smallskip\noindent (iii) To match up the two sides we use the positions in the virtual center children. For each such position $p$ at step $n+2$ ($n\ge 0$), let $H_p$ consist of the vertices on the $A$ side which represent $p$, and define $H'_p$ similarly on the $B$ side. As in Section~\ref{sec:splitting}, write $x=(x_0,x_1)$ for the virtual mass lists after the first split. Each colored vector $y_\nu$ supported on the leaf lists (and extended by zero on the center list) agrees on both sides, and the same holds for the uncolored remainder $y_0=x-\sum_{\nu\ne0}y_\nu$. Because the exact same splitting maps act on these lists, Lemma~\ref{ch:real} gives
\[
 \sum_{v\in H_p}b_{v,\nu}=(BS^n y_\nu)_p=\sum_{v\in H'_p}b_{v,\nu}
 \qquad(n\ge0).
\]
Notice that this matches the group totals even when $H_p$ and $H'_p$ differ in size; discarding any empty pairs then gives the desired partitions. Moreover, as the first step contributes only $\|x_0\|_2^2$ to the virtual sum of squares, it follows from \eqref{ch:products}, \eqref{en:sum} and Proposition~\ref{prop:splitting} that the required bounds hold for the group totals themselves. We may therefore take
\[
\begin{gathered}
 N=5,\qquad (k_1,\ldots,k_5)=(1,2,2,2,1),\qquad
 m_C=m_D=0.05,\quad m_j=0.18,\\
 (A_0,R_0,M_0)=(A_*,R_*,M_*)=(0.6521270836,0.1676184246,0.0363062),\\
 a_1=0.060,\quad a_2=0.46\cdot0.060,\quad \mu=0.028 .
\end{gathered}
\]

\begin{proof}[Proof of Theorem~\ref{thm:turnbound}]
Take
\[
 q=0.68,\qquad \gamma=\tfrac12,\qquad \epsilon=0.014,\qquad \delta=0.003306 .
\]
Then $(\mu+\delta)^2-\mu^2-\epsilon^2=65636\cdot10^{-12}>0$, $\xi=0.126612<0.13$ and $2m_j+2k_j\delta\le0.373224$. As in \eqref{eq:youngsmall}, we may take $\kappa=1.003$. The eight apices now give $8\Delta$ in the sum of squares, and the factor of $bc$ at the subsequent steps is $8\gamma^2=2$. The first two terms in Proposition~\ref{prop:annulus} satisfy
\[
\begin{aligned}
 2(0.68)^2 A_*&<0.6031,\\
 1.003\big[4R_*+M_*/4+4\big((0.12+2\delta)^2-0.12^2\big)\big]&<0.6882.
\end{aligned}
\]
The seven terms involving $G(a,b)$ come, in order, from $C,D$, from $P_1,P_5$ and from $P_2,P_3,P_4$. Their arguments and multiplicities are
\[
 \begin{array}{c|ccc}
 (a,b)&(0.10,0.68)&(0.366612,-0.028)&(0.373224,-0.056)\\ \hline
 \text{multiplicity}&2&2&3
 \end{array}
\]

Set $t=\tanh(h/2)$. Then
\[
 \arctan(\sinh h)=2\arctan t,\qquad
 \log\cosh h=2\operatorname{arctanh}(t^2).
\]
The function to maximize on $[0,1)$ and its derivative are
\[
 \begin{aligned}
 F(t)&=2\big(a\operatorname{arctanh}t+b\arctan t-\operatorname{arctanh}(t^2)\big),\\
 F'(t)&=\frac{2p(t)}{1-t^4},\qquad p(t)=a+b-2t+(a-b)t^2 .
 \end{aligned}
\]
Observe that $p'(t)=-2+2(a-b)t$ is monotone on $[0,1]$, so its largest value on this interval occurs at one of the endpoints (at $t=0$ when $a\le b$, and at $t=1$ otherwise). For our three pairs $(a,b)$, we compute $p(0)$, $p(1)$ and this maximum directly:
\[
\begin{array}{rr|rrr}
 a&b&p(0)&p(1)&\max_{[0,1]} p' \\ \hline
 0.10&0.68&0.78&-1.8&-2\\
 0.366612&-0.028&0.338612&-1.266776&-1.210776\\
 0.373224&-0.056&0.317224&-1.253552&-1.141552
\end{array}
\]
In each case we have $p(0)>0>p(1)$ and (with room to spare) $p'(t)<-1$ on $[0,1]$. In particular, $p$ is strictly decreasing with a unique zero $t_*\in(0,1)$. Since $F'(t)$ has the same sign as $p(t)$ on $[0,1)$, the derivative $F'$ goes from positive to negative across $t_*$, and hence $F$ attains its maximum there. To pin down $t_*$, we evaluate $p$ at a nearby point $t_0$ for each pair (taken in the same order as above):
\[
\begin{array}{c|rrr}
 t_0 &0.354&0.175&0.164\\ \hline
 p(t_0)&-0.00068328&0.0006969925&0.000768408704
\end{array}
\]
Combining $p(t_*)=0$ with the bound $p'<-1$, we see from the mean value theorem that $|t_*-t_0|\le |p(t_0)-p(t_*)|=|p(t_0)|<10^{-3}$ in every case. Between $t_0$ and $t_*$
we have $t<0.36$ and, by monotonicity,
$|p(t)|\le|p(t_0)|$. Integrating the bound on $|F'|$ gives
\[
 G(a,b)=F(t_*)\le F(t_0)+\frac{2\cdot10^{-6}}{1-0.36^4}
 <F(t_0)+3\cdot10^{-6}.
\]

In $a\operatorname{arctanh}t+b\arctan t$ bound the terms of
degree nine and higher by the sum of their absolute values.
Retain the first two terms of $\operatorname{arctanh}(t^2)$
as a lower bound. This yields $F(t)\le Q_1+Q_2+Q_3+Q_4$, where
\[
\begin{aligned}
 Q_1&=2(a+b)t(1+t^4/5),&
 Q_2&=2(a-b)t^3(1/3+t^4/7),\\
 Q_3&=-2t^2(1+t^4/3),&
 Q_4&=\frac{2(a+|b|)t^9}{9(1-t^2)} .
\end{aligned}
\]
For ease of verification, the four middle columns below round
$10^6 Q_j(t_0)$ upwards to integers. The last column adds
these four bounds and $3$ for the displacement of the maximum,
giving $10^6G(a,b)<U$.
\[
\begin{array}{r|rrrr|r}
 t_0& \lceil10^6Q_1\rceil&\lceil10^6Q_2\rceil&\lceil10^6Q_3\rceil&\lceil10^6Q_4\rceil&U\\ \hline
 0.354&553975&-17268&-251943&18&284785\\
 0.175&118537&1411&-61269&1&58683\\
 0.164&104065&1263&-53804&1&51528
\end{array}
\]
Thus the three bounds for $G$ are $0.2848$, $0.0587$, $0.0516$,
respectively. Adding the contributions gives
\[
 0.68|\Omega|<0.6882+0.6031+2(0.2848)+2(0.0587)+3(0.0516)=2.1331 .
\]
Finally the addition formula for the tangent and the alternating
series for $\arctan x$ give
\[
 \pi=4\sum_{x\in\{1/2,1/3\}}\arctan x
 >4\sum_{x\in\{1/2,1/3\}}
    \left(x-\frac{x^3}{3}+\frac{x^5}{5}-\frac{x^7}{7}\right)
 =\frac{1538665}{489888}>3.14 .
\]
Thus
\[
 0.68(3.14)-2.1331=0.0021>0,\qquad
 |\Omega|<\frac{21331}{6800}<\pi .
\]
\end{proof}

\section{Positivity of the turns and geometric realization}\label{sec:main}

We now turn to the final step in the proof of Theorem~\ref{thm:main}. By Theorem~\ref{thm:turnbound}, every turn lies in $(-\pi,\pi)$ and is thus the unique representative in this interval of its angle modulo $2\pi$. This bound by itself does not rule out negative turns; to determine their signs, we straighten the triangulation on each boundary component and count how many triangles have their orientation reversed.

\begin{proposition}\label{turn:positive}
Suppose that $|\Omega(AB,CD)|<\pi$ for every lifted edge $AB$ and every branch $CD$ of its ring. Then in fact all the turns are positive. Moreover, the four boundary planes of any lifted tetrahedron determine a compact nondegenerate hyperideal tetrahedron whose edge lengths are given by \eqref{cover:length} and whose interior dihedral angles are the corresponding turns.
\end{proposition}

To prove Proposition~\ref{turn:positive} we shall use a variant of an argument of Luo, Wu and Zhu \cite{LWZ}, who compared the angle sums at the vertices with the total curvature to show that balanced geodesic maps of triangulated surfaces are embeddings. In our case we can read off the winding number at each vertex of the straightened boundary triangulation from the link of the corresponding edge of the $3$-manifold. As the following lemma shows, these winding numbers already determine how many triangles have their orientation reversed by the straightening.

\begin{lemma}\label{turn:surface}
Let $X$ be a closed connected oriented surface with a triangulation (possibly with loops and multiple edges), and let $Y$ be a closed connected oriented hyperbolic surface. Let $f\colon X\to Y$ be a continuous map of degree $d$. Suppose that on each abstract triangle $\tau$ of $X$, $f$ lifts to a homeomorphism of $\tau$ onto a nondegenerate geodesic triangle $\Delta_\tau\subset\mathbb H^2$, taking sides to sides.

Give $\mathbb H^2$ the orientation lifted from $Y$. Set $\eta_\tau=+1$ or $-1$ according as the lift on $\tau$ preserves or reverses orientation, and let $F_-$ denote the number of triangles $\tau$ for which $\eta_\tau=-1$. We give each of the three angles of $\Delta_\tau$ the sign $\eta_\tau$. For each vertex $x$ of $X$, write $2\pi k_x$ for the sum of the signed angles at $x$, counting separately any corners of the same triangle which are identified with $x$. Then $k_x\in\mathbb Z$ for all $x$, and
\begin{equation}\label{eq:turnarea}
       F_-+\sum_x(k_x-1)=d\chi(Y)-\chi(X).
\end{equation}
In particular, if $d=1$, $\chi(X)=\chi(Y)$ and $k_x>0$ for all $x$, then $F_-=0$, $k_x=1$ for all $x$, and $f$ is an orientation-preserving homeomorphism.
\end{lemma}

\begin{proof}
Fix a vertex $x$ and list the ends of the edges at $x$ in positive cyclic order (thus a loop at $x$ occurs twice). Let $u_1,\ldots,u_m$ be the corresponding outgoing tangent directions at $f(x)$, and set $u_{m+1}=u_1$. Observe that the angle from $u_j$ to $u_{j+1}$, taken in $(-\pi,\pi)$, is just the signed angle at the intervening corner. Summing over $j$, we see that $2\pi k_x$ is zero modulo $2\pi$, and hence $k_x$ is an integer.

To prove \eqref{eq:turnarea}, let us compute the total signed area of the $\Delta_\tau$ in two ways. On the one hand, writing $V,E,F$ for the numbers of vertices, edges and triangles of $X$ respectively, we have
\[
 \sum_\tau\eta_\tau\operatorname{area}(\Delta_\tau)
    = \pi\sum_\tau\eta_\tau-2\pi\sum_x k_x
    = \pi(F-2F_-)-2\pi\sum_x k_x,
\]
since the area of a hyperbolic triangle is $\pi$ minus the sum of its angles.

On the other hand, let $n_\tau(y)$ be the number of preimages of $y\in Y$ in the interior of $\tau$. If $y$ does not lie on the image of any edge, then all its preimages are isolated and hence finite in number by compactness. Each preimage in $\tau$ contributes $\eta_\tau$ to the degree of $f$ \cite{Hatcher}, and thus
\[
 \sum_\tau\eta_\tau n_\tau(y)=d
\]
for almost every $y$, as the images of the edges form a finite union of projected geodesic segments. Now $n_\tau(y)$ also counts the lifts of $y$ to the interior of $\Delta_\tau$. Since the covering map $\mathbb H^2\to Y$ is a local isometry, the integral of $n_\tau$ over $Y$ is just the area of $\Delta_\tau$. Integrating the above identity and applying Gauss--Bonnet \cite{Ratcliffe}, we thus have
\[
 \sum_\tau\eta_\tau\operatorname{area}(\Delta_\tau)
    =d\operatorname{area}(Y)=-2\pi d\chi(Y).
\]
Comparing the two expressions and using $F/2=V-\chi(X)$ (since $3F=2E$), we obtain \eqref{eq:turnarea}.

It remains to verify the final assertion. Suppose that $d=1$, $\chi(X)=\chi(Y)$, and $k_x>0$ for every vertex $x$. Since $k_x$ is a positive integer, we have $k_x-1\ge0$ for all $x$, while $F_-\ge0$ trivially. The right hand side of \eqref{eq:turnarea} vanishes, so every term on the left hand side must vanish as well; thus $F_-=0$ and $k_x=1$ for all $x$. It follows that $f$ is an orientation-preserving local homeomorphism on the interior of every triangle. The same is true in the interior of each side, since the two triangles induce opposite orientations on their common side and hence their images lie locally on opposite sides of the same geodesic.

In showing that $k_x$ was an integer we allowed the successive angles at $f(x)$ to have either sign. But now they are all positive, and their sum is $2\pi k_x=2\pi$. Thus, as we go once around $x$, the corresponding sectors fill out a sufficiently small disk about $f(x)$ exactly once, so that $f$ is a local homeomorphism at $x$ also. Being an orientation-preserving local homeomorphism between closed connected surfaces, $f$ is a covering map. Since $d=1$, this covering has just one sheet and $f$ is a homeomorphism.
\end{proof}

\begin{proof}[Proof of Proposition~\ref{turn:positive}]
We may assume that $M$ is orientable, since passing to the orientation double cover (with the lifted metric and triangulation) changes neither the universal cover $K$ nor the edges, rings and turns in $K$. Orient $M$ compatibly with $K$, and fix a component $\Sigma$ of $\partial M$ and a lift $Q_A$ of $\Sigma$. For distinct boundary planes $Q_i,Q_j$ of $K$ we write
\[
 L_{ij}=\operatorname{dist}(Q_i,Q_j),\qquad
 c_{ij}=\cosh L_{ij}=-\langle v_i,v_j\rangle,\qquad s_{ij}=\sinh L_{ij}.
\]

Fix a lifted tetrahedron $ABCD$ with its truncation triangle at $A$ on $Q_A$. We wish to recover the three turns about $AB$, $AC$ and $AD$ in this tetrahedron as the signed angles of a single geodesic triangle in $Q_A$. For this we apply Proposition~\ref{prop:cover} three times, taking each of $AB$, $AC$ and $AD$ in turn as the initial edge. Observe that we get the same four boundary planes $Q_A,Q_B,Q_C,Q_D$ each time, even if two of these edges project to the same edge of $M$. Clearly, by the lifting property there is a unique identification of each of the resulting universal covers with $K$ taking the marked tetrahedron to our fixed lift and preserving the labels.

To the vertex of the lifted triangulation of $\Sigma$ at the $A$-end of $AB$ we assign the foot $X_B$ on $Q_A$ of the common perpendicular to $Q_A$ and $Q_B$, and similarly for $X_C$ and $X_D$. We have
\[
                        X_B=\frac{v_B+c_{AB} v_A}{s_{AB}}.
\]
In fact, $\operatorname{span}(v_A,v_B)$ cuts the hyperboloid in a geodesic perpendicular to both planes. To find where it meets $Q_A$ we need only project $v_B$ orthogonally onto $v_A^\perp$ and normalize. The projection $v_B+c_{AB}v_A$ has squared Lorentzian norm $-s_{AB}^2$ and is future pointing, since $c_{AB}>0$ and both $v_A$ and $v_B$ have negative inner product with any interior point of $K$.

Observe that the three points $X_B,X_C,X_D$ are distinct. For if, say, $X_B=X_C$, then $v_A,v_B,v_C$ would be linearly dependent. But the Gram determinant of these three vectors is
\[
             1-c_{AB}^2-c_{AC}^2-c_{BC}^2-2c_{AB}c_{AC}c_{BC}<0.
\]

To fix the signs, order $C,D$ so that $[A,C,D]$ is positive on the boundary of the star of $AB$. Then $[B,C,D]$ is the positive order on the truncation triangle at $A$ (labeling the vertices on $AB,AC,AD$ by $B,C,D$ respectively). To see this, take $A=0$ and $B,C,D$ to be the standard basis vectors in an affine model of the tetrahedron. The outward normals to $ACD$ and to the cut at $A$ point in the directions $(-1,0,0)$ and $-(1,1,1)$ respectively, whereas $(C-A)\times(D-A)=(1,0,0)$ and $(C-B)\times(D-B)=(1,1,1)$. Thus both orders are negative for the coordinate orientation, and hence both are positive for the orientation we are using.

Let us now compute the angle at $X_B$. Write $T=T_{X_B}Q_A=\operatorname{span}(v_A,v_B)^\perp$. The initial directions of the geodesics from $X_B$ to $X_C$ and $X_D$ are given by the orthogonal projections of $X_C$ and $X_D$ onto $T$. Since $X_C,X_D$ are already orthogonal to $v_A$ and $\operatorname{pr}_T v_A=0$, we have
\[
  \operatorname{pr}_T X_C=X_C+\langle X_C,X_B\rangle X_B
           =\frac{\operatorname{pr}_T v_C}{s_{AC}},\qquad
  \operatorname{pr}_T X_D=\frac{\operatorname{pr}_T v_D}{s_{AD}}.
\]
Thus we need only know the directions of the projections of $v_C$ and $v_D$. These are particularly easy to read off in the annular coordinates of Section~\ref{turn:section}. Indeed, the outward unit normal corresponding to a bounded disk of center $z$ and radius $s$ is
\[
  \left(\frac{\Re z}{s},\frac{\Im z}{s},
       \frac{|z|^2-s^2-1}{2s},\frac{|z|^2-s^2+1}{2s}\right),
\]
as one sees by taking the Lorentzian inner product with the null vector $(\Re\zeta,\Im\zeta,(|\zeta|^2-1)/2,(|\zeta|^2+1)/2)$ and obtaining $(s^2-|\zeta-z|^2)/(2s)$. Applying this formula to $\Omega_A=\{|z|<1\}$ and $\Omega_B=\{|z|>e^{L_{AB}}\}\cup\{\infty\}$ (reversing the sign in the latter case, since we are taking the exterior of the circle), we obtain
\[
   v_A=(0,0,-1,0),\qquad v_B=(0,0,c_{AB},s_{AB}),\qquad
   X_B=(0,0,0,1).
\]
In particular $T$ is the plane of the first two coordinates. Reading off these coordinates in the formula for the normal, we see that $\operatorname{pr}_T X_C$ and $\operatorname{pr}_T X_D$ are positive multiples of $z_C$ and $z_D$ respectively. Note also that the boundary orientation on $T$ agrees with the complex orientation: in the upper half-space model, $X_B$ sits at the top of the unit hemisphere $Q_A$, where the outward normal points downward just as on the finite part of the ideal boundary $S$. By Proposition~\ref{turn:lift}, the directed angle from $X_BX_C$ to $X_BX_D$ is thus congruent to $\Omega(AB,CD)$ modulo $2\pi$.

Since cyclically permuting $B,C,D$ preserves the orientation of the marked tetrahedron, repeating this computation at the other two corners gives the three congruences
\[
\begin{aligned}
 \measuredangle X_C X_B X_D &\equiv \Omega(AB,CD) \pmod{2\pi},\\
 \measuredangle X_D X_C X_B &\equiv \Omega(AC,DB) \pmod{2\pi},\\
 \measuredangle X_B X_D X_C &\equiv \Omega(AD,BC) \pmod{2\pi}.
\end{aligned}
\]
If the three feet were collinear, at the middle foot the angle would be $\pi$ modulo $2\pi$, contrary to the strict bound on the corresponding turn. Thus the feet form a nondegenerate triangle. Each directed angle in $(-\pi,\pi)$ is equal to its turn, and all three have the orientation sign of the ordered triangle $[X_B,X_C,X_D]$ (Figure~\ref{fig:sign}).

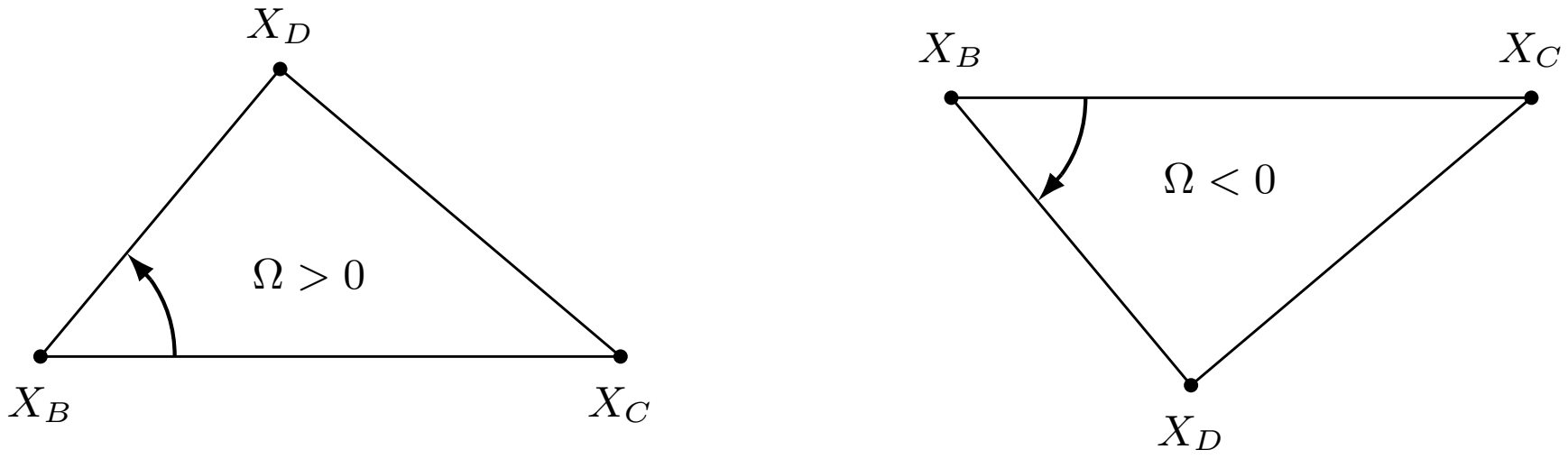
\begin{figure}[htbp]
\centering
\setlength{\unitlength}{1pt}
\begin{picture}(340,98)(0,0)
\small
\linethickness{0.55pt}
\Line(15,22)(136,22)\Line(15,22)(65,82)\Line(65,82)(136,22)
\Line(205,76)(326,76)\Line(205,76)(255,16)\Line(255,16)(326,76)
\put(15,22){\circle*{3}}\put(136,22){\circle*{3}}\put(65,82){\circle*{3}}
\put(205,76){\circle*{3}}\put(326,76){\circle*{3}}\put(255,16){\circle*{3}}
\put(15,12){\makebox(0,0){$X_B$}}\put(136,12){\makebox(0,0){$X_C$}}
\put(65,91){\makebox(0,0){$X_D$}}
\put(205,86){\makebox(0,0){$X_B$}}\put(326,86){\makebox(0,0){$X_C$}}
\put(255,6){\makebox(0,0){$X_D$}}
\linethickness{0.8pt}
\qbezier(43,22)(43,31)(38,38)
\Vector(38,38)(33,43.6)
\qbezier(233,76)(233,67)(228,60)
\Vector(228,60)(223,54.4)
\put(71,39){\makebox(0,0){$\Omega>0$}}
\put(261,59){\makebox(0,0){$\Omega<0$}}
\end{picture}
\caption{The order $[B,C,D]$ at the cut and the two possible signs of the image triangle. The directed angle at $X_B$ is read from the ray to $X_C$ towards that to $X_D$.}\label{fig:sign}
\end{figure}

We are now ready to construct a straightening map on $\Sigma$ in order to apply the signed area formula of Lemma~\ref{turn:surface}. Given any future timelike vector $Y$, set $\widehat Y=Y/\sqrt{-\langle Y,Y\rangle}$. On a lifted truncation triangle with barycentric coordinates $t_B,t_C,t_D$, we define
\[
   (t_B,t_C,t_D)\longmapsto \widehat{t_BX_B+t_CX_C+t_DX_D}.
\]
Because the future timelike cone is convex and the three feet $X_B,X_C,X_D$ are noncollinear, passing to the projective model we see that this map is a homeomorphism onto the geodesic triangle spanned by $X_B,X_C,X_D$, taking sides to sides. Observe that on setting $t_D=0$ we obtain $\widehat{t_BX_B+t_CX_C}$, which makes no reference to the third vertex $D$. Since the side pairings are affine in the original barycentric coordinates, we thus obtain the same map on $BC$ from either triangle (interchanging $B$ and $C$ if necessary).

We therefore have a continuous map of $Q_A$ to itself, equivariant under the stabilizer of $Q_A$ in the oriented covering group. Moving each point of $Q_A$ at constant speed along the geodesic segment joining it to its image, we obtain an equivariant homotopy from the identity to this map. In particular the induced map $f\colon\Sigma\to\Sigma$ is homotopic to the identity and hence has degree one \cite{Hatcher}.

To conclude that $F_-=0$ it now suffices, by Lemma~\ref{turn:surface} with $X=Y=\Sigma$, to show that $k_x=1$ for every vertex $x$ of the triangulation. Fix $x$, and lift the corresponding edge end to the $A$-end of a lifted edge $AB$ of valence $d$. Since the edge circuit fixes the two ends separately, in going once around $AB$ we encounter at $A$ precisely one lift of each corner at $x$. In the notation of Proposition~\ref{turn:lift}, the vertices of the $i$th truncation triangle occur in the positive order $[B,P_i,P_{i-1}]$, so that by the preceding computation the signed angle at $B$ is $\Omega(AB,P_iP_{i-1})$. Summing over $i$ and applying Proposition~\ref{turn:lift}, we obtain
\[
  2\pi k_x=\sum_{i=0}^{d-1}\Omega(AB,P_iP_{i-1})=2\pi,
\]
so that $k_x=1$ as desired. We conclude that $F_-=0$. As $\Sigma$ was arbitrary, the straightening preserves orientation on every truncation triangle, and hence all the turns are positive.

It remains to construct the truncated hyperideal tetrahedron determined by the four boundary planes. Since the three feet $X_B,X_C,X_D$ are noncollinear on $Q_A$, they are linearly independent in $v_A^\perp$; as $v_A$ is not orthogonal to itself, the foot formula immediately implies that the four normals $v_A,v_B,v_C,v_D$ are linearly independent. We may therefore form the affine $3$-simplex spanned by these normals, writing a general point in the simplex as
\[
        Y=\sum_i t_i v_i,\qquad t_i\ge0,\qquad\sum_i t_i=1 .
\]
Inside this simplex, we retain the polytope defined by the four inequalities $\langle Y,v_i\rangle\le0$. Notice that this region has nonempty interior in the simplex, as all four inequalities hold strictly at the barycenter $t_i=1/4$ (since $c_{ij}>1$ for all $j\ne i$).

We next verify that the four closed corners where $\langle Y,v_i\rangle\ge0$ are pairwise disjoint. Indeed, suppose that $\langle Y,v_i\rangle\ge0$ for some index $i$. If $t_i\ne1$, then $t_j>0$ for at least one $j\ne i$, and using $c_{ij}>1$ we obtain
\[
      t_i\ge\sum_{j\ne i}c_{ij}t_j>\sum_{j\ne i} t_j=1-t_i,
\]
which forces $t_i>1/2$ (a bound that holds trivially when $t_i=1$ as well). Since the coordinates $t_i$ sum to $1$, at most one of them can exceed $1/2$, so the four closed corners cannot meet. For each $i$, the hyperplane $\langle Y,v_i\rangle=0$ thus separates $v_i$ from the remaining three vertices, meeting each open edge $ij$ at
\[
                    Y_{ij}=\frac{c_{ij}v_i+v_j}{1+c_{ij}}.
\]
Its section of the simplex is simply the triangle with these three vertices, and because the corners are disjoint, this triangle is unaffected by the other three cuts. All four original vertices of the simplex are removed. To identify the vertices of the resulting polytope, note that at least three supporting faces must meet at any vertex; since the four cutting faces are disjoint, at most one of them can pass through a given vertex, leaving at least two original faces. Thus every vertex lies on some open edge $ij$ of the simplex. But all that remains of this edge is the segment $[Y_{ij},Y_{ji}]$, and both endpoints are vertices (at either endpoint one cutting hyperplane meets the edge transversely, the other three inequalities being strict). This gives precisely the twelve vertices $Y_{ij}$. We see also that each of the four triangular faces has been cut down to a hexagon.

To see that the polytope lies in the future timelike cone it suffices, by convexity, to check this at the vertices. Now for $i,j,k$ distinct we have
\[
\begin{aligned}
 \langle Y_{ij},v_i\rangle&=0,&
 \langle Y_{ij},v_j\rangle&=1-c_{ij}<0,\\
 \langle Y_{ij},v_k\rangle&=-\frac{c_{ij}c_{ik}+c_{jk}}{1+c_{ij}}<0,&
 \langle Y_{ij},Y_{ij}\rangle&=\frac{1-c_{ij}}{1+c_{ij}}<0 .
\end{aligned}
\]
In particular $Y_{ij}$ is timelike. To see that it is future pointing, let $X$ be any interior point of $K$. Then $v_i$ and $v_j$ both have negative inner product with $X$, and hence so does their positive linear combination $Y_{ij}$.

On projectivizing we thus obtain a compact hyperbolic polytope with nonempty interior. This is indeed a truncated hyperideal tetrahedron, since the normal to the lateral face $ijk$ is orthogonal to each of $v_i,v_j,v_k$, and so this face meets $Q_i,Q_j,Q_k$ at right angles.

Normalizing $Y_{ij}$, we recover the foot on $Q_i$ of the common perpendicular to $Q_i$ and $Q_j$. In fact, we have
\[
       \widehat Y_{ij}=\frac{c_{ij}v_i+v_j}{s_{ij}},\qquad
       -\langle\widehat Y_{ij},\widehat Y_{ji}\rangle=c_{ij},
\]
and hence the edge $ij$ has length $L_{ij}$. To compute the interior dihedral angle at $AB$, say, we need only take the section by $Q_A$, which is perpendicular to $AB$. But $\widehat Y_{AB}=X_B$, and similarly for $C,D$, so that the angle in question is just $\angle X_C X_B X_D$. This we have already seen to be the positive turn $\Omega(AB,CD)$, as desired.
\end{proof}

\begin{proof}[Proof of Theorem~\ref{thm:main}]
For each model tetrahedron of $\mathcal T$ choose a lift to $K$ and apply Theorem~\ref{thm:turnbound} and Proposition~\ref{turn:positive} to obtain an ordinary realization. Observe that the choice of lift is immaterial. Indeed, let $\gamma$ be a deck transformation of $K$ over $M$ taking one lift to another. By uniqueness of the common perpendicular to any two of the four labeled boundary planes, $\gamma$ takes each of the twelve feet for the first lift to the corresponding foot for the second, and hence takes one convex hull to the other. In particular $\gamma$ need not preserve orientation, so that even in the nonorientable case we need not pass to the orientation double cover as we did in proving positivity. We thus have a well-defined shape for each model tetrahedron, with every local occurrence of an edge $e$ having length $L_e$.

We claim that each prescribed face pairing is realized by an isometry. In fact, the two lateral hexagons already agree in the lengths $x,y,z$ of three alternate sides, these being the lengths of the corresponding edges of the tetrahedra. As the hexagons are right-angled, the length $u$ of the truncation side between $x$ and $y$ is given by (see \cite{Buser})
\[
              \cosh u=\frac{\cosh z+\cosh x\cosh y}{\sinh x\sinh y}.
\]
By cyclic permutation we see that the other three lengths agree as well. Now apply an isometry of $\mathbb H^2$ so as to make two corresponding directed sides coincide, with the two hexagons in the same half-plane. Since all the angles are right angles, the remaining sides must then coincide in turn, proving the claim.

Let $M'$ be the space obtained by gluing the truncated tetrahedra by these isometries. To construct a cellular homeomorphism $h\colon M'\to M$, first identify corresponding labeled edges. For each pair of hexagons extend $h$ over one of the two and use the face pairing to define it on the other. We can now extend $h$ over the truncation triangles and finally over the truncated tetrahedra, which are topological balls.

Next, we verify that the hyperbolic structure extends smoothly across the edges and boundary. Lift a circuit about an edge $e$ to a circuit about $AB$. By Propositions~\ref{turn:lift} and~\ref{turn:positive}, the dihedral angles around $AB$ sum to $2\pi$, so that $\Theta_e(L)=2\pi$; meanwhile, the return isometry fixes the two ends separately and hence fixes the edge pointwise. Let us introduce cylindrical coordinates $(r,\phi,s)$ about this edge, where $s$ denotes arclength from a chosen end, given on the hyperboloid by
\[
  (r,\phi,s)\longmapsto
   (\sinh r\cos\phi,\sinh r\sin\phi,\cosh r\sinh s,\cosh r\cosh s).
\]
In these coordinates the metric takes the form $dr^2+\sinh^2r\,d\phi^2+\cosh^2r\,ds^2$. Around any interior point of $e$, the incident sectors fit together with the same $s$-coordinate and fill out a full circle in $\phi$, giving a genuine hyperbolic ball; at the two ends, where the perpendicular cuts sit at $s=0$ and $s=L_e$, the sectors assemble into hyperbolic half-balls. Along each side of a truncation triangle, the two incident right angles add up to a straight angle. It follows that $M'$ carries a hyperbolic metric with totally geodesic boundary \cite{FP}, which is automatically complete by compactness.

Finally, the edge lengths $L$ solve the extended angle equations with every tetrahedron ordinary, so their uniqueness follows immediately from Proposition~\ref{prop:obstruction}.
\end{proof}

We also record how the resulting geometric decomposition respects the marking. Notice that the question of isotopy raised just before the conjecture in \cite{CFMP} is stronger than the assertion below, since a homotopy of pairs permits points of the boundary to move within the boundary.

\begin{proposition}\label{turn:marking}
Equip $M$ with the metric of Section~\ref{sec:cover}. Then the cellular homeomorphism $h\colon M'\to M$ constructed above is homotopic as a map of pairs to an isometry $g\colon M'\to M$ taking the tetrahedra to their straightened images.
\end{proposition}

\begin{proof}
By lifting $h$, we identify the universal cover of $M'$ (as a cell complex) with $K$. Because each foot $\widehat Y_{ij}$ belongs to the boundary plane $Q_i\subset K$, convexity of $K$ implies that every realized tetrahedron lies inside $K$. Whenever two lifted tetrahedra share a face $ABC$, they have the same lateral hexagon there, since its six vertices depend only on the three planes $Q_A,Q_B,Q_C$. At the corner $A$, the original truncation triangles induce opposite orientations on their common side, whereas both straightening maps are orientation-preserving by Proposition~\ref{turn:positive}; their straightened images in $Q_A$ must therefore lie on opposite sides of the geodesic through $X_B$ and $X_C$. As the plane of the shared hexagon intersects $Q_A$ along this geodesic, the two realized tetrahedra sit on opposite sides of their common hexagon.

The inclusions of the individual realized tetrahedra therefore patch together into a local isometry $\widetilde g$ into $K$. Indeed, around an interior point of an edge there is no folding across any face and the dihedral angles sum to $2\pi$, so the incident sectors cover a neighborhood exactly once (and the same argument applies at each end of an edge, using the perpendicular half-ball). Observe also that a point in a realized tetrahedron lies on $\partial K$ only if it belongs to one of its truncation triangles: for any given cut of the tetrahedron, the nine feet on the other three cuts lie strictly on its inner side, and every foot lies strictly on the inner side of all boundary planes of $K$ outside these four. Since $\widetilde g$ is equivariant for the full deck group, it descends to a local isometry $g\colon M'\to M$. Because $M'$ is compact and $M$ is connected, the image of $g$ is both open and closed, so $g$ is a finite covering map \cite{Hatcher}. Under the identification of universal covers via $\widetilde h$, both $\widetilde g$ and $\widetilde h$ are equivariant for the same deck action and send each lifted boundary component into the same boundary plane. For every $x$, the geodesic segment in $K$ from $\widetilde h(x)$ to $\widetilde g(x)$ stays in $K$, and remains in the corresponding boundary plane whenever $x$ lies on a lifted boundary component; geodesic interpolation thus descends to a homotopy of maps of pairs from $h$ to $g$. In particular, $g_*$ is surjective on fundamental groups (since $h$ is a homeomorphism), which means that the index of its image (and hence the number of sheets of $g$) is equal to one. Thus $g$ is an isometry.
\end{proof}

\section{Edge lengths}\label{sec:length}

In this section, we prove Theorem~\ref{thm:quant}. The upper bound on the dihedral angles follows directly from Theorem~\ref{thm:turnbound} and Proposition~\ref{turn:positive}. To establish the two-sided bounds on the lengths, we use all the edges of the ring, choosing the flows independently for the estimates of the total turn and the width of the annulus. The resulting bound on $d_eL_e$ puts all lengths in a common neighborhood of zero as $m$ increases. To obtain the correction term in \eqref{eq:asym} we shall then average, for each $e$, the expansions of $\alpha_a/L_a$ over the $d_e$ local edges $a$ which map to $e$.

\subsection{Two-sided bounds}

Fix a lift $AB$ of $e$, and write $d=d_e$, $L=L_e$. Let $\mathcal V_0=\{P_0,\ldots,P_{d-1}\}$ denote the set of vertices of the ring. We claim that
\begin{equation}\label{length:sharp}
 \frac{\pi^2}{2(1+A_*)}\le dL\le\frac{1687904}{66975}.
\end{equation}
For the lower bound we shall use $d$ angular flows, one starting with unit mass on each of the branches $P_iP_{i-1}$ as in Section~\ref{sec:splitting}. For the upper bound we shall use two radial flows, one from $A$ and one from $B$, distributing the unit mass in each case equally among the $d$ spokes.

There is now no harm in an angular flow and a radial flow using the same new vertex, as they enter into different estimates. We do, however, need to know that no two angular flows use the same new vertex, and similarly for the two radial flows.

To see this, consider either family of flows by itself. We show by induction on $n$ that no face of $F_n$ contains active edges belonging to distinct flows. This is clear for $n=0$, since each face contains just one branch and the two spokes in that face issue from the same vertex. Suppose now that the assertion holds for $F_n$, and consider a face $uzz'$ of $F_{n+1}$ lying over $uv$. As $zz'$ is inactive, we need only consider the case in which $uz$ and $uz'$ are both active. At least one of $z,z'$ (say $z$) is interior to the path over $uv$. But then $uz$ receives all its mass from $uv$, whereas $uz'$ can only receive mass from $uv$ or from another side of a face of $F_n$ containing $uv$. By the induction hypothesis all this mass comes from the same flow, which closes the induction. In particular the apex over each face can be used by at most one flow, and the same is true of the interior vertices of the path over each edge.

Let us first establish the lower bound. If $V$ denotes the set of new vertices used by any one of the angular flows, we have
\[
 \max_{v\in V\cap G_n} b_v\le 0.212\cdot 0.46^{n-1}
 \quad(n\ge 1),
 \qquad
 \sum_{v\in V} b_v^2\le A_*,
\]
by Proposition~\ref{prop:splitting} (see \eqref{split:angular}). In particular the throughputs are square summable, and we may apply Lemma~\ref{lem:displace}.

Let $\mathcal N$ be the union of these $d$ disjoint sets $V$, so that $\sum_{v\in\mathcal N}b_v^2\le dA_*$. Summing \eqref{eq:turnflow} over all the branches, we obtain at least $2\pi$ on the left, since the turns themselves sum to $2\pi$ by Proposition~\ref{turn:lift}. On the right each vertex of the ring occurs twice as an endpoint, whereas each $v\in\mathcal N$ occurs in just one of the sums. Dividing by two and applying Cauchy--Schwarz and \eqref{eq:area}, we conclude that
\[
\begin{aligned}
 \pi&\le\sum_{v\in\mathcal V_0}\psi_v+\sum_{v\in\mathcal N}b_v\psi_v\\
 &\le\left(\left(d+\sum_{v\in\mathcal N}b_v^2\right)
             \sum_{v\in\mathcal V_0\cup\mathcal N}\psi_v^2\right)^{1/2}
 \le\sqrt{2Ld(1+A_*)}.
\end{aligned}
\]
This gives the desired lower bound.

We turn to the upper bound. Here the splitting is somewhat simpler than in Section~\ref{sec:splitting}, as we no longer have to single out any one branch of the ring. At each of $A$ and $B$ we start with a cyclic chain of $d$ spokes of type $I$, and can use \eqref{hc:split} from the outset, with no marks and no omitted apex. The proof of Lemma~\ref{ch:real} goes through with the last and first spokes regarded as consecutive. Thus the first center child is of cyclic type $(IIJ)^d$, and the $d$ leaf children are all of type $KIIK$.

In the first splitting each apex receives two shares of $0.16/d$, as compared with a single share of $0.34/d$ at each of the two interior positions of a spoke. Thus the largest mass is $\max\{0.34,2\cdot0.16\}/d=0.34/d$. Also, if $x$ is the initial mass vector, so that $x_i=1/d$ for $0\le i<d$, the second sum in \eqref{en:form} now has $d$ terms rather than $d-1$, the additional term being $2C_Ix_{d-1}x_0$. We thus have
\[
 E(x,x)=\frac{D_I+2C_I}{d}
       =\frac{0.8916+2\cdot0.0682}{d}=\frac{1.028}{d}.
\]
Let $V$ now denote the set of new vertices used by either one of the radial flows. Applying the cyclic version of \eqref{en:sum} and Lemma~\ref{ch:real}, and recalling that each subsequent splitting multiplies the maximum mass by at most $0.46$, we obtain
\[
 \max_{v\in V\cap G_n} b_v\le \frac{0.34}{d}\cdot 0.46^{n-1}
 \quad(n\ge 1),
 \qquad
 \sum_{v\in V} b_v^2\le \frac{1.028}{d}.
\]
Thus the throughputs are again square summable.

Now for each $i$ let us add the two inequalities \eqref{eq:radflow} for $AP_i$ and $BP_i$. The point is that the left hand sides add up to $\tau_{P_i}+(L-\tau_{P_i})=L$, independently of $i$. Averaging over $i$, we pick up a contribution of $2h_{P_i}/d$ from the two endpoint terms at $P_i$. As for the remaining terms, let $\mathcal R$ be the union of the two sets $V$. Conditioning on the initial spoke, we see that
\[
 \frac1d\sum_{i=0}^{d-1}\bigl(b_v^{AP_i}+b_v^{BP_i}\bigr)=b_v
 \qquad(v\in\mathcal R).
\]
Thus if we set $q_v=1/d$ on $\mathcal V_0$ and $q_v=b_v$ on $\mathcal R$, we have $L\le2\sum_v q_vh_v$, where $v$ ranges over $\mathcal V_0\cup\mathcal R$. Doubling this inequality and subtracting $\sum_v f(h_v)$ from both sides, we conclude from \eqref{eq:area} and \eqref{eq:young} (noting that $0\le4q_v\le4/d\le4/7<1$) that
\[
 L\le2L-\sum_v f(h_v)\le\sum_v(4q_vh_v-f(h_v))\le\sum_v H(4q_v).
\]
From \eqref{eq:youngseries} we have $H(w)\le w^2C(t)/2$ for $0\le w\le t<1$, where $C(t)=1+t^2/[6(1-t^2)]$. We could take $t=4/7$ throughout, but we do a little better by observing that on $\mathcal R$ we have $4q_v\le 4\cdot0.34/d$. We thus take $t=4/7$ on $\mathcal V_0$ and $t=1.36/7=34/175$ on $\mathcal R$. Hence
\[
\begin{aligned}
 dL &\le 8d\left(C(4/7)\sum_{v\in\mathcal V_0}q_v^2+
                 C(34/175)\sum_{v\in\mathcal R}q_v^2\right)\\
    &\le 8\left(\frac{107}{99}+2\cdot1.028\,\frac{88985}{88407}\right)
     =\frac{1687904}{66975}<25.21.
\end{aligned}
\]
This proves \eqref{length:sharp}. The lower bound exceeds $2.98$ since $\pi>3.14$.

\subsection{The first correction to the lengths}

By \eqref{length:sharp}, $L_e<25.21/m$ for every $e$. To keep the error bound uniform in $d_e/m$ we expand $\alpha_a/L_a$ at each local edge $a$, before taking the mean over $a\mapsto e$.

\begin{figure}[htbp]
\centering
\setlength{\unitlength}{1pt}
\begin{picture}(296,96)
\linethickness{0.55pt}
\polyline(12,48)(76,84)(135,48)(76,12)(12,48)
\linethickness{0.85pt}
\multiput(76,12)(0,6){6}{\line(0,1){3.5}}
\multiput(76,50.5)(0,6){6}{\line(0,1){3.5}}
\linethickness{1.15pt}
\Line(12,48)(135,48)
\put(12,48){\circle*{2.8}}
\put(135,48){\circle*{2.8}}
\put(76,12){\circle*{2.8}}
\put(76,84){\circle*{2.8}}
\put(4,48){\makebox(0,0){$0$}}
\put(143,48){\makebox(0,0){$1$}}
\put(76,92){\makebox(0,0){$2$}}
\put(76,4){\makebox(0,0){$3$}}
\put(49,56){\makebox(0,0){$a$}}
\put(85,64){\makebox(0,0){$\bar a$}}
\linethickness{0.8pt}
\put(182,17){\vector(1,0){88}}
\put(182,17){\vector(3,4){48}}
\put(182,17){\circle*{2.8}}
\linethickness{0.5pt}
\qbezier(202,17)(202,27)(194,33)
\put(211,31){\makebox(0,0){$\alpha_a$}}
\put(280,17){\makebox(0,0){$w_2$}}
\put(238,85){\makebox(0,0){$w_3$}}
\end{picture}
\caption{The six local edges and the projections $w_2,w_3$ of the last two normals onto the plane perpendicular to the first two.}\label{fig:localcorrection}
\end{figure}
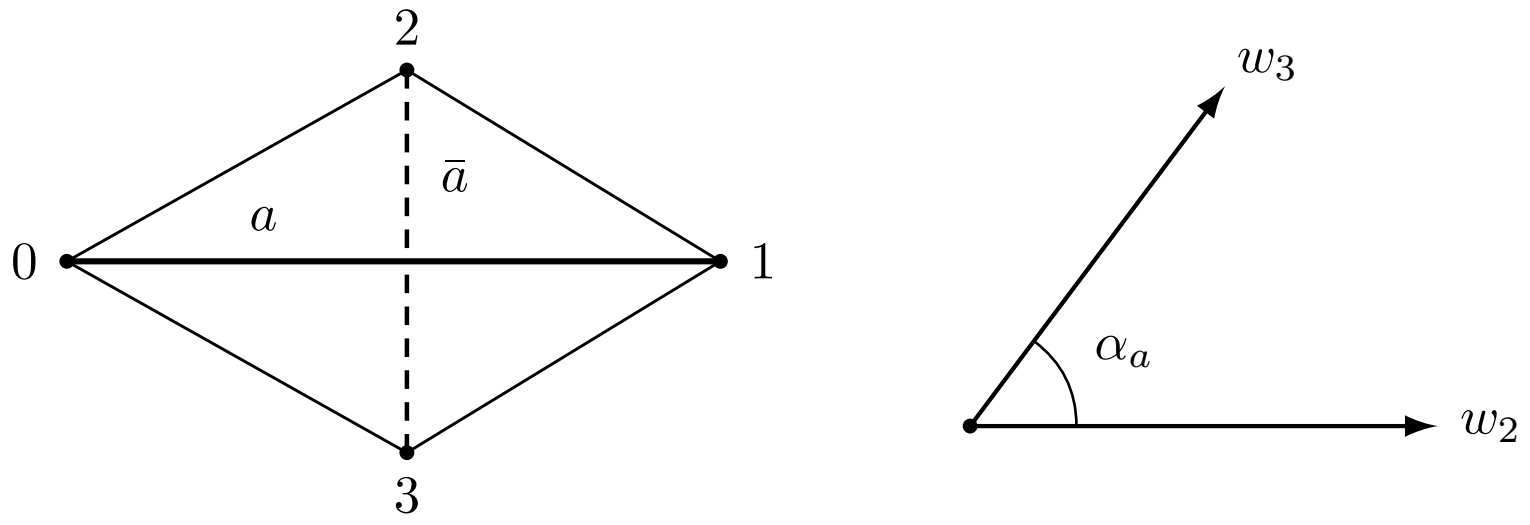

Number the vertices of a tetrahedron $0,1,2,3$ and take $a=01$. Put $y_b=L_b^2$ at each of its six edges and $\eta=\max_b y_b$. In Figure~\ref{fig:localcorrection} the four thin sides are the edges $b\sim a$ and the dashed edge is $\bar a$. We count the six positions separately even if some are identified in the triangulation.

Use $G,\Delta,R,S,N$ of Section~\ref{sec:pre} with $x_{ij}=\cosh L_{ij}$. At $y=0$ one has $\Delta=16$, $R=S=N=4$, so $\alpha_a$ is acute for $m$ sufficiently large. By \eqref{disc} and \eqref{sine},
\[
 \sin\alpha_a=\sinh L_a\,T(y),\qquad T(y)=\sqrt{\frac{\Delta}{RS}}.
\]
Let $J$ denote the $4\times4$ matrix with all entries one. Writing $G_0$ for the value of $G$ at the origin, we have $G_0=2I-J$ and $G_0^{-1}=I/2-J/4$.
For each edge $b$ there are two entries of $G-G_0$ equal to $1-x_b=-y_b/2+O(\eta^2)$, and the corresponding entries of $G_0^{-1}$ are both $-1/4$.
Thus, expanding $-\det G$, $R$ and $S$ to first order, we have
\[
\begin{aligned}
 \Delta/16&=1+\operatorname{tr}\bigl(G_0^{-1}(G-G_0)\bigr)+O(\eta^2)
          =1+\tfrac14\sum_b y_b+O(\eta^2),\\
 R/4&=1+\tfrac12(y_a+y_{02}+y_{12})+O(\eta^2),\\
 S/4&=1+\tfrac12(y_a+y_{03}+y_{13})+O(\eta^2).
\end{aligned}
\]
Observe that $y_a$ occurs in both of the last two sums, $y_{\bar a}$ in neither, and each of the other four $y_b$ in just one. Thus on taking the square root of $\Delta/(RS)$ we obtain
\[
 T(y)=1+\frac18\left(y_{\bar a}-\sum_{b\sim a}y_b-3y_a\right)+O(\eta^2).
\]
There are two further contributions to the coefficient of $y_a$, one from $\sinh L_a/L_a$ and the other from $\alpha_a/\sin\alpha_a$. In fact these contributions are equal.
To see this, write $U(t)=\sinh\sqrt t/\sqrt t$ and $V(t)=\arcsin\sqrt t/\sqrt t$. Both functions are analytic at the origin and both have the expansion $1+t/6+O(t^2)$. Since $\sin^2\alpha_a=y_a U(y_a)^2T(y)^2=y_a+O(\eta^2)$, we have
\[
\begin{aligned}
 \frac{\alpha_a}{L_a}
 &=U(y_a)T(y)V\bigl(y_aU(y_a)^2T(y)^2\bigr)\\
 &=(1+y_a/3)T(y)+O(\eta^2)\\
 &=1-\frac{y_a}{24}+\frac18\left(y_{\bar a}-\sum_{b\sim a}y_b\right)+O(\eta^2).
\end{aligned}
\]
We shall also need the fact that $\alpha_a/L_a$ is analytic in the six variables $y_b$ at the origin.
Indeed, $\cosh\sqrt{y_b}$ is entire in $y_b$, and $\Delta,R,S$ are positive at the origin. Thus the product in the first line is analytic on a neighborhood of the cube $|y_b|\le\rho$ for some absolute $\rho>0$, which we take small enough that $N>0$ on this cube.
If the second partial derivatives of this product are bounded in absolute value by $B$ on the cube, Taylor's formula on the segment from $0$ to $y$ bounds the error in the last line by
\[
 \tfrac12 B\left(\sum_b |y_b|\right)^2
 \le18B\eta^2\le18B(25.21)^4 m^{-4}.
\]
As the choice of the local edge merely permutes the six variables, the same $\rho$ and $B$ work for every tetrahedron of every triangulation. It thus suffices to take $m$ large enough that $(25.21/m)^2\le\rho$.

Now let $e$ be an edge of $\T$. Since $L_a=L_e$ whenever $a\mapsto e$, and $\sum_{a\mapsto e}\alpha_a=2\pi=d_e\ell_e$, we have on averaging
\[
 \frac{\ell_e}{L_e}
 =\frac{1}{d_e}\sum_{a\mapsto e}\frac{\alpha_a}{L_a}
 =1-\frac{L_e^2}{24}+
 \frac{1}{8d_e}\sum_{a\mapsto e}
 \left(y_{\bar a}-\sum_{b\sim a}y_b\right)+O(m^{-4}).
\]
Note that the error is still at most $18B(25.21)^4m^{-4}$, irrespective of the number of tetrahedra or the largest valence, since we are taking an average and not a sum.

We use the estimate for $\ell_e/L_e$ twice. First, since all the $y_b$ are $O(m^{-2})$, we see that $L_e/\ell_e=1+O(m^{-2})$ for every $e$. Thus $y_b=\ell_b^2(1+O(m^{-2}))=\ell_b^2+O(m^{-4})$ for every local edge $b$, as $\ell_b\le 2\pi/m$.
Inserting this back into the estimate and using $(1+u)^{-1}=1-u+u^2/(1+u)$, we obtain \eqref{eq:asym}.

If all the valences are equal, each of the $d_e$ summands in \eqref{eq:asym} is $(4-1)\ell_e^2$, there being four edges adjacent to $a$ and one opposite to $a$. Thus
\[
 \frac{L_e}{\ell_e}
 =1+\left(\frac1{24}+\frac{4-1}{8}\right)\ell_e^2+O(\ell_e^4)
 =1+\frac5{12}\ell_e^2+O(\ell_e^4).
\]
This proves Theorem~\ref{thm:quant}.\qed

\section{Volume and the distribution of the valences}\label{sec:volume}

For the proof of Theorem~\ref{thm:volume}, let us first disregard the length equations. We can then solve the angle sum equations simply by assigning the angle $\ell_e=2\pi/d_e$ to each of the $d_e$ occurrences of $e$. The $d_e$ lengths thus obtained for $e$, however, need not agree.

How much does the volume change if we insist that these lengths agree? We shall see that the change is absorbed by the error term in Theorem~\ref{thm:volume}. We shall compute the quartic term by comparison with regular tetrahedra, and then obtain convergent expansions for both the lengths and the volume to all orders.

For $0<t<\pi/3$ let $R(t)$ and $r(t)$ denote respectively the volume and the edge length of the regular truncated tetrahedron of dihedral angle $t$.
Given six real numbers $y_a$ on the edges of a tetrahedron, we wish to measure how far they are from being all equal. For this purpose let $(a_i,\bar a_i)$, $i=1,2,3$, be the three pairs of opposite edges and set
\[
 s_i=y_{a_i}+y_{\bar a_i},\quad \delta_i=y_{a_i}-y_{\bar a_i},\qquad
 D(y)=\sum_{i<j}(s_i-s_j)^2+\sum_i\delta_i^2 .
\]
If $\bar y=\frac16\sum_a y_a$, then $2\bar y$ is the mean of $s_1,s_2,s_3$. Grouping the edges in opposite pairs, we thus have
\[
 \|y-\bar y\mathbf1\|_2^2
 =\frac12\sum_i\big(\delta_i^2+(s_i-2\bar y)^2\big)
 =\frac12\sum_i\delta_i^2+\frac16\sum_{i<j}(s_i-s_j)^2 .
\]
In particular $D(y)$ is comparable, up to absolute constants, to the square of the distance from $y$ to the diagonal.

\begin{proposition}\label{vol:compare}
Let $Y_e=\ell_e^2$ and $Y_\sigma=P_\sigma Y$. Then as $m\to\infty$ we have
\begin{equation}\label{vol:variance}
 \operatorname{Vol}(M)-\frac16\sum_e d_e R(\ell_e)
 =\frac1{64}\sum_\sigma D(Y_\sigma)
   +O\left(\sum_\sigma\|Y_\sigma\|_\infty D(Y_\sigma)\right).
\end{equation}
In particular, for $m$ sufficiently large the left hand side of \eqref{vol:variance} is nonnegative, with equality if and only if all the edges of $\T$ have the same valence.
\end{proposition}

\subsection{Comparison with a regular tetrahedron}

Let us first compute $R(t)$ to fourth order. As $t$ decreases to zero the regular truncated tetrahedron tends to a regular ideal octahedron \cite{CFMP}. Thus by the volume formula and the continuity of the covolume \cite{Ushi,LY,FM,Thurston} we have
\[
 R(0)=v_8,\qquad \cov(0)=2v_8=16\Lambda(\pi/4),\qquad
 \Lambda(u)=-\int_0^u\log|2\sin s|\,ds .
\]
Taking all six $x_{ij}$ equal to $\cosh r$ in \eqref{clip}, we have $\cos t=\cosh r/(2\cosh r-1)$, whence
\[
 \cosh r(t)=\frac{\cos t}{2\cos t-1}
 =1+\frac{t^2}2+\frac{11t^4}{24}+O(t^6),\qquad
 r(t)=t+\frac5{12}t^3+O(t^5).
\]
(The coefficient $5/12$ is the same as that obtained in \eqref{eq:asym} for equal valences.) Since all six angles vary at the same rate, the Schl\"afli formula gives $R'(t)=-3r(t)$. Integrating from $0$ to $t$, we obtain
\begin{equation}\label{vol:regular}
 R(t)=v_8-\frac32t^2-\frac5{16}t^4+O(t^6).
\end{equation}

\begin{proof}[Proof of Proposition~\ref{vol:compare}]
Let us work for the moment with a single tetrahedron $\sigma$, with edge lengths $x=(x_a)$. Recall from Section~\ref{sec:length} that for $x$ positive and sufficiently small we have
\begin{equation}\label{vol:angle}
 \alpha_a(x)=x_a H_a(x^2),\qquad
 H_a(y)=1-\frac{y_a}{24}
 +\frac18\left(y_{\bar a}-\sum_{b\sim a}y_b\right)
 +O(\|y\|_\infty^2),
\end{equation}
where $x^2=(x_a^2)_a$ and the $H_a$ are analytic at the origin. Integrating $d\cov=\sum_a\alpha_a\,dx_a$ along the line segment from $0$ to $x$, we obtain
\[
\begin{aligned}
 \cov(x)-2v_8
 &=\int_0^1\sum_a t x_a^2 H_a(t^2x^2)\,dt\\
 &=\frac12\sum_a x_a^2+2Q_\sigma(x)+O(\|x\|_\infty^6),
\end{aligned}
\]
Indeed, each unordered pair of distinct edges occurs twice in the sum over $a$, and the terms of degree four acquire a factor of $\int_0^1 t^3\,dt=1/4$. Note also from the first equality that $\cov(x)$ is analytic in $x^2$ near the origin.

Now suppose we are given six dihedral angles $\beta=(\beta_a)$. Consider the problem of minimizing $f_\beta(x)=(\cov(x)-\sum_a\beta_a x_a)/2$. The critical point equations are simply $\alpha(x)=\beta$.
By \eqref{vol:angle} the map $x\mapsto\alpha(x)$ extends analytically to a neighborhood of the origin and has derivative $I$ there. It thus has a local analytic inverse $x^-$.
Observe that the extension commutes with each of the six coordinate reflections, and hence so does $x^-$. In other words, $x_a^-$ is odd in $\beta_a$ and even in the other five variables. We may therefore write
\[
 x_a^-(\beta)=\beta_a g_a(\beta^2),\qquad g_a(0)=1,
\]
where each $g_a$ is analytic at the origin. For $\beta$ positive and sufficiently small we thus have $x^-(\beta)>0$ and $\Delta>0$, and by convexity of $\cov$ this critical point minimizes $f_\beta$.

The length $x_a^-(\beta)$ depends in general on all six angles. For comparison, let $x_a^+(\beta)=r(\beta_a)$ be the length we would obtain if all six angles were equal to $\beta_a$. Set
\[
 F_\pm(y)=f_\beta(x^\pm(\beta)),\qquad y=\beta^2 .
\]

We now take $\beta=P_\sigma\ell$ on each tetrahedron $\sigma$ of $\T$. Since $d_e\ell_e=2\pi$ for every $e$, we have from \eqref{energy} and the minimizing property of $L$ that
\[
 \sum_\sigma f_{P_\sigma\ell}(P_\sigma l)=\cE(l)/2,\qquad
 \min_{l>0}\cE(l)/2=\cE(L)/2=\operatorname{Vol}(M).
\]
If we allow the various occurrences of an edge to have different lengths, we can minimize each summand separately by taking $x=x^-(P_\sigma\ell)$. This can only decrease the minimum and so gives a lower bound for $\operatorname{Vol}(M)$. On the other hand, the vectors $x^+(P_\sigma\ell)$ are the restrictions of a single global trial vector $l_e=r(\ell_e)$, giving an upper bound. We thus have the two-sided estimate
\[
 \sum_\sigma F_-(Y_\sigma)\le\operatorname{Vol}(M)\le\sum_\sigma F_+(Y_\sigma).
\]

Our next step is to compare both $F_-$ and $F_+$ with the average of the regular volumes, $B(y)=\frac16\sum_a R(\beta_a)$. Note first that $F_-$ and $F_+$ are analytic in $y$ near the origin: for $F_-$ this follows from the form of $x^-$ and the analyticity of $\cov(x)$ in $x^2$, while for $F_+$ it follows from the fact that $r(t)=2\operatorname{arsinh}(\sin(t/2)/\sqrt{2\cos t-1})$ extends to an odd analytic function around $t=0$. For either choice $x=x^\pm(\beta)$, completing the square in the quadratic terms gives
\[
\begin{aligned}
 F_\pm(y)&=v_8-\frac14\sum_a y_a+\frac14\sum_a(x_a-\beta_a)^2
             +Q_\sigma(x)+O(\|y\|_\infty^3)\\
 &=v_8-\frac14\sum_a y_a+Q_\sigma(\beta)+O(\|y\|_\infty^3),
\end{aligned}
\]
where in the second step we used the relation $x_a/\beta_a=1+O(\|y\|_\infty)$ to absorb $\sum_a(x_a-\beta_a)^2$ and $Q_\sigma(x)-Q_\sigma(\beta)$ into the cubic error term.

We now combine the regular expansion \eqref{vol:regular} with the algebraic identity
\begin{equation}\label{vol:qidentity}
 192 Q_\sigma(\beta)
 =\sum_i(s_i^2-2\delta_i^2)-6\sum_{i<j}s_i s_j
 =-10\sum_a y_a^2+3D(y).
\end{equation}
Since
\[
 B(y)=v_8-\frac14\sum_a y_a-\frac{5}{96}\sum_a y_a^2+O(\|y\|_\infty^3),
\]
we thus see that $U_\pm:=F_\pm-B-D/64$ satisfies $U_\pm(y)=O(\|y\|_\infty^3)$. This estimate by itself does not suffice for \eqref{vol:variance}, as $D(y)$ can be arbitrarily small compared with $\|y\|_\infty^2$.

To get around this difficulty we expand $U_\pm$ about $\bar y\mathbf1$ instead of the origin. Observe that for $y=c\mathbf1$, with $c>0$ sufficiently small, both $x^-$ and $x^+$ give the regular truncated tetrahedron of angle $\sqrt c$, and so $U_\pm(c\mathbf1)=0$. But the symmetries of the tetrahedron act transitively on its edges, so that the six partial derivatives of $U_\pm$ at $c\mathbf1$ are all equal. Thus for each $a$ we have
\[
 \partial_a U_\pm(c\mathbf1)=\frac16\frac{d}{dc}U_\pm(c\mathbf1)=0.
\]
On the other hand, since $U_\pm$ is analytic and vanishes to order at least three at the origin, its second derivatives are $O(\|y\|_\infty)$ on the entire line segment joining $\bar y\mathbf1$ to $y$. By Taylor's theorem we thus have
\[
 |U_\pm(y)|\le C\|y\|_\infty\|y-\bar y\mathbf1\|_2^2
 \le C\|y\|_\infty D(y).
\]
Summing over $\sigma$ and noting that $\sum_\sigma B(Y_\sigma)=\tfrac16\sum_e d_eR(\ell_e)$, we obtain \eqref{vol:variance} from the upper and lower bounds for $\operatorname{Vol}(M)$. As $F_-(Y_\sigma)$ is just the volume of the tetrahedron with angles $P_\sigma\ell$, we also obtain the following bound for the increase in volume on imposing the length equations:
\[
 0\le\operatorname{Vol}(M)-\sum_\sigma F_-(Y_\sigma)
 \le \sum_\sigma(F_+-F_-)(Y_\sigma)
 \le 2C\sum_\sigma\|Y_\sigma\|_\infty D(Y_\sigma).
\]
Finally, as $\max_\sigma\|Y_\sigma\|_\infty=4\pi^2/m^2$, we can write the right hand side of \eqref{vol:variance} as
\[
 \left(\frac1{64}+O(m^{-2})\right)\sum_\sigma D(Y_\sigma).
\]
For $m$ sufficiently large this is positive unless $D(Y_\sigma)=0$ for every $\sigma$, i.e. unless the six valences on each tetrahedron are equal. This common valence does not change as we pass from one tetrahedron to the next across a face, and hence is constant throughout $\T$ by face connectivity. Conversely, if all the valences are equal, the tetrahedra are regular and we have equality.
\end{proof}

\begin{proof}[Proof of Theorem~\ref{thm:volume}]
From \eqref{vol:regular} and \eqref{vol:qidentity} we have
\[
 B(Y_\sigma)+\frac1{64}D(Y_\sigma)
 =v_8-\frac14\sum_{a\subset\sigma}Y_a+Q_\sigma(P_\sigma\ell)
 +O\left(\sum_{a\subset\sigma}Y_a^3\right).
\]
Since $D(y)=O(\|y\|_\infty^2)$, we also have $\|Y_\sigma\|_\infty D(Y_\sigma)=O(\sum_{a\subset\sigma}Y_a^3)$. Summing over $\sigma$ and applying \eqref{vol:variance}, we obtain \eqref{vol:expansion}, since
\[
\begin{aligned}
 -\frac14\sum_\sigma\sum_{a\subset\sigma}Y_a
 &=-\frac14\sum_e d_e\ell_e^2=-\pi^2\sum_e d_e^{-1},\\
 \sum_\sigma\sum_{a\subset\sigma}Y_a^3
 &=\sum_e d_e\ell_e^6=(2\pi)^6\sum_e d_e^{-5}.
\end{aligned}
\]
\end{proof}

\subsection{Higher terms}

Note that in the above proof we did not use the crude estimate
\[
 \sum_e d_e\ell_e^6\le \left(\frac{2\pi}{m}\right)^4\sum_e d_e\ell_e^2.
\]
For the summand corresponding to $e$ this would cost us a factor of $(d_e/m)^4$, and we have placed no upper bound on $d_e/m$. To avoid a similar loss in carrying the length and volume expansions to all orders, it is convenient to work in $L^p$ on the set of edges, giving each edge $e$ mass $d_e$.

\begin{proposition}\label{vol:all}
Let $m\ge m_0$, where $m_0$ is a sufficiently large absolute constant. Then for each edge $e$ and each integer $k\ge0$ there is a homogeneous polynomial $w_{e,k}(Y)$ of degree $k$, with $w_{e,0}=1$, such that we have the absolutely convergent expansions
\begin{equation}\label{vol:series}
 \frac{L_e}{\ell_e}=\sum_{k\ge0} w_{e,k}(Y),\qquad
 \operatorname{Vol}(M)=Nv_8-\frac14\sum_{k\ge0}
 \frac{\sum_e d_e Y_e w_{e,k}(Y)}{k+1}.
\end{equation}
More precisely, for some absolute constant $C>0$ we have
\[
 \max_e |w_{e,k}(Y)|\le (C\|Y\|_\infty)^k,\qquad
 \sum_e d_e Y_e |w_{e,k}(Y)|\le C^k\sum_e d_e Y_e^{k+1}.
\]
In particular, on truncating the second series at $k=j$ we incur an error of $O_j(\sum_e d_e^{-2j-3})$. Furthermore, to compute $w_{e,k}(Y)$ one needs only the incidences and valences within $k$ steps of $e$, where in one step one may pass from an edge to any other edge of the same tetrahedron.
\end{proposition}

\begin{proof}
Let us first solve the angle equations formally, replacing $2\pi$ by $2\pi t$ at each edge. We write
\[
 l_e(t)=t\ell_e W_e(t^2),\qquad W_e(z)=\sum_{k\ge0}w_{e,k}(Y)z^k.
\]
Let $\mathcal I$ denote the set of pairs $(\sigma,a)$ with $a$ a local edge of $\sigma$. We pass from functions on the edges of $\T$ to functions on $\mathcal I$ and back by means of the operators
\[
 (Pf)(\sigma,a)=f(e)\quad(a\mapsto e),\qquad
 (Ag)(e)=\frac1{d_e}\sum_{a\mapsto e}g(\sigma,a).
\]
Dividing the angle sum at $e$ by $2\pi t=d_e\ell_e t$ and using \eqref{vol:angle}, we obtain $1=W\,A(H(zP(YW^2)))$, where $z=t^2$, or equivalently
\begin{equation}\label{vol:formal}
 W=1+W\,A\left(1-H\big(zP(YW^2)\big)\right).
\end{equation}
Here all products are taken componentwise, and $H$ acts on one tetrahedron at a time. Since $1-H$ has no constant term, we have $w_0=1$, and for $k\ge1$ the coefficient $w_k=(w_{e,k})_e$ is determined by $w_0,\ldots,w_{k-1}$. Observe that $Y$ enters \eqref{vol:formal} only in the combination $zY$, and that each application of the recursion takes us at most one step away from $e$. The assertions concerning the degree and the dependence on the triangulation thus follow by induction.

The point of giving $e$ mass $d_e$ is that, if we give $\mathcal I$ counting measure, $P$ is an isometry in every $L^p$, $1\le p\le\infty$, and $A$ is a contraction by Jensen's inequality. To deal with the six arguments of $H_a$, fix a cyclic ordering of the local edges of each tetrahedron and read off the arguments in this order, starting with $a$. For each of the six arguments we are thus simply following $P$ by a permutation of $\mathcal I$. (This is so even if several local edges represent the same edge of $\T$.)

We now majorize \eqref{vol:formal} by a scalar power series. With the ordering just described, write
\[
 1-H_a(u)=\sum_{\nu\ne0}h_{a,\nu}u^\nu,\qquad
 h_j=\sum_{|\nu|=j}\max_a|h_{a,\nu}|,\qquad h(z)=\sum_{j\ge1}h_jz^j,
\]
where the maximum is taken over all local edges and labelings. As there are only finitely many such labelings, $h$ has positive radius of convergence by the analyticity of the $H_a$. Define $B_k$ by
\[
 B(z)=1+B(z)h(zB(z)^2)=\sum_{k\ge0}B_k z^k .
\]
By the implicit function theorem $B$ is analytic near zero (the derivative of $B-1-Bh(zB^2)$ with respect to $B$ is $1$ at $(z,B)=(0,1)$). Also the $B_k$ are nonnegative by induction. Thus $0\le B_k\le C^k$ for some absolute constant $C$.

We claim that for $1\le k\le p\le\infty$ we have
\[
 \|w_k\|_{p/k}\le B_k\|Y\|_p^k .
\]
To see why this suffices, observe that the case $p=\infty$ gives the first bound in the proposition, whereas on setting $p=k+1$ we have by H\"older's inequality
\[
 \sum_e d_eY_e|w_{e,k}|\le\|Y\|_{k+1}\|w_k\|_{(k+1)/k}
 \le B_k\sum_e d_eY_e^{k+1},
\]
which gives the second. (Both bounds are trivial for $k=0$.)

We prove the claim by induction on $k$, with the convention that $p/0=\infty$, so that $\|w_0\|_\infty=B_0=1$. Consider the contribution of a monomial $h_{a,\nu}u^\nu$ of degree $j=|\nu|$ to the coefficient of $z^k$ in \eqref{vol:formal}. We have $j$ factors of $Y$ and $2j+1$ factors $w_{i_1},\ldots,w_{i_{2j+1}}$, where $i_1+\cdots+i_{2j+1}=k-j$. One of the latter factors, say $w_i$ with $i=i_1$, lies outside the average. Writing $U$ for the product of the remaining factors on $\mathcal I$, and $h_{\cdot,\nu}(\sigma,a)=h_{a,\nu}$, we have by H\"older's inequality and the contraction property of $A$
\[
 \|w_i A(h_{\cdot,\nu}U)\|_{p/k}
 \le\|w_i\|_{p/i}\|h_{\cdot,\nu}U\|_{p/(k-i)}
 \le\max_a|h_{a,\nu}|\,\|w_i\|_{p/i}\|U\|_{p/(k-i)}.
\]
Applying H\"older's inequality once more to $U$, we can estimate each $Y$ in $L^p$ and each $w_{i_b}$ in $L^{p/i_b}$, since
\[
 \frac jp+\sum_{b=2}^{2j+1}\frac{i_b}p=\frac{k-i}p.
\]
As neither $P$ nor the permutations of $\mathcal I$ affect these norms, we obtain from the induction hypothesis, on summing over all the monomials,
\[
 \|w_k\|_{p/k}\le \|Y\|_p^k\sum_{j=1}^k h_j
 \sum_{i_1+\cdots+i_{2j+1}=k-j}B_{i_1}\cdots B_{i_{2j+1}}=B_k\|Y\|_p^k,
\]
where the last equality follows on comparing coefficients of $z^k$ in the defining equation for $B$. This proves the claim.

Since $\|Y\|_\infty=4\pi^2/m^2$, we may take $m_0$ so large that $C\|Y\|_\infty<1/4$. The series for $W_e$ then converges absolutely for $|z|\le1$, with $|W_e(z)-1|<1/2$. Increasing $m_0$ if necessary, we may assume that the series in \eqref{vol:angle} converge absolutely for $\|y\|_\infty\le4\|Y\|_\infty$ and that $\Delta>0$ there for real $y$. Thus \eqref{vol:formal} holds for $|z|\le1$, and for $0<t\le1$ the lengths $l_e(t)$ are positive, the tetrahedra are ordinary and the angles about each edge sum to $2\pi t$. In particular $l(1)=L$ by Proposition~\ref{prop:obstruction}.

To obtain the volume expansion, set $V(t)=\frac12\sum_\sigma\cov(P_\sigma l(t))-\pi t\sum_e l_e(t)$. On differentiation the terms containing $l'_e(t)$ cancel, giving
\[
 V(0)=Nv_8,\quad V(1)=\operatorname{Vol}(M),\qquad
 V'(t)=-\pi\sum_e l_e(t)=-\frac t2\sum_e d_e Y_e W_e(t^2).
\]
Termwise integration proves \eqref{vol:series}. The tail starting at $k=j+1$ is bounded by $\frac14 C^{j+1}\sum_e d_eY_e^{j+2}/(1-C\|Y\|_\infty)$, as asserted.

For example, comparing coefficients of $z$ in \eqref{vol:formal} gives
\[
 w_{e,1}=\frac{Y_e}{24}+\frac1{8d_e}\sum_{a\mapsto e}
 \left(\sum_{b\sim a}Y_b-Y_{\bar a}\right),\qquad
 -\frac18\sum_e d_eY_e w_{e,1}=\sum_\sigma Q_\sigma(P_\sigma\ell).
\]
The second equality follows by counting each unordered pair twice, once for each choice of its first edge.
\end{proof}

\subsection{A criterion for minimality}

Let $c(M)$ be the minimum number of tetrahedra among all ideal triangulations of $M$. As we shall see shortly, $c(M)=N$ whenever $\operatorname{Vol}(M)>(N-1)v_8$. A simple comparison with regular tetrahedra gives the following two bounds for the volume, valid even for $m=7$. In Section~\ref{sec:qua} we shall refine the lower bound by taking into account the individual valences.

\begin{proposition}\label{vol:min}
Suppose that $m\ge7$, and let $T=2\pi/m$ and $\bar t=2\pi |E(\T)|/(6N)$ be the maximum and mean, respectively, of the prescribed angles $\ell_e$, each $\ell_e$ being counted $d_e$ times. Then
\[
 NR(T)\le\operatorname{Vol}(M)\le NR(\bar t).
\]
In either bound we have equality if and only if all the $d_e$ are equal.

If $N(v_8-R(T))<v_8$, then $c(M)=N$. Also, along any sequence for which $m\to\infty$ and $\limsup\sum_e d_e^{-1}<v_8/\pi^2$, we have $c(M)=N$ for all sufficiently large indices.
\end{proposition}

\begin{proof}
Recall that
\[
 \operatorname{Vol}(M)=\min_{l>0}\frac12\cE(l)
 =\sum_\sigma f_{P_\sigma\ell}(P_\sigma L).
\]
To obtain the lower bound we simply increase all the prescribed angles to $T$. Indeed, writing $\beta=P_\sigma\ell$ and $x=P_\sigma L$, we have
\[
 f_\beta(x)\ge f_{T\mathbf1}(x)
 \ge f_{T\mathbf1}(r(T)\mathbf1)=R(T).
\]
The first inequality follows from $\beta_a\le T$ and $x_a>0$, and is strict if any one of the $\beta_a$ is less than $T$. The second follows since $r(T)\mathbf1$ is a critical point of the convex function $f_{T\mathbf1}$. Summing in $\sigma$ we obtain the lower bound, with strict inequality unless $d_e=m$ for every $e$.

For the upper bound we take all the lengths $l_e$ to be $r(\bar t)$. We then have
\[
 \operatorname{Vol}(M)\le\frac12\cE(l)
 =NR(\bar t)+\frac12 r(\bar t)\big(6N\bar t-2\pi|E(\T)|\big)=NR(\bar t).
\]
If we have equality, then $l$ must be a critical point of $\cE$, or in other words $d_e\bar t=2\pi$ for every $e$. Thus either equality forces all the valences to be equal. Conversely, if the valences are all equal then $T=\bar t$ and the two bounds coincide.

One can also see the upper bound geometrically. Indeed, let $t_\sigma$ denote the mean of the six dihedral angles of $\sigma$ in the geometric realization. The regular tetrahedron of angle $t_\sigma$ has the same sum of dihedral angles as $\sigma$, and hence by the maximum volume theorem of Frigerio and Moraschini \cite{FMv} the volume of $\sigma$ is at most $R(t_\sigma)$. Summing in $\sigma$ and using the strict concavity of $R$ (recall that $R''(t)=-3r'(t)<0$), we obtain
\[
 \operatorname{Vol}(M)\le\sum_\sigma R(t_\sigma)\le NR(\bar t),
\]
since $6\sum_\sigma t_\sigma=2\pi|E(\T)|=6N\bar t$.

Finally, observe that $\operatorname{Vol}(M)\le v_8 c(M)$. In the orientable case this follows from the inequalities $\operatorname{Vol}(M)/v_8\le\|M\|_{\mathcal I}\le c(M)$ of Frigerio and Moraschini \cite{FM}, where $\|M\|_{\mathcal I}$ denotes the ideal simplicial volume. In the nonorientable case we lift a triangulation with $c(M)$ tetrahedra to the orientation double cover, thus doubling both the volume and the number of tetrahedra.

Since $c(M)\le N$, it thus suffices to show that $Nv_8-\operatorname{Vol}(M)<v_8$. Under the first hypothesis this follows at once from the lower bound just proved. Under the second it follows for all sufficiently large indices from Theorem~\ref{thm:volume}, which gives
\[
 Nv_8-\operatorname{Vol}(M)=\big(\pi^2+O(m^{-2})\big)\sum_e d_e^{-1}.
\]
\end{proof}

\section{A lower bound for the volume}\label{sec:qua}

In proving the lower bound in Proposition~\ref{vol:min} we replaced each $\ell_e$ by $T$, thus losing all information about the valences other than their minimum. Let us now see what we gain by retaining the individual $\ell_e$.

For $m$ sufficiently large, \eqref{vol:variance} gives rather more than the estimate below: one can replace $1/300$ by any fixed constant less than $1/64$. The point here is that the same quadratic form $D$, measuring the variation of the valences within each tetrahedron, gives a lower bound throughout the range of Theorem~\ref{thm:main}.

\begin{theorem}\label{qua:main}
Suppose that $m\ge7$. Then
\[
 \operatorname{Vol}(M)-\frac16\sum_e d_e R(\ell_e)
 \ge \frac1{300}\sum_\sigma D(Y_\sigma).
\]
Furthermore, we have equality if and only if all the $d_e$ are equal.
\end{theorem}

\begin{proof}
We first reduce matters to a single tetrahedron. Let $0<\beta_i\le 2\pi/7$ for $i=1,\ldots,6$. As the sum of any three of the $\beta_i$ is at most $6\pi/7<\pi$, these six angles determine a compact hyperideal tetrahedron \cite{BB,FP,LY}, of volume $V(\beta)$ say. The edge lengths of this tetrahedron give a critical point of $f_\beta$, and so by convexity $\min_{x>0}f_\beta(x)=V(\beta)$.

Now if we allow the different occurrences of an edge to have different lengths, we can only decrease the minimum. Thus
\[
 \operatorname{Vol}(M)=\min_{l>0}\sum_\sigma f_{P_\sigma\ell}(P_\sigma l)
 \ge\sum_\sigma\min_{x>0}f_{P_\sigma\ell}(x)
 =\sum_\sigma V(P_\sigma\ell).
\]
As each $\ell_e$ occurs $d_e$ times, it thus suffices to show that
\begin{equation}\label{qua:local}
 V(\beta)-\frac16\sum_i R(\beta_i)\ge\frac1{300}D(\beta^2)
\end{equation}
with strict inequality unless the six angles are all equal.

We would like to express the left hand side of \eqref{qua:local} as an integral of mixed second derivatives of $V$. The difficulty is that these derivatives have one sign for adjacent edges and the other for opposite edges. We shall arrange the integration so that we need only estimate a mixed derivative when the two angles in question are the largest and smallest of the six.

It is convenient to make the change of variables
\[
 c_i=\cos\beta_i,\qquad z_i=2\sqrt{c_i},\qquad F(z)=-2V(\beta)
\]
(the reason for this choice of $z_i$ is that it cancels the sine factors which arise on differentiating the edge lengths). Write $\lambda=\min_i z_i$ and $\mu=\max_i z_i$. For $\lambda\le s\le t\le\mu$, let $z^{s,t}$ be obtained from $z$ by truncating each coordinate to the interval $[s,t]$, thus
\[
 z_i^{s,t}=\min(t,\max(s,z_i)).
\]
Note that $z^{\lambda,\mu}=z$ and $z^{t,t}=t\mathbf1$, and that all the angles so obtained still lie in $(0,2\pi/7]$.

Observe that $F(z_i\mathbf1)=-2R(\beta_i)$ and that by symmetry $F_i(t\mathbf1)=\tfrac16\frac{d}{dt}F(t\mathbf1)$ for each $i$. Thus twice the left hand side of \eqref{qua:local} can be written as
\begin{equation}\label{qua:int}
\begin{aligned}
 \frac16\sum_i F(z_i\mathbf1)-F(z)
 &=\int_\lambda^\mu\sum_{z_i>t}
      \big(F_i(t\mathbf1)-F_i(z^{\lambda,t})\big)\,dt\\
 &=\int_\lambda^\mu\int_\lambda^t
        \sum_{z_i>t,\,z_j<s}F_{ij}(z^{s,t})\,ds\,dt.
\end{aligned}
\end{equation}
Indeed, as $t$ increases from $\lambda$ to $\mu$, the only coordinates of $z^{\lambda,t}$ which vary are those for which $z_i>t$, and these increase at unit speed. This gives the first identity. For the second, keep $t$ fixed and let $s$ increase from $\lambda$ to $t$; this time it is the coordinates with $z_j<s$ which increase at unit speed. (In either case one can split the integral at the finitely many $z_i$.)

The advantage of \eqref{qua:int} is that whenever $F_{ij}(z^{s,t})$ occurs in the integrand we have $z_i^{s,t}=t=\max_k z_k^{s,t}$ and $z_j^{s,t}=s=\min_k z_k^{s,t}$. We claim that whenever the $i$th and $j$th coordinates are extremal in this sense (in either order, since $F_{ij}=F_{ji}$), we have
\begin{equation}\label{qua:mixed}
 F_{ij}\ge\frac{21}{100}\quad(i\sim j),\qquad
 F_{ij}\ge-\frac{44}{125}\quad(j=\bar i).
\end{equation}

For the Jacobian of the dihedral angles with respect to the edge lengths, see Guo \cite{Guo}. We shall only need a few entries of the inverse Jacobian, which we compute directly. Write $(x,y,u,v,p,q)$ for the cosines of the dihedral angles at the edges $01,02,03,12,13,23$, respectively, and let $G$ be the length Gram matrix. Set $h_i=\sqrt{(G^{-1})_{ii}}$ and $H=\operatorname{diag}(h_i)$. The inverse of the Schur complement in Section~\ref{sec:pre} is the $23$ principal block of $G^{-1}$. Thus $(G^{-1})_{23}/(h_2h_3)=-\cos\beta_{01}$. Relabeling gives
\[
 W=H^{-1}G^{-1}H^{-1}
 =\begin{pmatrix}
 1&-q&-p&-v\\-q&1&-u&-y\\-p&-u&1&-x\\-v&-y&-x&1
 \end{pmatrix},\quad Z=W^{-1}=HGH,\quad K=(-\det W)^{-1/2}.
\]
For the edge length $L_{ij}$, the complementary minor identity gives
\[
 h_i^2h_j^2\sinh^2 L_{ij}=Z_{ij}^2-Z_{ii}Z_{jj}=K^2\sin^2\beta_{ij}.
\]
To differentiate $\cosh L_{01}=-Z_{01}/(h_0h_1)$, we use the identities $dZ=-Z(dW)Z$ and $2h_i\,dh_i=dZ_{ii}$. For example, $\partial_{\beta_{02}}Z_{ij}=-\sin\beta_{02}(Z_{i1}Z_{3j}+Z_{i3}Z_{1j})$. This yields
\[
 \frac{\partial_{\beta_{02}} L_{01}}{\sin\beta_{02}}=
 -\frac{Z_{03}}{Z_{00}}h_0h_1\sinh L_{01},\qquad
 \frac{\partial_{\beta_{23}} L_{01}}{\sin\beta_{23}}=-h_0h_1\sinh L_{01}.
\]
By the Schl\"afli formula \cite{Luo,LY} and $d\beta_i/dz_i=-\sqrt{c_i}/\sin\beta_i$ we obtain
\[
 F_{01,02}=K\sqrt{xy}\,P,\quad P=-Z_{03}/Z_{00},\qquad
 F_{01,23}=-K\sqrt{xq}.
\]

We set $a=\min c_i$, $b=\max c_i$. Then $28/45<a\le b<1$, since $\cos(2\pi/7)$ is the positive root of $8X^3+4X^2-4X-1$ by the sum of the seventh roots of unity. The polynomial's value at $28/45$ is $-1189/91125$. For adjacent edges we take $x=a,y=b$ and expand by cofactors to obtain
\[
 P=\frac{(y+xu)q+(x+yu)p+(1-u^2)v}{x^2+y^2+u^2+2xyu-1}\ge\frac{p+q}{x+y}.
\]
Notice that $(x+y)(x+yu)$ exceeds the positive denominator by $(1-u)(1+u-y^2+xy)$, and we may interchange $x,y$. To estimate the determinant, note that for complementary edges $ij,kl$,
\[
 \partial_{c_{ij}}\log(-\det W)=-2Z_{kl}>0.
\]
All differentiations above are at positive angles. We now let $y,u,v$ increase to $1$ in the determinant alone. Expansion along the first row gives
\[
 K^{-2}=-\det W\le(1+a)(1+q)J,\qquad J=1+a+2p+(1-a)q.
\]
Since $\sqrt{ab}/(a+b)\ge\sqrt a/(1+a)$,
\[
 F_{01,02}\ge
 \frac{\sqrt a(p+q)}{(1+a)\sqrt{(1+a)(1+q)J}}
 \ge g(a)=\frac{2a^{3/2}}{(1+a)^2\sqrt{1+4a-a^2}}.
\]
For the last inequality, note that
\[
 J-(p+q)=1+a+p-aq>0,\qquad J-(1-a)(1+q)=2(a+p)>0.
\]
The middle expression is increasing in $p,q$ and hence is at least its value at $p=q=a$. This follows from the fact that the logarithmic derivatives of its square are
\[
 \frac{2}{p+q}-\frac{2}{J}>0,\qquad
 \frac{2}{p+q}-\frac{1}{1+q}-\frac{1-a}{J}
 \ge\frac{1}{1+q}-\frac{1-a}{J}>0 .
\]
As $g'$ has the sign of $3-2a+9a(1-a)+3a^3>0$, we have $g(a)>g(28/45)>21/100$ by squaring.

For opposite edges take $x=a,q=b$. Decreasing all cosines except $q$ to $a$ gives $-\det W\ge(1+a)(1+b)(4a^2-(1-a)(1-b))$ by taking sums and differences within $01$ and $23$. Hence
\[
 |F_{01,23}|^2\le
 \frac{ab}{(1+a)(1+b)(4a^2-(1-a)(1-b))}
 \le\frac1{8a(1+a)}
 <\frac{2025}{16352}<\left(\frac{44}{125}\right)^2.
\]
The second inequality, after clearing denominators, reduces to $(1-b)(4a^2-(1-a)(1+b))\ge0$, since $4a^2>2(1-a)$. This proves \eqref{qua:mixed}.

Let $U_{\rm a}(w),U_{\rm o}(w)$ be the sums of $(w_i-w_j)^2$ over unordered adjacent and opposite pairs, respectively. Summing between the three opposite pairs gives
\[
 U_{\rm a}(w)=2U_{\rm o}(w)+\sum_{i<j}(s_i-s_j)^2=D(w)+U_{\rm o}(w).
\]
For $z_i>z_j$ the triangle $z_j<s<t<z_i$ in \eqref{qua:int} has area $(z_i-z_j)^2/2$. As $2U_{\rm o}\le U_{\rm a}$, we have
\[
 V(\beta)-\frac16\sum_i R(\beta_i)
 \ge\frac14\left(\frac{21}{100}U_{\rm a}(z)-\frac{44}{125}U_{\rm o}(z)\right)
 \ge\frac{4U_{\rm a}(z)-3U_{\rm o}(z)}{300}.
\]
The difference between the last two expressions is
\[
 \frac{47}{1200}\big(U_{\rm a}(z)-2U_{\rm o}(z)\big)+\frac1{3000}U_{\rm o}(z)\ge0.
\]
For $c=\cos\beta$ in our range one has
\[
 \sqrt c\le\frac{1+c}{2}<\frac{\sin\beta}{\beta}
 <\frac{2+c}{3}<2\sqrt{c/3}.
\]
Since $\tan(\beta/2)>\beta/2$, we have the second inequality and the derivative $2(1-c)-\beta\sin\beta$ of $\beta(2+c)-3\sin\beta$ is positive. The last inequality follows from $c^2-8c+4<0$, which holds for $28/45<c<1$. Thus $1/2<|dz_i/d(\beta_i^2)|<1/\sqrt3$. In particular
\[
 D(\beta^2)=U_{\rm a}(\beta^2)-U_{\rm o}(\beta^2)
 \le 4U_{\rm a}(z)-3U_{\rm o}(z)
\]
with strict inequality for nonconstant angles, since the adjacency graph of the six edges is connected and some adjacent pair then has unequal entries. This gives \eqref{qua:local}.

If we have equality in Theorem~\ref{qua:main}, we must have equality in \eqref{qua:local} for every tetrahedron $\sigma$, and so all six edges of $\sigma$ have the same valence. But this valence cannot change as we pass from one tetrahedron to the next across a face, and hence is constant throughout $\T$. Conversely, if every edge has valence $d$, we have equality by taking all the tetrahedra to be regular with dihedral angle $2\pi/d$.
\end{proof}

As an immediate consequence we obtain the following refinement of the minimality criterion in Proposition~\ref{vol:min}.

\begin{proposition}\label{qua:min}
Suppose that $m\ge7$ and that
\[
 \frac16\sum_e d_e\big(v_8-R(\ell_e)\big)-\frac1{300}\sum_\sigma D(Y_\sigma)<v_8.
\]
Then $\T$ is minimal, i.e., $c(M)=N$.
\end{proposition}
\begin{proof}
Since $\sum_e d_e=6N$, Theorem~\ref{qua:main} tells us that the expression on the left is an upper bound for $Nv_8-\operatorname{Vol}(M)$. Thus
\[
 (N-1)v_8<\operatorname{Vol}(M)\le c(M)v_8,
\]
where the second inequality was established in the proof of Proposition~\ref{vol:min}. The claim follows since $c(M)$ is an integer not exceeding $N$.
\end{proof}

How much did we lose in the proof of Theorem~\ref{qua:main} by minimizing separately on each tetrahedron? In doing so we allowed the $d_e$ occurrences of an edge $e$ to have possibly different lengths. To estimate the loss it suffices to see how far these lengths deviate from their mean.

\begin{proposition}\label{prop:disagreement}
Suppose that $m\ge7$. For each tetrahedron $\sigma$ let $\beta_\sigma=P_\sigma\ell$, and denote by $x^-_\sigma=x^-(\beta_\sigma)$ the vector of edge lengths corresponding to the dihedral angles $\beta_\sigma$. Set
\[
 \bar x_e=\frac{1}{d_e}\sum_{(\sigma,a)\mapsto e}x^-_{\sigma,a},\qquad
 S=\sum_\sigma\|x^-_\sigma-P_\sigma\bar x\|_2^2,\qquad
 B=\operatorname{Vol}(M)-\sum_\sigma V(\beta_\sigma).
\]
Then $cS\le B\le CS$ for some absolute constants $0<c<C$. More precisely, as $m\to\infty$ we have
\[
 B=\big(\tfrac14+O(m^{-2})\big)S
\]
uniformly in $\T$.
\end{proposition}
\begin{proof}
We first write $B$ and $S$ as minima over the same set of lengths. Indeed, since $f_{\beta_\sigma}(x^-_\sigma)=V(\beta_\sigma)$ and $\sum_\sigma f_{\beta_\sigma}(P_\sigma l)=\cE(l)/2$, we have
\[
 B=\min_{l\ge0}\sum_\sigma\big(f_{\beta_\sigma}(P_\sigma l)-f_{\beta_\sigma}(x^-_\sigma)\big),
\]
the minimum being attained at $l=L$. On the other hand, completing the square separately for each edge $e$, we obtain
\[
 \sum_\sigma\|P_\sigma l-x^-_\sigma\|_2^2=S+\sum_e d_e(l_e-\bar x_e)^2.
\]
Thus the minimum of the left hand side is $S$, and is attained at $l=\bar x$.

We are thus led to compare $f_\beta(y)-f_\beta(x)$ with $\|y-x\|_2^2$, where $x=x^-(\beta)$. For fixed positive angles and $y$ close to $x$ this follows at once from the positive definiteness of the Hessian $\tfrac12 D\alpha(x)$. The point is to make the comparison uniform as one or more of the angles tend to zero.

To this end, let $Q=[0,2\pi/7]^6$ and $b=\cos(2\pi/7)$. Recalling that $-\det W$ is increasing in each of the six cosines, we see by continuity that throughout $Q$ we have
\[
 -\det W\ge(1+b)^3(3b-1)>0.
\]
Also, on expanding any principal minor of order three we see that it is at most $(1+b)^2(1-2b)<0$. In particular $h_i^2=Z_{ii}>0$, and so the formulae
\[
 x^-_{ij}=\operatorname{arsinh}\frac{K\sin\beta_{ij}}{h_ih_j},\qquad G=H^{-1}ZH^{-1}
\]
define analytic functions in a neighborhood of $Q$, with $\Delta=-\det G=K^2/(\prod_i h_i^2)>0$.

Now on $x^-(Q)$ the six ratios $\varphi_{ij}$ in \eqref{clip} are just $\cos\beta_{ij}\ge b$, again by continuity. Thus by taking the principal arcsine of the signed right hand side of \eqref{sine}, and similarly for the other five edges, we obtain an analytic map in a neighborhood of $x^-(Q)$ which agrees with $\alpha$ for nonnegative lengths. In particular the identity
\[
 D\alpha(x^-(\beta))\,Dx^-(\beta)=I,
\]
initially valid in the interior of $Q$, continues to hold on the boundary. This shows that $D\alpha(x^-(\beta))$ is nonsingular even on the boundary, and hence positive definite, being a limit of symmetric positive definite matrices.

By Theorem~\ref{thm:quant} and compactness we may fix an absolute constant $A$ such that $[0,A]^6$ contains both $x^-(Q)$ and all the $P_\sigma L$ (and hence also all the $P_\sigma\bar x$). For $x=x^-(\beta)$, $\beta\in Q$, and $y\in[0,A]^6$, write $h=y-x$. If $\|h\|_2$ is sufficiently small, Taylor's formula and the identity $\nabla f_\beta(x)=0$ give
\[
 f_\beta(y)-f_\beta(x)=\tfrac12\int_0^1(1-t)h^{\mathsf T}D\alpha(x+th)h\,dt.
\]
By compactness the eigenvalues of $D\alpha(x+th)$ are bounded above and below by positive absolute constants. This gives the desired bounds
\[
 c\|y-x\|_2^2\le f_\beta(y)-f_\beta(x)\le C\|y-x\|_2^2
\]
for $y$ close to $x$. By convexity along the segment from $x$ to $y$ we now have $f_\beta(y)>f_\beta(x)$ for every $y\ne x$. Thus for $y$ bounded away from $x$ the same bounds follow by compactness, with possibly different constants. If $x,y=O(m^{-1})$, then $D\alpha(x+th)=I+O(m^{-2})$ by \eqref{vol:angle}, and the integral gives the more precise estimate
\[
 f_\beta(y)-f_\beta(x)=\big(\tfrac14+O(m^{-2})\big)\|y-x\|_2^2.
\]

We now take $x=x^-_\sigma$, $y=P_\sigma l$ and sum over $\sigma$. Taking $l=L$ in the lower bound gives $B\ge cS$, since the sum of squares is at least $S$; taking $l=\bar x$ in the upper bound gives $B\le CS$, since this sum is now exactly $S$. In both cases $x,y=O(m^{-1})$ by Theorem~\ref{thm:quant} and the formula for $x^-_{ij}$, as $\beta_{\sigma,a}\le 2\pi/m$. The asymptotic formula follows in the same way.
\end{proof}

\section{Volumes of triangulations with two edges}\label{sec:pairs}
For Theorem~\ref{thm:pairs} we would like to vary the volume without changing the multiset of the six valences in any one tetrahedron. Suppose, for instance, that these valences are $d,d,e,e,e,e$, with $d<e$. We still have a choice as to whether the two edges of valence $d$ are adjacent or opposite. The following proposition shows how to exploit this freedom. We then construct the manifolds, leaving the classification up to homeomorphism to Section~\ref{sec:canonical}.

\begin{proposition}\label{ex:main}
Let $\T$ be an ideal triangulation with just two edges, of valences $7\le d<e$. For each $i$ let $N_i$ denote the number of tetrahedra in which the edge of valence $d$ occurs exactly $i$ times, and suppose that $N_i=0$ for $i>2$. Of the $N_2$ tetrahedra, let $q$ be the number in which the two occurrences are opposite. Then for fixed $N_0,N_1,N_2$ the volume $\operatorname{Vol}(M)$ is a strictly increasing function of $q$.
\end{proposition}

\begin{proof}
Let $s,v$ be the lengths of the edges of valence $d,e$, respectively, in the realization given by Theorem~\ref{thm:main}. We first observe that $s>v$. Indeed, if we give both edges the length $w=r(4\pi/(d+e))$, then all the dihedral angles are $4\pi/(d+e)$, and so by \eqref{energy}
\[
 \nabla\cE(w,w)=\frac{2\pi(e-d)}{d+e}(-1,1).
\]
In particular $(w,w)$ does not minimize $\cE$, whereas $(s,v)$ does. By convexity we thus have
\[
 0>\cE(s,v)-\cE(w,w)\ge\frac{2\pi(e-d)}{d+e}(v-s),
\]
which proves the observation.

Now fix any $s>v>0$. We claim that of the two ways of assigning the lengths $s,s,v,v,v,v$ to a tetrahedron, the one in which the two longer edges are opposite gives the larger covolume. To see this, let us vary the length $t$ of one of these two edges from $v$ to $s$, keeping the other five lengths fixed. At $t=v$ the two covolumes agree by symmetry. Their derivatives with respect to $t$ are just the extended dihedral angles $\alpha_o,\alpha_a$ at the varying edge in the opposite and adjacent cases respectively. It thus suffices to show that $\alpha_o>\alpha_a$ for $v\le t\le s$.

Let $\varphi_o,\varphi_a$ denote the corresponding ratios in \eqref{clip} before truncation. Setting $a=\cosh t$, $b=\cosh s$, $u=\cosh v$ and writing $H=a-1+2u^2$, $J=a^2+b^2+u^2+2abu-1$, we obtain
\[
 \varphi_o=\frac{2u^2-(a-1)b}{H},\qquad
 \varphi_a=u\sqrt{\frac{a+1}{H}}\,\frac{b+u+1-a}{\sqrt J}.
\]
To compare these expressions, hold $a,u$ fixed and regard $b$ as a variable. The two expressions agree at $b=u$. But $\varphi_o$ is strictly decreasing in $b$, whereas $\varphi_a$ is strictly increasing, since for $b\ge u$ we have
\[
 \frac{\partial}{\partial b}\frac{b+u+1-a}{\sqrt J}
 =\frac{(a-1)(1+u)(a+b+1-u)}{J^{3/2}}>0.
\]
As $b>u$, we conclude that $\varphi_o<\varphi_a$. Notice that we do not need both ratios to lie in $[-1,1]$. Indeed, $\varphi_o<1$ and $\varphi_a>0$ (as $b\ge a$), so that the inequality remains strict after truncation. Thus $\alpha_o>\alpha_a$, and the claim follows on integrating from $v$ to $s$.

Finally, once $N_0,N_1,N_2$ are fixed, the energy depends only on $q$, by symmetry. Denote it by $\cE_q$. We have just shown that $\cE_{q'}(s,v)>\cE_q(s,v)$ whenever $q'>q$ and $s>v>0$. Taking $(s,v)$ to be the minimizer of $\cE_{q'}$ (so that $s>v$ by our first observation), we obtain
\[
 \min\cE_{q'}=\cE_{q'}(s,v)>\cE_q(s,v)\ge\min\cE_q.
\]
Since each minimum is twice the corresponding volume, the proposition follows.
\end{proof}

\begin{proof}[Proof of the volume and minimality assertions in Theorem~\ref{thm:pairs}]
We use two gluings $A,B$ of three equally oriented tetrahedra $X,Y,Z$ with vertices $0,1,2,3$. We write $X_{abc}$ for the face with the indicated order of vertices and match vertices in the order written. After four gluings each of $A,B$ has two faces on the left and two on the right.
\[
\setlength{\arraycolsep}{3pt}
\begin{array}{c|cccc|cc|cc}
 &\multicolumn{4}{c|}{\text{internal pairings}}&\multicolumn{2}{c|}{L}&\multicolumn{2}{c}{R}\\ \hline
 A&X_{013}\to Z_{132}&X_{012}\to Z_{032}&Y_{013}\to Z_{103}&Y_{012}\to Z_{021}&Y_{132}&Y_{203}&X_{123}&X_{023}\\
 B&X_{013}\to Y_{132}&X_{012}\to Z_{123}&Y_{023}\to Z_{032}&Y_{013}\to Y_{120}&X_{230}&Z_{210}&X_{123}&Z_{031}
\end{array}
\]
Arrange $n-j$ copies of $A$ and $j$ copies of $B$ in a circle in the order prescribed by $w$. Glue the two right faces of each copy to the corresponding left faces of the next. All pairings extend to odd permutations of the vertex labels, including both transitions between $A$ and $B$. The gluings are connected and consistently oriented, and no edge circuit reverses its ends. To check the last assertion, append to the ordered ends the vertices opposite the incoming and outgoing faces, in that order. Each step applies an odd permutation and interchanges the last two places, preserving parity.

On either side label the edges $ab,ac,bc$ of the first face by $1,2,3$ and those of the second by $6,4,5$. Thus $R_i$ is joined to $L_i$ of the next copy. Following the local edges through the internal pairings gives the following paths. Each column accounts for all $18$ local edges.
\[
\setlength{\arraycolsep}{3pt}
\begin{array}{c@{\quad}l|c@{\quad}l}
 \multicolumn{2}{c|}{A}&\multicolumn{2}{c}{B}\\ \hline
 L_1L_5& Y_{13},Z_{03},X_{01},Z_{13},Y_{03} &L_1R_3& X_{23}\\
 L_2R_4& Y_{12},Z_{12},X_{03} & L_2R_5& X_{02},Z_{13}\\
 L_3L_4& Y_{23}& L_3L_4& X_{03},Y_{12},Y_{01},Y_{03},Z_{02}\\
 R_1R_2& X_{12},Z_{23},X_{13}& L_5R_4& Z_{01}\\
 R_3R_5& X_{23}& R_1R_2& X_{12},Z_{23},Y_{23},X_{13}\\ \hline
 L_6R_6& Y_{02},Z_{01},Y_{01},Z_{02},X_{02}& L_6R_6& Z_{12},X_{01},Y_{13},Y_{02},Z_{03}
\end{array}
\]

The paths in the last row join to form one edge of valence $5n$. The other five rows give one edge of valence $13n$. To see this, join an $A$ to an $A$ or a $B$ and write $i$ for the common position $R_i=L_i$ at the join. In $AA$ the path from the outer $L_2$ to $R_4$ passes through $4,3,5,1,2$. In $AB$ it passes through $4,3,5$, and the path from $R_3$ to $R_5$ passes through $1,2$. Thus both joins give the same pairing of the outer positions as $A$, with no internal circuit. If there is an $A$, reduce to a single $A$ and close it up, obtaining the cycle $1,5,3,4,2,1$. Closing a single $B$ gives $1,3,4,5,2,1$. Now suppose that $w=B^n$. In following this last cycle we move forward one copy at positions $3,1$ and back one copy at positions $4,5,2$. Thus if we start at position $1$ in any given copy, our next visit to position $1$ will be in the preceding copy. Iterating, we see that there is again just one circuit.

Observe that the three sides of the face $X_{123}$ all represent the edge of valence $13n$. The two ends of this edge must therefore represent the same ideal vertex, since otherwise we could color the vertices of a triangle with two colors in such a way that no two adjacent vertices had the same color. But every vertex of every tetrahedron lies on some local edge of valence $13n$, and so there is just one ideal vertex. Its link has $4$ vertices (one for each end of each of the two edges), $18n$ edges and $12n$ triangles, and hence has genus $3n-1$. Truncating at this vertex, we obtain the manifold $M_w$. As $n\ge2$, both valences are at least seven and Theorem~\ref{thm:main} applies.

Now in either column of the table the last row contains one edge of $X$ and two edges apiece of $Y$ and $Z$. In $A$ the pairs $(Y_{02},Y_{01})$ and $(Z_{01},Z_{02})$ are adjacent, whereas in $B$ the pairs $(Y_{13},Y_{02})$ and $(Z_{12},Z_{03})$ are opposite. Thus in the notation of Proposition~\ref{ex:main} we have $N_1=n$, $N_2=2n$ and $q=2j$. In particular, permuting the letters of $w$ does not change the energy $\cE_{2j}$, and hence does not change its unique minimizer. It follows that even the multiset of isometry classes of the tetrahedra is unchanged. The volume $V_j$ is strictly increasing in $j$ by Proposition~\ref{ex:main}.

There is a simple reason why the successive differences of the $V_j$ should be nonincreasing. Indeed, for fixed $s,v$ the energy $\cE_{2j}(s,v)$ is affine in $j$, and so its minimum $2V_j$ over all $s,v$ is concave in $j$.

To see that the concavity is strict, let $C(s,v)$ denote the change in covolume when the two edges of length $s$ are moved from adjacent to opposite positions, the other four edges having length $v$. Thus $\cE_{2j+2}-\cE_{2j}=2C$. Recall from the proof of Proposition~\ref{ex:main} that for $s>v>0$ we have $C(s,v)>0$ and in fact
\[
 \partial_s C(s,v)=2(\alpha_o-\alpha_a)\big|_{t=s}>0,
\]
the factor of two arising because we are varying both lengths simultaneously and the two edges are interchanged by a symmetry in either configuration.

Now let $l_j=(s_j,v_j)$ be the minimizer of $\cE_{2j}$. Since $s_j>v_j$, the above derivative does not vanish at $l_j$, and so $l_j$ cannot also minimize $\cE_{2j+2}$. Evaluating $\cE_{2j+2}$ at $l_j$ we thus have $2V_{j+1}<2V_j+2C(l_j)$. Evaluating $\cE_{2j}$ at $l_{j+1}$ instead, we obtain the complementary bound, giving
\[
             0<C(l_{j+1})<V_{j+1}-V_j<C(l_j).
\]
In particular, for $0<j<n$ the quantity $C(l_j)$ lies strictly between $V_{j+1}-V_j$ and $V_j-V_{j-1}$, as desired.

These bounds also allow us to save a power of $n$ in the error term. If we simply subtracted two instances of \eqref{vol:expansion}, we would only obtain an error of $O(n^{-5})$. On the other hand, to estimate $C$ we need only consider a single tetrahedron. On passing from the adjacent to the opposite configuration, the sum over opposite pairs in \eqref{vol:quartic} increases by $s^4+v^4-2s^2v^2=(s^2-v^2)^2$, while the sum over adjacent pairs decreases by the same amount. From the expansion of $\cov$ in the proof of Proposition~\ref{vol:compare} we thus have
\[
 C(s,v)=\frac18(s^2-v^2)^2+O((s+v)^6).
\]
But by \eqref{eq:asym} we have $l_j=(2\pi/(5n),2\pi/(13n))+O(n^{-3})$ uniformly in $j$. Thus both $C(l_j)$ and $C(l_{j+1})$ are equal to
\[
 \frac{2\pi^4}{n^4}\left(\frac1{25}-\frac1{169}\right)^2+O(n^{-6}),
\]
and the same is therefore true of $V_{j+1}-V_j$.

It remains to show that the triangulation is minimal. As in the proof of Proposition~\ref{vol:min}, it suffices to show that $3nv_8-V_j<v_8$. For $0<t\le\pi/5$ we have $\cos t>3/4$, and hence
\[
 r(t)^2/2\le\cosh r(t)-1=\frac{1-\cos t}{2\cos t-1}\le t^2,
 \qquad v_8-R(t)=3\int_0^t r(w)\,dw<9t^2/4.
\]
Applying Theorem~\ref{qua:main} and using this estimate at $t=2\pi/(5n),2\pi/(13n)$, we see that $3nv_8-V_j$ is less than
\[
 \frac{9(2\pi)^2}{24}\left(\frac1{5n}+\frac1{13n}\right)
 =\frac{27\pi^2}{65n}\le\frac{27\pi^2}{130}<\pi(4-\pi)<v_8.
\]
(For the last inequality, use $\sin w<w$ in the integral defining $\Lambda$ to obtain $v_8=8\Lambda(\pi/4)>2\pi(1-\log(\pi/2))\ge\pi(4-\pi)$.) On the other hand $V_j\le 3nR(\bar t)<3nv_8$ by Proposition~\ref{vol:min}. We have thus shown that
\[
 (3n-1)v_8<V_j<3nv_8,\qquad c(M_w)=3n.
\]
In particular we can read off $n$ from the volume, and having done so we can also recover $j$ by the strict monotonicity of the $V_j$.
\end{proof}

\section{The canonical decomposition and the order of the blocks}\label{sec:canonical}
We have seen that the volume of $M_w$ tells us how many times each letter occurs in $w$, but gives no information as to the order in which these letters occur. To recover this order (up to a cyclic permutation) we shall first recover the triangulation from the hyperbolic metric. For this we use the following consequence of the tilt criterion of Frigerio and Petronio \cite{FP}. Given a tetrahedron $\sigma$, let $a_\sigma$ and $u_\sigma$ denote the largest and smallest of the six quantities $\cosh L_{ij}$ respectively.

\begin{proposition}\label{prop:canonical}
Let $\T$ be a geometric ideal triangulation of a compact orientable hyperbolic $3$-manifold $M$ with nonempty totally geodesic boundary. Suppose that
\[
 2a_\sigma<1+3u_\sigma
\]
for every tetrahedron $\sigma$ of $\T$. Then $\T$ is the canonical decomposition of Kojima \cite{Kojima}.
\end{proposition}

\begin{proof}
Fix a lift of $\sigma$, and let $v_0,\ldots,v_3$ be the outward unit normals to its truncation planes. Let $G$ be the Gram matrix of these four vectors, so that $G_{ii}=1$ and $G_{ik}=-\cosh L_{ik}$ for $i\ne k$. We wish to find a positive linear combination $p$ of the $v_i$ such that $\langle p,v_k\rangle=-1$ for all $k$.

To this end, let $x$ minimize $x^{\mathrm T}Gx$ on the simplex $x_i\ge0$, $\sum_i x_i=1$, and set $Q:=x^{\mathrm T}Gx$. By taking all four coordinates equal to $1/4$ we see that $Q<-1/2$. We claim that $x$ lies in the interior of the simplex. Indeed, if $x_i=0$ for some $i$, then at most three of the $x_k$ are nonzero, and hence by Cauchy--Schwarz and our hypothesis
\[
 Q\ge(1+a_\sigma)\sum_k x_k^2-a_\sigma\ge\frac{1-2a_\sigma}{3}>-u_\sigma\ge(Gx)_i.
\]
But then the derivative of the quadratic form at $x$ in the direction $e_i-x$ is $2((Gx)_i-Q)<0$, contradicting the minimality of $x$. At an interior minimum the four coordinates of $Gx$ must be equal, and taking the scalar product with $x$ we see that their common value is $Q$. We may therefore take
\[
 p=\frac1{-Q}\sum_k x_k v_k.
\]

Now let $m_i$ be the outward unit normal to the lateral face opposite $i$. By orthogonality we have $\langle m_i,v_k\rangle=0$ for $k\ne i$. To determine the sign of $\langle m_i,v_i\rangle$, fix any $k\ne i$ and consider the endpoint of the edge $ik$ on the truncation plane at $k$. This point is given by $(v_i+\cosh L_{ik}\,v_k)/\sinh L_{ik}$ and lies strictly on the inner side of the lateral face in question. Thus $\langle m_i,v_i\rangle<0$, and the tilt at this face is
\[
 \langle m_i,p\rangle=\frac{x_i}{-Q}\langle m_i,v_i\rangle<0.
\]

To apply the tilt criterion we also need to check that projectivization is one-to-one on the union of any two adjacent lifted simplices. For a single simplex (the convex hull of the $v_k$ in Minkowski space) this follows from the linear independence of the $v_k$. For two adjacent simplices, choose coordinates so that $o=(0,0,0,1)$ lies in the interior of the universal cover. Then $\langle o,v\rangle<0$ for every truncation normal $v$, so that all the vertices have positive last coordinate. In the resulting affine chart the plane of the common face separates the two opposite vertices, and hence the two projected simplices meet only in their common face. This gives the desired injectivity. As the sum of the two tilts at each face is negative, all the lifted angles are strictly convex, and the assertion follows from \cite{FP}.
\end{proof}

We now give a direct proof of the length bound of Zhao \cite{Zhao}, with strict inequality. The difficulty here is confined to edges of valence nine. Indeed, the lower bound we shall obtain for an individual angle at a longest edge is a little less than $2\pi/9$, though comfortably larger than $2\pi/10$. The point is that if all nine angles are close to this lower bound, then at some neighboring edge we can improve the bound for two consecutive angles, one on either side of the common face.

\begin{lemma}\label{lem:nine}
Suppose that $m\ge9$. Then $\cosh L_e<2$ for every edge $e$.
\end{lemma}
\begin{proof}
Let us minimize \eqref{energy} subject to the constraints $1\le\cosh L_e\le2$. As the derivative with respect to $L_e$ is $-2\pi$ when $L_e=0$, all the lengths at a minimum are positive. Thus we may decrease any one of the lengths, and so the sum of the angles at any edge is at most $2\pi$. If none of the upper constraints is attained, we may also increase any one of the lengths, in which case all the angle sums are equal to $2\pi$ and we are done by Proposition~\ref{prop:obstruction} and Theorem~\ref{thm:main}.

We first see what can be said about a single angle. In the notation of Section~\ref{sec:pre}, fix $a$ and let the other five coordinates vary in $[1,2]$. We claim that $\varphi:=N/\sqrt{RS}$ is nondecreasing in each of $b,c,p,q$. By symmetry it suffices to verify this for $b$. But
\[
 R\sqrt{RS}\,\partial_b\varphi=(a^2-1)\big((1-p^2)c+aq+bpq+f(b+ap)\big)\ge0,
\]
since the expression in parentheses is at least $2(1-p^2)+2+2p\ge0$. On the other hand $\varphi$ is decreasing in $f$ for $a>1$. Setting $b=c=p=q=1$, $f=2$ for the lower bound and $b=c=p=q=2$, $f=1$ for the upper bound, we obtain
\[
 0\le\frac{4-2a}{a+1}\le\varphi\le\frac{9-a}{7+a},\qquad
 \alpha_{01}\ge F(a)=2\arctan\sqrt{(a-1)/8}.
\]
Suppose now that $a=2$ at some edge. Each angle at this edge is at least $\alpha_0:=F(2)=\arccos(7/9)>0.6796$. Since $10\alpha_0>2\pi$, the edge must have valence exactly nine. In particular, any one of the nine angles $\alpha$ is at most $2\pi-8\alpha_0<0.85$.

We shall need to know how close the five remaining coordinates must be to $2,2,2,2,1$ if $\alpha$ is close to $\alpha_0$. More precisely, we claim that
\begin{equation}\label{eq:nine}
 \alpha-\alpha_0\ge(D+f-1)/19,\qquad D=u+v,\quad u=4-b-p,\quad v=4-c-q.
\end{equation}

To prove \eqref{eq:nine}, let us first set $f=1$. We shall show that
\[
 \varphi\le 7/9-D/24\qquad (0\le D\le3).
\]
Put $h=3\sqrt3$ and $k=h-4$. We have
\[
 \sqrt R\ge h-ku,\qquad \sqrt S\ge h-kv.
\]
Indeed, since $\partial_b^2\sqrt R=3(1-p^2)/R^{3/2}\le0$, $\sqrt R$ is concave in $b$, and by symmetry also in $p$. As $h-ku$ is affine in each variable, it suffices to check the first inequality at the four corners of $[1,2]^2$, where the two sides take the values $h,4,4,3$ and $h,4,4,8-h$ respectively. The second inequality follows similarly.

Multiplying, we obtain $\sqrt{RS}\ge27-hkD+k^2uv$. On the other hand, writing $N$ in terms of the four nonnegative quantities $2-b,2-p,2-c,2-q$, we have
\[
 N=21-6D+2uv-(2-b)(2-c)-(2-p)(2-q)\le21-6D+2uv.
\]
Thus for $0\le D\le3$, using $hk<6.216$ and $k^2>1.43$, we have
\[
 (7/9-D/24)\sqrt{RS}-N
 \ge (7/9-D/24)(27-6.216D+1.43uv)-(21-6D+2uv).
\]
The coefficient of $uv$ on the right hand side is negative, so that the worst case is when $u=v=D/2$. We conclude that
\[
 \begin{aligned}
 (7/9-D/24)\sqrt{RS}-N&\ge(7/9-D/24)(27-6.216D+1.43D^2/4)\\
 &\quad-21+6D-D^2/2\ge 0.
 \end{aligned}
\]
To see the last inequality, note that the cubic on the right vanishes at $D=0$; on dividing out by $D$ we are left with a concave quadratic which takes the values $121/3000$ and $279/16000$ at $0$ and $3$ respectively. This proves the asserted bound for $\varphi$.

We can now dispense with the restriction $D\le3$. Indeed, if $D\ge3$, then setting $f=1$ and increasing $b,c,p,q$ until $D=3$ could only increase $\varphi$. We would thus have $\cos\alpha\le7/9-3/24<\cos(0.85)$, a contradiction. Finally, increasing $f$ from $1$ to its original value decreases $\varphi$ by $3(f-1)/\sqrt{RS}\ge(f-1)/9$, since $\sqrt{RS}\le h^2=27$. By the mean value theorem we thus have
\[
 \frac D{24}+\frac{f-1}9\le\cos\alpha_0-\cos\alpha
 \le\sin(0.85)(\alpha-\alpha_0),
\]
which gives \eqref{eq:nine} since $\sin(0.85)<0.76$ and $24\cdot0.76<19$.

Let us call the nine tetrahedra about our chosen edge \emph{sectors}, counting them with multiplicity. Each of the nine faces through this edge has two other edges, giving us eighteen local edges (again counted with multiplicity) which we shall call \emph{spokes}. For a spoke with coordinate $t$ write $\delta_t:=2-t$, and denote the two sectors on either side of its face by $+$ and $-$. In each of these sectors let $o$ be the coordinate opposite the spoke and $f$ the coordinate opposite the chosen edge. Since each spoke belongs to two sectors, summing \eqref{eq:nine} over all nine sectors gives
\[
 2\sum_{\text{spokes}}\delta_t+\sum_{\text{sectors}}(f-1)\le 19(2\pi-9\alpha_0)<19\cdot 0.17.
\]
Now sum the quantity $3.6\delta_t+0.3\sum_\pm(\delta_o+f-1)$ over all eighteen spokes. Within any given sector, taking the opposite edge simply permutes its four spokes, so the $\delta_o$ terms add up to $0.6\sum_{\text{spokes}}\delta_t$, while each sector's value of $f-1$ is counted four times. The total sum is therefore
\[
 4.2\sum_{\text{spokes}}\delta_t+1.2\sum_{\text{sectors}}(f-1)
 <2.1\cdot 19\cdot 0.17<18\cdot 0.38.
\]
By averaging, we can fix a spoke for which $3.6\delta_t+0.3\sum_\pm(\delta_o+f-1)<0.38$. In particular, $3.6(2-t)<0.38$, so $t>1.88$.

Next, we estimate the dihedral angles around this spoke from below. In either of its two sectors, increasing the two adjacent coordinates other than $2$ and $f$ up to $2$ can only raise the cosine of the angle at the spoke; hence this angle is at least $\beta(t,f,o)$, the angle at the first edge for the six coordinates $(t,2,2,2,f,o)$ in the notation of Section~\ref{sec:pre}. For these coordinates we have $R=(t+1)(t+7)>25$ and $S=t^2+3+f^2+4tf>15$, as well as $\sin\beta\ge\sin F(t)>0.59$ (since $t>1.88$ and $\beta\le\pi/2$). Using the derivative formula established earlier together with $o\le 2$ and the identity $S-6(f+t-1)=(t+f-3)^2+2tf\ge 0$, we obtain
\[
 |\partial_o\cos\beta|\le\frac3{\sqrt{RS}},\qquad
 0\le\partial_f\cos\beta\le\frac{18(f+t-1)}{S\sqrt{RS}}\le\frac3{\sqrt{RS}}.
\]
Thanks to $\sqrt{RS}>\sqrt{375}$ and $\sin\beta>0.59$, both $|\partial_o\beta|$ and $|\partial_f\beta|$ are strictly less than $0.3$. To control the variation in $t$ at $(f,o)=(1,2)$, we compute directly that
\[
 g(t)=\cos\beta(t,1,2)=\frac{8-2t}{t+2}\sqrt{\frac{t+1}{t+7}},
\]
and taking the logarithmic derivative yields
\[
 -\frac{g'(t)}{g(t)}=\frac1{4-t}+\frac1{t+2}+\frac1{2(t+7)}-\frac1{2(t+1)}.
\]
For $t\in[1.88,2]$, this expression lies between $0$ and $0.66$ while $g(t)\le g(1.88)<0.63$, from which it follows that $|\partial_t\beta(t,1,2)|<0.6$. We also compute $F'(t)=\sqrt8/((t+7)\sqrt{t-1})<0.34$ on the same interval.

We are now ready to reach a contradiction by summing the angles in the link of our chosen spoke. Notice that the two sectors $\pm$ share a face through this spoke and therefore form consecutive intervals in its link. If these two occurrences were actually the same interval, then its two endpoints would be identified with one another; this is impossible because the link is a single circle consisting of at least nine intervals. Thus the two occurrences are distinct, and there are at least seven other intervals in the link, each contributing an angle of at least $F(t)$. Starting from $t=2$ with $(f,o)=(1,2)$ (where $F(2)=\alpha_0$ and $\beta(2,1,2)=\arccos(1/\sqrt3)$), we first move to the actual value of $t$ and then vary $f$ and $o$ at fixed $t$. In the first step we lose at most $3.6\delta_t$ in our lower bound (since $7\cdot 0.34+2\cdot 0.6<3.6$), and in the second at most $0.3\sum_\pm(\delta_o+f-1)$. But we chose the spoke precisely so that these two quantities add up to less than $0.38$. Thus the sum of the angles about this spoke is at least
\[
 7F(t)+\sum_\pm\beta(t,f,o)>7\alpha_0+2\arccos(1/\sqrt3)-0.38>2\pi,
\]
whereas at the minimum this sum is at most $2\pi$, a contradiction. (To check the trigonometric estimates here and above, it suffices to use $\pi<22/7$ and the alternating Taylor series, truncating after the term of degree six to bound $\cos x$ from below at $x=0.6796,0.85,0.955$, and after the term of degree five to bound $\sin x$ from above at $x=0.85$.)
\end{proof}

\begin{corollary}\label{cor:canonical}
Suppose that $M$ is orientable. Then the geometric realization of $\T$ is canonical if either $m\ge9$ or $\T$ satisfies the hypotheses of Proposition~\ref{ex:main}.
\end{corollary}
\begin{proof}
If $m\ge9$, then by Lemma~\ref{lem:nine} we have $2a_\sigma<4<1+3u_\sigma$ for every $\sigma$, and the claim follows from Proposition~\ref{prop:canonical}.

Now suppose that $\T$ is as in Proposition~\ref{ex:main}. Write $a=\cosh s$ and $u=\cosh v$ as before, so that $a>u>1$. In view of Proposition~\ref{prop:canonical} it suffices to show that $2a<1+3u$.

Let $\theta$ be the least of the $d$ dihedral angles about the longer edge. Since these angles add up to $2\pi$, we have $\theta\le 2\pi/d\le 2\pi/7$. On the other hand, the cosine of any one of these angles is at most the value obtained by placing a second edge of length $s$ adjacent to the first. Indeed, setting $t=s$ in the formulae in the proof of Proposition~\ref{ex:main}, we see that $\varphi_o$ and $\varphi_a$ agree at $b=u$, and that as $b$ increases from $u$ to $a$, $\varphi_o$ decreases and $\varphi_a$ increases. Thus
\[
 \cos^2(2\pi/7)\le\cos^2\theta\le\left.\varphi_a^2\right|_{b=a}
 =\frac{u^2}{a-1+2u^2}\,\frac{(a+1)(u+1)}{2a^2+u-1}.
\]
The first factor is less than $1/2$. The second is decreasing in $a$, since
\[
 \frac{d}{da}\left(\frac{2a^2+u-1}{a+1}\right)=2-\frac{u+1}{(a+1)^2}>0.
\]
Thus if $2a\ge 1+3u$, we may replace $a$ by $(1+3u)/2$ in the second factor to obtain
\[
 \cos^2(2\pi/7)<\frac{3(u+1)}{2(9u-1)}\le\frac38<\left(\frac{28}{45}\right)^2,
\]
contradicting the estimate $\cos(2\pi/7)>28/45$ of Section~\ref{sec:qua}.
\end{proof}

Two triangulations as in Corollary~\ref{cor:canonical} thus give homeomorphic manifolds if and only if they are combinatorially isomorphic. Indeed, the ``if'' part is clear. Conversely, by rigidity \cite{FrigRig} a homeomorphism gives rise to an isometry, and any such isometry carries one canonical decomposition to the other \cite{Kojima}.

\begin{proof}[Completion of the proof of Theorem~\ref{thm:pairs}]
Let $w,w'$ be two words in $A,B$, and suppose that the triangulations of $M_w,M_{w'}$ constructed in Section~\ref{sec:pairs} are combinatorially isomorphic. The words have the same length $n$, since the boundary has genus $3n-1$. Clearly any rotation taking $w$ to $w'$ gives such an isomorphism, with all vertex labels unchanged. We claim that there are no others. This will reduce the count of homeomorphism types at each volume to a count of words up to cyclic shifts.

Observe first that we can recognize the copies of $X$ without knowing how the tetrahedra are grouped into blocks. Indeed, in either type of block the edge of valence $5n$ occurs just once in $X$ and twice in each of $Y,Z$.

Suppose first that $w$ contains a $B$. The vertices of the dual graph with a loop are precisely the copies of $Y$ in the $B$ blocks. In particular $w'$ also contains a $B$. Fix one such $Y$. Its two neighbors other than itself are the $X$ and $Z$ of the same block, and by the preceding observation we can tell which is which.

We can in fact recover all the vertex labels in this block. Since $n\ge2$, each of the three tetrahedra shares just one face with each of the other two. The faces of $X$ meeting $Y$ and $Z$ thus determine the opposite vertices $2$ and $3$ of $X$, respectively. Similarly we recover vertices $0$ and $1$ of $Y$. But now the pairing $X_{013}\to Y_{132}$ singles out vertex $0$ of $X$ as the vertex paired with $1$ of $Y$. This accounts for all four labels on $X$, and hence also for those on $Y$ and $Z$, since an ordered face determines the labeling of the entire tetrahedron.

Now look across the face $X_{123}$. We find $Y_{132}$ or $X_{230}$ according as the next letter is $A$ or $B$. Since we can distinguish $X$ from $Y$, we have recovered the next letter. We also know the order of the vertices on the face by which we entered the block, and hence, by the internal pairings, the labels on all three tetrahedra. Continuing around the circle in this manner gives the desired rotation.

It remains to handle the case where both words equal $A^n$. On a tetrahedron $X$ of an $A$ block, the two faces leading to $Z$ meet along the edge $X_{01}$, while the two faces leading to the tetrahedron $Y'$ of the next block meet along $X_{23}$; moreover, the unique edge of $X$ with valence $5n$ is $X_{02}$. Any isomorphism must therefore preserve the unordered pair $\{X_{01},X_{23}\}$ and map $X_{02}$ to itself, leaving only two possible vertex permutations on $X$: the identity and $(02)(13)$. In the latter case, the two faces leading to $Z$ would be carried to the two faces leading to $Y'$. However, in both pairings $X_{013}\to Z_{132}$ and $X_{012}\to Z_{032}$, vertex $1$ on $X$ corresponds to vertex $3$ on $Z$. Its image under $(02)(13)$ is vertex $3$ on $X$, which corresponds to two distinct vertices of $Y'$ across the pairings $X_{123}\to Y'_{132}$ and $X_{023}\to Y'_{203}$ (namely $2$ and $3$, respectively), a contradiction. The permutation on $X$ must therefore be the identity, and following the face pairings once again shows that all labels are fixed after a rotation.

By Corollary~\ref{cor:canonical} and rigidity \cite{FrigRig,Kojima}, homeomorphic manifolds in this family have combinatorially isomorphic triangulations, so their words differ by a cyclic shift. Conversely, any rotation preserving the word preserves the edge lengths by the uniqueness in Proposition~\ref{prop:obstruction}, and gluing the labeled geometric tetrahedra produces an isometry of $M_w$. Furthermore, if an isometry fixes a tetrahedron together with its vertex labels, then it lifts to an isometry preserving a chosen lift of that tetrahedron; since it fixes the four linearly independent outward unit normals of the truncation planes, it must be the identity. It follows that
\[
 \operatorname{Isom}(M_w)\cong\{k\in\Z/n:w_{i+k}=w_i\text{ for every }i\},
\]
and every isometry in this group preserves orientation.

Finally, for fixed $n$ and $j$, the energy $\cE_{2j}$ (and hence its unique minimizing vector of edge lengths) does not depend on the order of the letters in $w$, so the multiset of geometric tetrahedra is fixed. To count the homeomorphism types at volume $V_j$, we sum the number of fixed weight-$j$ words over all $n$ rotations in $\Z/n$; by the orbit--stabilizer formula, each cyclic orbit contributes $n$ to this sum. A rotation of order $d$ fixes a word precisely when it is obtained by repeating a word of length $n/d$ a total of $d$ times, which requires $d\mid j$ and yields $\binom{n/d}{j/d}$ fixed words. Since there are $\varphi(d)$ rotations of order $d$, the multiplicity within the family is
\[
 b(n,j)=\frac1n\sum_{d\mid\gcd(n,j)}\varphi(d)\binom{n/d}{j/d}
 \ge\left\lceil\frac1n\binom nj\right\rceil,
\]
and in particular $b(n,\lfloor n/2\rfloor)\ge2^n/(n(n+1))$.
\end{proof}

For example, when $n=6$, the words $AABABB$ and $AABBAB$ are reverses of one another up to cyclic shift, yet they are not rotations of each other; they therefore give two nonhomeomorphic manifolds of volume $V_3$.

We can also refine this count according to the order of the isometry group. Let $g=\gcd(n,j)$ and let $r\mid g$. Then the number of homeomorphism types at volume $V_j$ in this construction whose isometry group has order $r$ is
\[
 \frac rn\sum_{d\mid g/r}\mu(d)\binom{n/(rd)}{j/(rd)},
\]
where $\mu$ is the Möbius function. Indeed, the words fixed by the subgroup of order $r$ are precisely the $r$-fold repetitions of arbitrary words of length $n/r$ and weight $j/r$. Applying Möbius inversion over the divisors of $g$ counts those words whose stabilizer has order exactly $r$, and each corresponding orbit has size $n/r$. In particular, when $n=2j+1$ we obtain $\binom{2j+1}j/(2j+1)$ pairwise nonhomeomorphic manifolds of the same volume with trivial isometry group.

\section*{Acknowledgements}
All authors would like to thank Professor Huabin Ge for many useful conversations. The first author is supported by NSFSC (No. 2023NSFSC1286). The second author is supported by NSFC (No. 12171480 and No. 12571055), NSFHN (No. 2022JJ10059) and Scientific Research Program of NUDT (No. JS2023-01 and No. IISF-C24001).

\section*{Use of AI tools} 
The authors are grateful to ChatGPT (OpenAI) for valuable assistance with the exploration of some of the proof strategies and calculations. We take responsibility for the human verification and exposition.

\vspace{12pt}
\noindent Ke Feng, kefeng@uestc.edu.cn\\
\emph{School of Mathematical Sciences, University of Electronic Science and Technology of China, Sichuan 611731, P. R. China}\\

\noindent Aijin Lin, linaijin@nudt.edu.cn\\
\emph{College of Science, National University of Defense Technology, Changsha 410073, P. R. China}\\

\noindent Longxiang Wu, wu\_kong@nudt.edu.cn\\
\emph{Intelligent Game and Decision Lab, Beijjng 100091, P. R. China}

\end{document}